\RequirePackage{fix-cm}
\documentclass[opre,nonblindrev]{informs3}
\RequirePackage{tgtermes}
\RequirePackage{newtxtext}
\RequirePackage{bm}
\OneAndAHalfSpacedXI

\usepackage{endnotes}
\let\footnote=\endnote

\usepackage{natbib}
\def\bibfont{\small}

\usepackage{comment}
\usepackage{booktabs}
\usepackage{enumitem}
\usepackage[english,ruled,vlined,linesnumbered,algo2e]{algorithm2e}
\usepackage{mathtools}
\usepackage{anyfontsize}
\usepackage[caption=false]{subfig}
\DeclareCaptionFont{captiontext}{\fontsize{10}{11.5}\selectfont}
\usepackage[colorlinks=true,linkcolor=purple,citecolor=blue,urlcolor=blue]{hyperref}
\hypersetup{pdfauthor={Kaiwen Fang, Hanbin Yang, Geunyeong Byeon, Jingfeng Wang}}
\usepackage[dvipsnames]{xcolor}
\usepackage{placeins}
\usepackage{tikz}

\usetikzlibrary{tikzmark,calc}

\newcommand{\FloatNote}[2][\smallskip]{\par#1%
  \begin{minipage}{\linewidth}
  \FigureNoteStyle\linespread{1}\fontsize{9}{11}\selectfont
  \noindent\textit{\FigureNoteName}\enspace #2
  \end{minipage}\par
  \vspace{-8pt}}
\definecolor{gputint}{HTML}{E9F3EE}
\newcommand{\OTShadeStart}{%
  \tikzmark{ot-start}%
  \begin{tikzpicture}[remember picture,overlay]
    \coordinate (ot-top) at (pic cs:ot-start);
    \coordinate (ot-bottom) at (pic cs:ot-end);
    \fill[gputint]
      ([xshift=-0.4em,yshift=1.8ex]ot-top)
      rectangle
     ($ (ot-top |- ot-bottom) + (\hsize,-0.7ex) + (1em,0pt) $);
  \end{tikzpicture}%
}
\newcommand{\OTShadeEnd}{\tikzmark{ot-end}}

\newcommand\norm[1]{\left\lVert#1\right\rVert}
\renewcommand{\vec}[1]{\boldsymbol{#1}}
\newcommand{\one}{\boldsymbol{1}}
\newcommand{\vzero}{\boldsymbol{0}}

\newcommand{\xx}{\vec{x}}

\newcommand{\ff}{\vec{f}}
\newcommand{\uu}{\vec{u}}
\newcommand{\vv}{\vec{v}}
\newcommand{\st}{\mathrm{s.t.}}
\newcommand{\R}{\mathbb{R}}

\newcommand{\KL}{\operatorname{KL}}
\DeclareMathOperator{\diag}{diag}

\TheoremsNumberedThrough
\ECRepeatTheorems
\EquationsNumberedThrough

\begin{document}

\RUNAUTHOR{Fang, Yang, Byeon, and Wang}
\RUNTITLE{Optimal Transport-Based Benders Decomposition}
\TITLE{GPU-Accelerated Benders Decomposition with\\
Optimal Transport Subproblems}

\renewcommand{\theARTICLETOP}{}
\renewcommand{\EMAIL}[1]{\href{mailto:#1}{\textcolor{black}{#1}}}
\ARTICLEAUTHORS{%
  \AUTHOR{Kaiwen Fang\textsuperscript{\textdagger}}
  \AFF{School of Computing and Augmented Intelligence, Arizona State University, \EMAIL{kfang11@asu.edu}}
  \AUTHOR{Hanbin Yang\textsuperscript{\textdagger}}
  \AFF{Business School, The Hong Kong University of Science and Technology, \EMAIL{hanbinyang1228@gmail.com}}
  \AUTHOR{Geunyeong Byeon}
  \AFF{School of Computing and Augmented Intelligence, Arizona State University, \EMAIL{geunyeong.byeon@asu.edu}}
  \AUTHOR{Jingfeng Wang\textsuperscript{\textasteriskcentered}}
  \AFF{Department of Mathematics, North Carolina State University, \EMAIL{jwang284@ncsu.edu}}
  \smallskip
  \AFF{\textsuperscript{\textdagger}\enspace These authors contributed equally to this work.\qquad
       \textsuperscript{\textasteriskcentered}\enspace Corresponding author.}%
}

\ABSTRACT{
Repeatedly solving large optimal transport (OT) subproblems can dominate the cost of Benders decomposition (BD) in mixed-integer optimization. Yet evaluating a candidate solution of the master problem does not always require solving the subproblem to optimality. The evaluation can terminate as soon as a violated Benders cut is identified or proven not to exist. Thus, we develop optimal transport-based Benders decomposition (OTBD), which applies Sinkhorn scaling or Bregman--Dykstra iterations to entropy-regularized OT subproblems. These methods rely on array operations suited to GPU execution. The OTBD algorithm constructs a valid Benders cut from any intermediate iterate and provides upper bounds on the subproblem value. It solves the original subproblem to optimality only when the available bounds are inconclusive. However, a valid cut need not be violated at the candidate solution. For balanced OT, we decompose the gap between the original subproblem value and the cut value into a regularization bias and a term that decays as the Sinkhorn iterations converge. Further iterations at a fixed regularization parameter cannot reduce the bias, so solving the regularized subproblem to optimality may still fail to produce a violated cut. Therefore, we use the reduced costs of the original subproblem to strengthen the cuts without further Sinkhorn iterations and derive a lower bound on the gain in terms of the marginal entropies. We extend the analysis and cut strengthening to OT subproblems with structured inequality constraints. Our computational study comprises 2860 runs on 190 instances of capacitated $p$-median, hub transport, and facility location problems, each with a one-hour time limit. On 50 hub transport instances with one to eight million transport variables, OTBD on the GPU reduces mean subproblem evaluation time by 85.7\% relative to classical BD with subproblems solved to optimality on the CPU. It solves 94\% of the instances, compared with 64\% for classical BD, 74\% for BD using the primal--dual hybrid gradient algorithm on the GPU, and 82\% for OTBD on the CPU. 
}


\maketitle
\clearpage
\section{Introduction}\label{sec:introduction}
Many facility location and network design models determine both which facilities or links to use and how much flow to send through them. Examples include serving customer demand from open facilities subject to capacity limits~\citep{wentges1996accelerating,fischetti2016benders} and routing commodity flows through selected hubs~\citep{contreras2011benders,contreras2012exact}. Once the facility or network decisions are fixed, we can find the minimum transport cost by solving a linear programming (LP) problem. The transport variables often far outnumber the facility or network variables. Benders decomposition (BD)~\citep{benders1962partitioning} uses a master problem for the facility or network decisions and an LP subproblem to evaluate the resulting transport cost. Large transport subproblems can contain millions of variables, so solving them repeatedly can dominate the total run time. 

Yet an exact optimal value is not always needed. For a feasible and bounded subproblem, the aim is to determine whether the transport cost estimated by the master problem is too low. A feasible dual solution gives a lower bound: if this bound exceeds the estimate, the corresponding Benders cut is violated. A feasible primal solution gives an upper bound: if this bound is no larger than the estimate, no violated cut exists. In either case, the evaluation can end without solving the subproblem to optimality. This observation underlies inexact Benders methods that terminate the subproblem optimization early~\citep{zakeri2000inexact} or reuse previously computed exact solutions~\citep{mazzi2021adaptive}. In these methods, the solutions still come from an LP solver. We explore whether valid cuts can be generated through lightweight array operations, eliminating the need for exact LP optimization in most evaluations.

The transport LP subproblems in many facility location and network design models are optimal transport (OT) problems, in some cases with additional capacity constraints or entrywise bounds. Entropic regularization allows such subproblems to be solved approximately by Sinkhorn scaling and Bregman--Dykstra iterations. Under marginal constraints and the structured bounds considered here, these methods use matrix--vector products, sums over groups of variables, and componentwise scaling~\citep{cuturi2013sinkhorn,benamou2015iterative}. These operations can be performed in parallel on a GPU. Both methods provide primal and dual information at each iteration. However, directly using these iterates in BD raises two issues. First, the iterates may violate the original primal or dual constraints. Second, regularization can limit the cut strength, so a valid cut may not be violated at the current candidate solution of the master problem.

To address both issues, we develop \emph{optimal transport-based Benders decomposition} (OTBD). OTBD extracts a feasible solution of the original dual problem from any intermediate iterate, yielding a valid Benders cut. A recovered feasible primal solution provides an upper bound on the subproblem value. OTBD solves the original LP subproblem to optimality only when these bounds are inconclusive. Unlike classical BD, which requires an optimal LP solution at every candidate solution, OTBD achieves its computational gains by bypassing these exact LP evaluations.

The frequency at which OTBD bypasses these exact LP evaluations depends on the tightness of the generated cuts. To analyze this tightness for balanced OT, we show that the gap between the original subproblem value and the cut value has two parts. One comes from incomplete convergence and equals a scaled Kullback--Leibler (KL) divergence. The other is the regularization bias, the difference between the original and regularized optimal values. At a fixed regularization parameter, further Sinkhorn iterations reduce the first part but leave the second unchanged. A smaller parameter lowers the bias but can slow convergence. Therefore, we strengthen the cuts by adjusting the dual variables while preserving dual feasibility. We derive a lower bound on the improvement from cut strengthening and show when the strengthened cut value exceeds the regularized optimum without further Sinkhorn iterations. With inequality constraints, we show that the gap of a cut from Bregman--Dykstra iterations has a third part, a complementary slackness term. We extend cut strengthening to these constraints and bound the resulting improvement in cut value.

We evaluate OTBD on capacitated $p$-median, hub transport, and facility location problems. On hub transport, OTBD on the GPU solves 94\% of the instances, compared with 64\% for classical BD. Across the benchmarks, improvements are more consistent when classical BD spends most of its run time solving LP subproblems. On the largest capacitated facility location instances, where exact LP evaluations take almost all of the run time of classical BD, OTBD on the GPU with the weak formulation obtains larger lower bounds than classical BD with either formulation on every instance.

\subsection{Related Literature}
Acceleration techniques for BD, surveyed by \citet{rahmaniani2017benders}, include selecting among optimal dual solutions to obtain strong cuts, as in the nondominated cuts of \citet{magnanti1981accelerating} and \citet{papadakos2008practical}. Other methods reduce the cost of subproblem evaluation. \citet{zakeri2000inexact} terminate subproblem optimization early while maintaining dual feasibility and analyze convergence under conditions on the inexactness. \citet{mazzi2021adaptive} reuse previously computed exact solutions to generate valid cuts and upper bounds within a convergent Benders algorithm. \citet{guan2026proxy} combine learned predictions with projection and recovery of missing dual variables to generate Benders cuts. First-order methods on GPUs, such as the restarted primal--dual hybrid gradient (PDHG) method of \citet{lu2025cupdlp}, exploit parallel matrix and vector operations to reduce LP solution times. OTBD exploits OT structure to construct valid cuts and bounds from intermediate Sinkhorn or Bregman--Dykstra iterates. We also analyze how entropic regularization affects the strength of the resulting cuts.

For OT subproblems, entropic regularization enables approximate solution through scaling and projection methods. Sinkhorn scaling alternates KL projections onto the row and column marginal constraint sets~\citep{sinkhorn1964relationship,cuturi2013sinkhorn,peyre2019computational}. \citet{benamou2015iterative} apply Bregman projections and Dykstra iterations to entropy-regularized OT problems with additional equality and inequality constraints. Asymptotic and nonasymptotic analyses describe how regularized solutions approach the original optimum as the regularization parameter tends to zero~\citep{cominetti1994exponential,weed2018explicit}. Previous work has also investigated how to bound the unregularized transport cost using intermediate Sinkhorn iterates. For positive probability marginals and finite costs, each marginal update yields a feasible solution of the original dual problem~\citep[Section~4.5]{peyre2019computational}. A $c$-transform can improve the resulting lower bound while preserving dual feasibility~\citep[Section~3.2]{peyre2019computational}. The primal Sinkhorn iterates need not satisfy both sets of marginal constraints, but rounding can recover a feasible OT solution and hence provide an upper bound~\citep{altschuler2017near}. Successive $c$-transforms and primal rounding have been used together to obtain both bounds~\citep{lacombe2018large}.

\citet{mahmood2022lowbudget} formulate Wasserstein subset selection as an integer program and solve it by generalized Benders decomposition. Their algorithm constructs Benders cuts from optimal solutions of the OT dual problem, so each cut is tight at the point where it is generated. In OTBD, we generate valid Benders cuts from Sinkhorn or Bregman--Dykstra iterates rather than requiring an optimal solution of each original transport subproblem. For balanced OT, we identify conditions under which further Sinkhorn iterations at a fixed regularization parameter cannot generate a violated cut. We show how successive $c$-transforms can overcome this limitation and derive a lower bound on the resulting increase in cut value. We extend the strengthening procedure and its analysis to OT subproblems with structured inequality constraints.

\subsection{Contributions}
\begin{enumerate}[label=\arabic*., leftmargin=*, itemsep=4pt, topsep=4pt]
\item \textbf{Valid Benders cuts from OT iterations.}
We develop OTBD, which applies Sinkhorn scaling or Bregman--Dykstra iterations to entropy-regularized OT subproblems. These iterations are well suited to GPU execution. From any intermediate iterate, we recover a feasible solution of the original dual problem. This allows OTBD to generate valid Benders cuts without solving either the original or the regularized subproblem to optimality. OTBD solves the original LP subproblem to optimality only when the available bounds are insufficient to determine whether to add a cut.

\item \textbf{Exact gap decomposition and cut strengthening.}
For balanced OT, we decompose the cut gap exactly into a regularization bias and a scaled KL divergence. Even if we solve the entropy-regularized subproblem to optimality, the remaining bias may prevent us from finding a violated cut. To overcome this limitation, we strengthen the cuts without further Sinkhorn iterations. We extend both the analysis and the strengthening technique to OT subproblems with structured inequality constraints, which introduce a complementary slackness term into the gap.

\item \textbf{Computational study.}
We conduct 2,860 computational runs on 190 instances of capacitated $p$-median, hub transport, and facility location problems. Compared with classical BD, OTBD on the GPU reduces mean subproblem evaluation time by 74.3\% on $p$-median instances and 85.7\% on hub transport instances. On hub transport, it increases the percentage of instances solved within one hour from 64\% to 94\%. On facility location, OTBD on the GPU with the weak formulation obtains higher final lower bounds than classical BD with either formulation on all 50 instances at the five largest sizes.
\end{enumerate}

Section~\ref{sec:otbd-framework} presents the model, the OTBD algorithm, and its CPU--GPU implementation. Section~\ref{sec:balanced-transport} develops cut generation, gap analysis, and cut strengthening for balanced OT. Section~\ref{sec:inequality-constrained-transport} extends these constructions to OT subproblems with inequality constraints and analyzes the complementary slackness term that these constraints add to the cut gap. Section~\ref{sec:computational-study} reports the computational experiments. Section~\ref{sec:conclusions} concludes. All proofs and technical details are given in Appendix~\ref{app:proofs-and-technical-details}. Further transport formulations, benchmark formulations, and experimental details appear in Appendices~\ref{app:transport-formulations}, \ref{app:benchmark-formulations}, and~\ref{app:computational-experiments}.

\subsection{Notation}

Bold symbols denote vectors, matrices, or higher-order arrays. For arrays $\vec X$ and $\vec Z$ of the same dimensions, $X_u$ denotes the entry with index $u$, $\langle\vec X,\vec Z\rangle\coloneqq\sum_u X_uZ_u$, $\norm{\vec X}_p$ is the entrywise $\ell_p$ norm, and inequalities between arrays are interpreted componentwise. The symbols $\one$ and $\vzero$ denote all-ones and zero arrays of the required dimensions, respectively. The matrix $\diag(\vec x)$ is diagonal with diagonal $\vec x$. The symbols $\odot$ and $\oslash$ denote componentwise multiplication and division. The functions $\log$ and $\exp$ act componentwise on arrays, and $0\log0\coloneqq0$. For a nonnegative array $\vec X$ and a positive array $\vec Z$ of the same dimensions, $\KL(\vec X\mathbin\|\vec Z)\coloneqq\sum_u[X_u\log(X_u/Z_u)-X_u+Z_u]$ denotes the KL divergence. For any nonnegative array $\vec P$, $H(\vec P)\coloneqq-\sum_u P_u\log P_u$ denotes its entropy.

\section{The Optimal Transport-Based Benders Decomposition Framework}\label{sec:otbd-framework}

This section states the model and the subproblem evaluation procedure. Section~\ref{sec:balanced-transport} specializes them to balanced OT subproblems, and Section~\ref{sec:inequality-constrained-transport} specializes them to OT subproblems with structured inequality constraints. At a candidate solution of the master problem, a valid cut gives a lower bound and a feasible subproblem solution gives an upper bound on the original subproblem value. Together, these bounds can determine whether a violated cut exists without an exact LP evaluation. OTBD constructs valid cuts from intermediate Sinkhorn or Bregman--Dykstra iterates for the entropy-regularized subproblem and recovers feasible subproblem solutions. It solves the original LP subproblem only when the bounds are inconclusive.

\subsection{Model Formulation}\label{sec:model-formulation}

We consider a mixed-integer linear programming (MILP) model with two blocks of decision variables, $\xx$ and $\vec{\Pi}$. The vector $\xx$ may have integer and continuous components. Let $X\coloneqq\left\{\xx\in\mathbb Z^{n_{\mathrm{int}}}\times\mathbb R^{n_{\mathrm{cont}}}\;\middle|\;\vec D\xx\geq\vec d\right\}$ be nonempty, and let $\ff\in\mathbb R^n$, where $n=n_{\mathrm{int}}+n_{\mathrm{cont}}$, be its objective vector.

Let $\mathcal{A}$ be a fixed finite index set, independent of $\xx$, and set $n'=|\mathcal{A}|$. Each index $\alpha\in\mathcal{A}$ identifies a shipment, path, or allocation alternative. We write $\mathbb R^{\mathcal{A}}$ for the space of real arrays indexed by $\mathcal{A}$. The array $\vec{\Pi}=(\Pi_\alpha)_{\alpha\in\mathcal{A}}\in\mathbb R_+^{\mathcal{A}}$ collects the subproblem variables, and $\vec{C}=(C_\alpha)_{\alpha\in\mathcal{A}}\in\mathbb R^{\mathcal{A}}$ contains their costs.

We fix an ordering of $\mathcal{A}$ and list the entries of each array in this order as a vector in $\mathbb R^{n'}$. The array and the vector share the same symbol. The fixed constraint matrices $\vec E\in\mathbb R^{n_e\times n'}$ and $\vec S\in\mathbb R^{n_s\times n'}$ encode equality and inequality constraints with affine right-hand sides $\vec e(\xx)=\vec e^{\,0}+\vec A\xx$ and $\vec w(\xx)=\vec w^{\,0}+\vec B\xx$. The columns of $\vec E$ and $\vec S$ follow the ordering of $\mathcal{A}$, so the products $\vec E\vec{\Pi}$ and $\vec S\vec{\Pi}$ use the vector representation of $\vec{\Pi}$. We study the MILP model:
\begin{subequations}\label{opt:transport-milp}
\begin{align}
z^\star=\min_{\xx\in X,\vec{\Pi}\in\mathbb R_+^{\mathcal{A}}}\quad &\ff^\top\xx+\langle\vec{C},\vec{\Pi}\rangle\\
\st\qquad &\vec E\vec{\Pi}=\vec e(\xx) \\
& \vec S\vec{\Pi}\leq\vec w(\xx).
\end{align}
\end{subequations}
A row of $\vec E$ that represents a marginal constraint sums the variables contributing to that marginal. A row of $\vec S$ can sum the variables that share a capacity or availability bound. Table~\ref{table:transport-applications} summarizes transport formulations associated with selected optimization models.

\begin{table}[htbp]
\centering
\caption{Transport formulations associated with selected optimization models.\label{table:transport-applications}}
\begingroup
\fontsize{9}{11}\selectfont
\setlength{\tabcolsep}{5pt}%
\renewcommand{\arraystretch}{1.1}%
\begin{tabular}{@{}>{\raggedright\arraybackslash}p{0.15\textwidth}>{\raggedright\arraybackslash}p{0.51\textwidth}>{\raggedright\arraybackslash}p{\dimexpr0.34\textwidth-4\tabcolsep\relax}@{}}
\toprule[1pt]\midrule
\textbf{Application} & \textbf{Optimization model} & \textbf{Transport formulation}\\
\midrule
\textbf{Facility location} & Capacitated facility location~\citep{wentges1996accelerating,fischetti2016benders} & Capacity-constrained OT\\
\addlinespace[2pt]
 & Capacitated $p$-median with total capacity equal to demand~\citep{mulvey1984solving} & Balanced OT\\
\addlinespace[2pt]
 & Facility location with lost sales or outsourcing~\citep{laporte2019location} & Unbalanced OT with linear penalties\\
\addlinespace[2pt]
 & Facility location with varying resource requirements~\citep{ross1975branch,pirkul1987efficient} & Linearly constrained OT\\
\addlinespace[2pt]
 & Facility location with a prescribed service quantity (Appendix~\ref{app:transport-formulations}) & Partial OT of prescribed mass\\
\addlinespace[2pt]
 & Two-echelon facility location~\citep{klose2005facility,gendron2009formulations} & Multi-marginal OT\\
\midrule
\textbf{Network design} & Capacitated multicommodity network design~\citep{costa2005survey,rahmaniani2018accelerating} & Multicommodity flow with shared capacities\\
\addlinespace[2pt]
 & Time-expanded network design~\citep{ford1958constructing,skutella2009introduction} & Flow on a time-expanded graph\\
\midrule
\textbf{Hub location} & Capacitated hub location~\citep{contreras2012exact} & Multi-marginal OT\\
\midrule
\textbf{Transportation planning} & Fixed-charge transportation~\citep{balinski1961fixed} & Balanced OT with decision-dependent support\\
\addlinespace[2pt]
 & Fleet sizing and vehicle allocation~\citep{beaujon1991model} & Network flow approximation\\
\midrule
\textbf{Other applications} & Stochastic extensions of the preceding models~\citep{birge2011introduction,santoso2005stochastic} & One subproblem per scenario\\
\addlinespace[2pt]
 & Scenario reduction and Wasserstein subset selection~\citep{dupacova2003scenario,rujeerapaiboon2022scenario,mahmood2022lowbudget} & Semi-relaxed OT\\
\midrule\bottomrule[1pt]
\end{tabular}%
\endgroup
\FloatNote[\vspace{6pt}]{The table lists modeling connections. Appendix~\ref{app:transport-formulations} details the formulations and their applicability.}
\end{table}

\subsection{Subproblem Evaluation}\label{sec:subproblem-evaluation}

BD keeps $\xx$ in the master problem and optimizes $\vec{\Pi}$ in the subproblem. For fixed $(\vec e,\vec w)$, define
\[
\mathcal{F}(\vec e,\vec w)\coloneqq\left\{\vec{\Pi}\in\mathbb R_+^{\mathcal{A}}\;\middle|\;\vec E\vec{\Pi}=\vec e,\;\vec S\vec{\Pi}\leq\vec w\right\}.
\]
Fixing $\xx$ in model~\eqref{opt:transport-milp} gives the original subproblem value function
\begin{subequations}\label{opt:transport-subproblem}
\begin{align}
Q(\xx)\coloneqq\min_{\vec{\Pi}}\quad &\langle\vec{C},\vec{\Pi}\rangle\\
\st\quad&\vec{\Pi}\in\mathcal{F}(\vec e(\xx),\vec w(\xx)).
\end{align}
\end{subequations}
We impose the following standing assumption on subproblem~\eqref{opt:transport-subproblem}:
\begin{enumerate}[label={(A\arabic*)},leftmargin=*,ref={(A\arabic*)},start=1]
\item \label{assump:subproblem-feasibility} For every $\xx\in X$, $\mathcal{F}(\vec e(\xx),\vec w(\xx))$ is nonempty and $Q(\xx)\in\mathbb R$.
\end{enumerate}
Under Assumption~\ref{assump:subproblem-feasibility}, we consider only optimality cuts. The dual feasible region
\[
\mathcal{D}_{\vec{C}}\coloneqq\{(\vec\varphi,\vec\lambda)\in\mathbb R^{n_e}\times\mathbb R_+^{n_s}\mid\vec E^\top\vec\varphi-\vec S^\top\vec\lambda\leq\vec{C}\}
\]
is independent of $\xx$. By strong duality, 
\begin{align}\label{opt:transport-dual}
Q(\xx)=\max_{(\vec\varphi,\vec\lambda)\in\mathcal{D}_{\vec{C}}}\{\vec e(\xx)^\top\vec\varphi-\vec w(\xx)^\top\vec\lambda\}.
\end{align}
We also write $Q(\vec e,\vec w)$ for the optimal subproblem value with right-hand sides $(\vec e,\vec w)$. By weak duality, every fixed $(\vec\varphi,\vec\lambda)\in\mathcal{D}_{\vec{C}}$ gives
\begin{equation}\label{eq:benders-affine-lower-bound}
\ell_{\vec\varphi,\vec\lambda}(\xx)
\coloneqq\vec e(\xx)^\top\vec\varphi-\vec w(\xx)^\top\vec\lambda
\leq Q(\xx).
\end{equation}
Let $\eta$ be the master problem variable that represents the subproblem value. The Benders optimality cut $\eta\geq\ell_{\vec\varphi,\vec\lambda}(\xx)$ is \emph{valid} because~\eqref{eq:benders-affine-lower-bound} holds for every $\xx\in X$. The relaxed master problem is
\begin{subequations}\label{opt:benders-master}
\begin{align}
\min_{\xx\in X,\eta\in\mathbb R}\quad &\ff^\top\xx+\eta\\
\st\quad &\eta\geq\ell_{\vec\varphi,\vec\lambda}(\xx) \quad \forall (\vec\varphi,\vec\lambda)\in\mathcal{T},
\end{align}
\end{subequations}
where $\mathcal{T}\subseteq\mathcal{D}_{\vec{C}}$ is a finite set of feasible dual solutions, initialized so that problem~\eqref{opt:benders-master} is bounded below.

\paragraph{Bounds for subproblem evaluation.}
At a candidate solution $(\widehat\xx,\widehat\eta)$ of the master problem, a valid cut $\eta\geq\ell_{\vec\varphi,\vec\lambda}(\xx)$ is \emph{violated} if $\ell_{\vec\varphi,\vec\lambda}(\widehat\xx)>\widehat\eta$. Subproblem evaluation determines whether a violated cut exists, equivalently whether $\widehat\eta<Q(\widehat\xx)$. A sufficiently strong lower or upper bound can answer this question without computing $Q(\widehat\xx)$ exactly. Let $\widehat{\vec{\Pi}}\in\mathcal{F}(\vec e(\widehat\xx),\vec w(\widehat\xx))$ and $(\vec\varphi,\vec\lambda)\in\mathcal{D}_{\vec{C}}$ be feasible for the primal and dual subproblems, respectively. By weak duality, the primal objective value provides an upper bound on the optimal subproblem value, and the dual objective value provides a lower bound:
\[
L\coloneqq\ell_{\vec\varphi,\vec\lambda}(\widehat\xx)
\leq Q(\widehat\xx)
\leq U\coloneqq\langle\vec{C},\widehat{\vec{\Pi}}\rangle.
\]
If $L>\widehat\eta$, the corresponding cut is violated, so we can add it without computing $U$. If $U\leq\widehat\eta$, then $Q(\widehat\xx)\leq\widehat\eta$, so no violated cut exists at this candidate solution. If $L\leq\widehat\eta<U$, the generated cut is not violated, but the bounds do not determine whether another violated cut exists. Further computation is then needed.

\subsection{Entropy-Regularized Cuts and Bounds}\label{sec:regularized-cuts-bounds}

\paragraph{Entropy-regularized value function.}
To construct $L$ and $U$ without solving the LP subproblem exactly, OTBD first applies an iterative method to an entropy-regularized subproblem. The regularization used in this paper normalizes subproblem solutions by their total mass. We therefore assume that the equality constraints determine a positive total mass:
\begin{enumerate}[label={(A\arabic*)},leftmargin=*,ref={(A\arabic*)},start=2]
\item \label{assump:equality-determined-mass} There is a vector $\vec q^{\,m}\in\mathbb R^{n_e}$, independent of $\xx$, such that
\begin{align}\label{eq:equality-determined-mass}
\vec E^\top\vec q^{\,m}=\one,\qquad m(\xx)\coloneqq(\vec q^{\,m})^\top\vec e(\xx)>0 \quad \forall \xx\in X.
\end{align}
\end{enumerate}
Under Assumption~\ref{assump:equality-determined-mass}, every feasible subproblem solution satisfies $\sum_{\alpha\in\mathcal{A}}\Pi_\alpha=(\vec q^{\,m})^\top\vec E\vec{\Pi}=m(\xx)$. In balanced OT, the vector $\vec q^{\,m}$ that sums the row marginal constraints satisfies Assumption~\ref{assump:equality-determined-mass}, as Section~\ref{sec:balanced-formulation} shows. For fixed $\xx$, write $\vec e=\vec e(\xx)$, $\vec w=\vec w(\xx)$, and $m=m(\xx)$. Normalizing by $m$ gives $\vec{P}=\vec{\Pi}/m$, $\bar{\vec e}=\vec e/m$, and $\bar{\vec w}=\vec w/m$, with $\sum_{\alpha\in\mathcal{A}}P_\alpha=1$. For $\varepsilon>0$, the entropy-regularized value function is
\begin{equation}\label{opt:regularized-subproblem}
Q_\varepsilon(\xx)\coloneqq\min_{\vec{\Pi}\in\mathcal{F}(\vec e,\vec w)}
\left\{\langle\vec{C},\vec{\Pi}\rangle+\varepsilon\sum_{\alpha\in\mathcal{A}}\Pi_\alpha\log\frac{\Pi_\alpha}{m}\right\}=m\cdot\min_{\vec{P}\in\mathcal{F}(\bar{\vec e},\bar{\vec w})}\left\{\langle\vec{C},\vec{P}\rangle-\varepsilon H(\vec{P})\right\}.
\end{equation}
We also write $Q_\varepsilon(\vec e,\vec w)$ when specifying the right-hand sides directly. The normalized feasible set lies in the unit simplex, so $H(\vec{P})\geq0$ and the regularized value satisfies $Q_\varepsilon(\xx)\leq Q(\xx)$.

\paragraph{Valid cuts from any intermediate iterate.}
For the subproblem structures considered in Sections~\ref{sec:balanced-transport} and~\ref{sec:inequality-constrained-transport}, OTBD constructs a feasible solution of the original dual subproblem from a Sinkhorn or Bregman--Dykstra iterate. This dual solution defines a valid Benders cut. Sections~\ref{sec:sinkhorn-cut-generation} and~\ref{sec:dykstra-cut-generation} give the details of the constructions.

\paragraph{Cut strengthening.}
Before strengthening, the cut value at $\widehat\xx$ is at most $Q_\varepsilon(\widehat\xx)$. Thus, when $Q_\varepsilon(\widehat\xx)\leq\widehat\eta<Q(\widehat\xx)$, further Sinkhorn or Bregman--Dykstra iterations at the same regularization parameter cannot produce a violated cut. Sections~\ref{sec:balanced-gap-analysis} and~\ref{sec:constrained-gap-analysis} analyze the gap between $Q(\widehat\xx)$ and the cut value. This analysis motivates the cut strengthening in Sections~\ref{sec:balanced-cut-strengthening} and~\ref{sec:constrained-cut-strengthening}, which uses the reduced costs of the original subproblem to increase the cut value while preserving dual feasibility. The value of the strengthened cut may exceed $Q_\varepsilon(\widehat\xx)$ without further Sinkhorn or Bregman--Dykstra iterations.

\paragraph{Primal recovery.}
A primal iterate from Sinkhorn or Bregman--Dykstra iterations may violate the subproblem constraints, so its transport cost need not bound $Q(\widehat\xx)$ from above. Primal recovery constructs a feasible subproblem solution $\widehat{\vec{\Pi}}$ whose transport cost gives the upper bound $U=\langle\vec{C},\widehat{\vec{\Pi}}\rangle$. If $U\leq\widehat\eta$, no violated cut exists at the current candidate solution. The recovered solution can also improve the incumbent solution of the original problem. Sections~\ref{sec:sinkhorn-cut-generation} and~\ref{sec:dykstra-cut-generation} describe the recovery procedures.

\subsection{The OTBD Algorithm and Its Implementation}\label{sec:benders-iterations}

OTBD uses Algorithm~\ref{alg:otbd} to evaluate each candidate solution of the master problem. Depending on the subproblem structure, the algorithm applies Sinkhorn scaling or Bregman--Dykstra iterations to the entropy-regularized subproblem until the constraint residual is at most a prescribed tolerance $\tau_{\mathrm{OT}}>0$. Sections~\ref{sec:sinkhorn-cut-generation} and~\ref{sec:dykstra-cut-generation} describe the updates and their convergence. The algorithm then constructs the bounds $L$ and $U$ defined in Section~\ref{sec:subproblem-evaluation} and compares them with $\widehat\eta$. It returns the corresponding cut only if its violation $L-\widehat\eta$ exceeds a threshold $\tau_{\mathrm{cut}}>0$. Otherwise, if $U>\widehat\eta$, the algorithm solves the original LP subproblem to optimality. We call this step the \emph{exact fallback}. The following proposition establishes the correctness of Algorithm~\ref{alg:otbd} for subproblem evaluation.

\begin{algorithm2e}[!htbp]
\footnotesize
\SetAlgoNlRelativeSize{-1}\SetNlSty{textrm}{}{}
\SetAlgoLined\DontPrintSemicolon
\SetKwComment{tcp}{$\triangleright$\ }{}\SetCommentSty{textrm}
\SetAlCapFnt{\fontsize{9}{11}\selectfont\bfseries}\SetAlCapNameFnt{\fontsize{9}{11}\selectfont}
\SetAlgoCaptionSeparator{\hspace{6pt}}
\SetKw{Return}{return}
\KwIn{candidate solution of the master problem $(\widehat\xx,\widehat\eta)$ with $\widehat\xx\in X$, regularization parameter $\varepsilon>0$, stopping tolerance $\tau_{\mathrm{OT}}>0$, violation threshold $\tau_{\mathrm{cut}}>0$, and whether primal recovery and strengthening are enabled}
\KwOut{a violated Benders cut, or a proof that $\widehat\eta\geq Q(\widehat\xx)$ with a feasible subproblem solution}
Fix $\xx$ at $\widehat\xx$ in subproblem~\eqref{opt:transport-subproblem} and set $U\leftarrow+\infty$\;
\OTShadeStart
Apply Sinkhorn or Bregman--Dykstra iterations to the entropy-regularized subproblem with parameter $\varepsilon$ until the constraint residual is at most $\tau_{\mathrm{OT}}$\tcp*[r]{Sections~\ref{sec:sinkhorn-cut-generation}, \ref{sec:dykstra-cut-generation}}
\If{primal recovery is enabled}{
    Apply the primal recovery procedure to the last iterate\tcp*[r]{Sections~\ref{sec:sinkhorn-cut-generation}, \ref{sec:dykstra-cut-generation}}
    \If{a feasible subproblem solution $\widehat{\vec{\Pi}}$ is obtained}{
        Set $U\leftarrow\langle\vec{C},\widehat{\vec{\Pi}}\rangle$\;
    }
}
Obtain $(\vec\varphi,\vec\lambda)\in\mathcal{D}_{\vec{C}}$ from the last iterate, with strengthening if enabled\tcp*[r]{Sections~\ref{sec:balanced-cut-strengthening}, \ref{sec:constrained-cut-strengthening}}
Set $L\leftarrow\ell_{\vec\varphi,\vec\lambda}(\widehat\xx)$\OTShadeEnd\tcp*[r]{Equation~\eqref{eq:benders-affine-lower-bound}}
\uIf{$L>\widehat\eta+\tau_{\mathrm{cut}}$}{
    \Return the violated cut $\eta\geq\ell_{\vec\varphi,\vec\lambda}(\xx)$, together with $\widehat{\vec{\Pi}}$ if it was recovered\;
}
\uElseIf{$U\leq\widehat\eta$}{
    \Return that no violated cut exists, together with $\widehat{\vec{\Pi}}$\;
}
\Else{
    Exact fallback: solve the original LP subproblem~\eqref{opt:transport-subproblem} for optimal primal and dual solutions $\vec{\Pi}^\star$ and $(\vec\varphi^\star,\vec\lambda^\star)$\;
    \uIf{$Q(\widehat\xx)>\widehat\eta$}{
        \Return the violated cut $\eta\geq\ell_{\vec\varphi^\star,\vec\lambda^\star}(\xx)$, together with $\vec{\Pi}^\star$\;
    }
    \Else{
        \Return that no violated cut exists, together with $\vec{\Pi}^\star$\;
    }
}
\caption{Subproblem evaluation in OTBD. Shaded steps run on the GPU.}
\label{alg:otbd}
\end{algorithm2e}

\begin{proposition}[Correctness of subproblem evaluation]\label{prop:otbd-evaluation-correctness}
Whenever Algorithm~\ref{alg:otbd} terminates at a candidate solution $(\widehat\xx,\widehat\eta)$ with $\widehat\xx\in X$, it either returns a valid Benders cut violated by $(\widehat\xx,\widehat\eta)$ or establishes that $\widehat\eta\geq Q(\widehat\xx)$. In the latter case, it returns a feasible subproblem solution with transport cost at most $\widehat\eta$, obtained through primal recovery or exact fallback.
\end{proposition}

\paragraph{Use within Benders decomposition.}
Algorithm~\ref{alg:otbd} can be used in an iterative or a callback-based Benders method. An iterative method passes an optimal solution of~\eqref{opt:benders-master} to Algorithm~\ref{alg:otbd}. If a violated cut is returned, the method adds the corresponding dual solution to $\mathcal{T}$ and solves the master problem again. Otherwise, by Proposition~\ref{prop:otbd-evaluation-correctness}, $\widehat\xx$ and the returned subproblem solution form an optimal solution of~\eqref{opt:transport-milp}. A callback-based method calls Algorithm~\ref{alg:otbd} at each candidate solution with $\widehat\xx\in X$ found during a single branch-and-bound run and adds the violated cuts.

The following proposition establishes finite convergence of the iterative Benders method.

\begin{proposition}[Finite convergence]\label{prop:otbd-finite-convergence}
Suppose $X$ is bounded, $\tau_{\mathrm{cut}}>0$ is fixed, and every call to Algorithm~\ref{alg:otbd} terminates. The iterative method terminates after finitely many iterations with an optimal solution of~\eqref{opt:transport-milp}. The callback-based method adds only finitely many distinct cuts if each candidate solution that generates a new cut satisfies all previously added cuts.
\end{proposition}

\citet[Theorem~2]{vanackooij2016inexact} count improvements at repeated points in a finite domain. Here, the right-hand sides can vary continuously, so we compare cut values at the vertices of $\operatorname{conv}(X)$. This argument applies to any valid affine cuts whose violations exceed $\tau_{\mathrm{cut}}$ at candidate solutions satisfying all earlier cuts. When $0<Q(\widehat\xx)-\widehat\eta\leq\tau_{\mathrm{cut}}$, the exact fallback can use any optimal dual solution to generate a violated cut.
\begin{figure}[!htbp]
\centering
\caption{CPU--GPU workflow of OTBD.}
\label{fig:cpu-gpu-workflow}
\includegraphics[width=\linewidth]{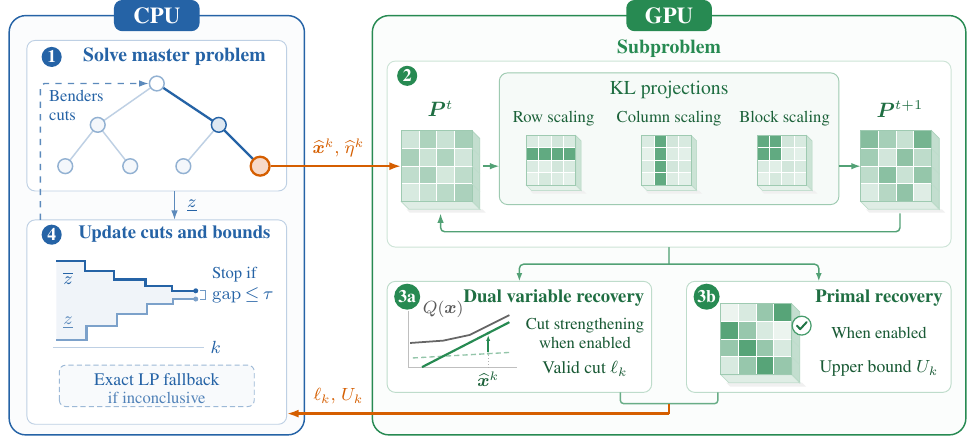}
\FloatNote{Here, $\vec P^t$ denotes the array representation of the primal iterate after $t$ row, column, or constraint block updates, and $k$ indexes the candidates evaluated by Algorithm~\ref{alg:otbd}. Each update applies one of the projections shown. The GPU computations for candidate $k$ produce the cut $\eta\geq\ell_k(\xx)$ and the primal upper bound $U_k$, with $U_k=+\infty$ if no feasible subproblem solution is recovered.}
\end{figure}

\paragraph{GPU-accelerated implementation.}
The shaded steps of Algorithm~\ref{alg:otbd} use sums and minima over rows, columns, or constraint groups, together with componentwise array operations. These operations are well suited to GPU execution: independent entries or disjoint groups within an update can be processed in parallel. The cost data and working arrays are allocated once and reused across subproblem evaluations. Only the marginal and capacity data change with the candidate solution.

The workflow in Figure~\ref{fig:cpu-gpu-workflow} assigns the shaded steps of Algorithm~\ref{alg:otbd} to the GPU. The CPU solves the master problem and uses the cut coefficients and any primal upper bound returned by the GPU to decide whether a violated cut exists. If $L\leq\widehat\eta+\tau_{\mathrm{cut}}$ and $U>\widehat\eta$, the CPU solves the original LP subproblem to resolve the evaluation. The CPU adds violated cuts to the master problem. 

\section{OTBD for Balanced OT Subproblems}\label{sec:balanced-transport}

We begin with balanced OT, the classical OT problem~\citep{hitchcock1941distribution,kantorovich1942translocation}. Each origin has a supply, each destination has a demand, and total supply equals total demand. There are two sets of \emph{marginal constraints}: the flow leaving each origin equals its supply, and the flow entering each destination equals its demand. Algorithm~\ref{alg:otbd} uses Sinkhorn scaling for this model. The rest of this section develops the cut generation, gap analysis, and cut strengthening outlined in Section~\ref{sec:regularized-cuts-bounds}.

\subsection{Model Formulation}\label{sec:balanced-formulation}
We specialize subproblem~\eqref{opt:transport-subproblem} to the balanced OT model. Let $\mathcal{I}$ and $\mathcal{J}$ index origins and destinations, with $I=|\mathcal{I}|$ and $J=|\mathcal{J}|$. Here, $\mathcal{A}=\mathcal{I}\times\mathcal{J}$, so $n'=IJ$. We arrange the subproblem variables and costs as matrices $\vec\Pi=(\Pi_{ij})\in\mathbb R_+^{I\times J}$ and $\vec C=(C_{ij})\in\mathbb R^{I\times J}$, respectively. Row $i$ of $\vec\Pi$ contains the flows leaving origin $i$ and column $j$ contains the flows entering destination $j$. Every origin can ship to every destination at a finite cost. For supplies $\vec a\in\mathbb R_+^I$ and demands $\vec b\in\mathbb R_+^J$ with $\one^\top\vec a=\one^\top\vec b>0$, the feasible set is
\[
\mathcal{U}(\vec a,\vec b)=\{\vec\Pi\geq\vzero\mid\vec\Pi\one=\vec a,\ \vec\Pi^\top\one=\vec b\}.
\]
We call $\vec a$ and $\vec b$ the row and column marginals and write the corresponding subproblem value as $\mathcal{Q}(\vec a,\vec b)$.
We partition the dual variables into row and column components, denoted in this section by $\vec\varphi$ and $\vec\psi$, respectively. The dual feasible region of the original subproblem and its optimal value are
\[\mathcal{D}_{\vec C}=\left\{(\vec\varphi,\vec\psi)\in\mathbb R^{I}\times\mathbb R^{J}\;\middle|\;\varphi_i+\psi_j\leq C_{ij}\quad\forall i\in\mathcal{I},\ j\in\mathcal{J}\right\}, \quad \mathcal{Q}(\vec a,\vec b)=\max_{(\vec\varphi,\vec\psi)\in\mathcal{D}_{\vec C}}\{\vec a^\top\vec\varphi+\vec b^\top\vec\psi\}.\]

In subproblem~\eqref{opt:transport-subproblem}, the matrix $\vec E$ acts on the vector representation of $\vec\Pi$ to compute its row and column sums, and $\vec e(\xx)=(\vec a(\xx)^\top,\vec b(\xx)^\top)^\top$ collects their prescribed values. The affine marginals are $\vec a(\xx)=\vec a^{\,0}+\vec A_a\xx$ and $\vec b(\xx)=\vec b^{\,0}+\vec A_b\xx$. The vector $\vec q^{\,m}=(\one^\top,\vzero^\top)^\top$ then satisfies~\eqref{eq:equality-determined-mass} with $m(\xx)=\one^\top\vec a(\xx)$. The decisions $\xx$ affect the subproblem only through the supplies and demands. The general feasible set $\mathcal{F}$ therefore takes the matrix form $\mathcal{U}(\vec a(\xx),\vec b(\xx))$, and $Q(\xx)=\mathcal{Q}(\vec a(\xx),\vec b(\xx))$. For a fixed $\widehat\xx\in X$, we use $\vec a=\vec a(\widehat\xx)$, $\vec b=\vec b(\widehat\xx)$, and $m=m(\widehat\xx)$ in the rest of this section, with $\bar{\vec a}=\vec a/m$ and $\bar{\vec b}=\vec b/m$.

\subsection{Benders Cuts and Bounds from Sinkhorn Iterates}\label{sec:sinkhorn-cut-generation}

\paragraph{Entropy-regularized value function.}
The normalized matrix is $\vec P=\vec\Pi/m$. For $\varepsilon>0$, the regularized value function in~\eqref{opt:regularized-subproblem} becomes
\begin{equation}\label{opt:balanced-regularized-subproblem}
\mathcal{Q}_\varepsilon(\vec a,\vec b)
=m\min_{\vec P\in\mathcal{U}(\bar{\vec a},\bar{\vec b})}\left\{\langle\vec C,\vec P\rangle-\varepsilon H(\vec P)\right\}
=\varepsilon m+m\min_{\vec P\in\mathcal{U}(\bar{\vec a},\bar{\vec b})}\left\{\langle\vec C,\vec P\rangle+\varepsilon\sum_{i,j}P_{ij}(\log P_{ij}-1)\right\}.
\end{equation}
Unit mass equates the two expressions, and the second form simplifies differentiation \citep{peyre2019computational}. Continuity and strict convexity on the nonempty compact feasible set give the unique minimizer $\vec P^\varepsilon$.

\paragraph{Zero marginals.}
Define $\mathcal{I}_+=\mathcal{I}_+(\widehat\xx)=\{i\in\mathcal{I}\mid a_i>0\}$ and $\mathcal{J}_+=\mathcal{J}_+(\widehat\xx)=\{j\in\mathcal{J}\mid b_j>0\}$, and call $\mathcal{I}_+\times\mathcal{J}_+$ the \emph{active support}. Every feasible solution is zero outside the active support, so the problem restricted to the active support has the same original and regularized values as the full problem. Without this restriction, a Sinkhorn update would set the scaling factor of each zero marginal to zero and its dual variable to $-\infty$. Apart from the recovery of omitted dual variables below, the rest of this section and its proofs use $\mathcal{I}$, $\mathcal{J}$, $\vec a$, $\vec b$, and $\vec C$ for the restricted problem.

\paragraph{Sinkhorn updates.}
Positive marginals and finite costs imply $\vec P^\varepsilon>\vzero$, and the first-order conditions of the second minimization problem in~\eqref{opt:balanced-regularized-subproblem} give the scaling form $\vec P^\varepsilon=\diag(\vec r)\vec K\diag(\vec s)$ with $\vec r,\vec s>\vzero$ and $K_{ij}\coloneqq\exp(-C_{ij}/\varepsilon)$. Starting from $\vec s^0>\vzero$, Sinkhorn scaling alternates between the row and column updates
\[
\vec r\leftarrow\bar{\vec a}\oslash(\vec K\vec s),\qquad
\vec s\leftarrow\bar{\vec b}\oslash(\vec K^\top\vec r).
\]
We call each row or column update a \emph{marginal update} and denote the scaling vectors after $t$ marginal updates by $(\vec r^t,\vec s^t)$. Each update requires only a matrix--vector product and componentwise scaling. The primal iterate and associated dual variables are
\begin{align}\label{eq:sinkhorn-state}
\vec P^t=\diag(\vec r^t)\vec K\diag(\vec s^t),\qquad
\vec \varphi^t=\varepsilon\log \vec r^t,\qquad
\vec \psi^t=\varepsilon\log \vec s^t.
\end{align}
A row update enforces $\vec P^t\one=\bar{\vec a}$, whereas a column update enforces $(\vec P^t)^\top\one=\bar{\vec b}$. Thus, every iterate has unit mass.
For fixed $\varepsilon>0$, the iterates $\vec P^t$ converge to $\vec P^\varepsilon$~\citep{sinkhorn1964relationship,peyre2019computational}.

\paragraph{Valid cuts from any intermediate iterate.}
After every completed marginal update, $\vec P^t$ has unit mass, so $P^t_{ij}\leq1$. The scaling form in~\eqref{eq:sinkhorn-state} gives
\begin{align*}
\varphi_i^t+\psi_j^t=C_{ij}+\varepsilon\log P^t_{ij}\leq C_{ij}
\qquad \forall i\in\mathcal{I},\ j\in\mathcal{J}.
\end{align*}
Thus, $(\vec\varphi^t,\vec\psi^t)$ is feasible for the original dual problem on the active support~\citep[Section~4.5]{peyre2019computational}. If all marginals at $\widehat\xx$ are positive, the active support is the full support, and holding the dual variables fixed gives the valid \emph{Sinkhorn cut} $\eta\geq\ell^t(\xx)\coloneqq\vec a(\xx)^\top\vec\varphi^t+\vec b(\xx)^\top\vec\psi^t$ for every $\xx\in X$.

\paragraph{Recovery of omitted dual variables.}
When some marginals vanish at $\widehat\xx$, the restricted computation omits the corresponding dual variables. Those marginals may become positive at another $\xx\in X$, so a valid cut requires recovery on the full index sets $\mathcal{I},\mathcal{J}$.

\begin{proposition}[Dual recovery for zero marginals]
\label{prop:zero-marginal-dual-recovery}
Fix $\widehat\xx\in X$
and let $(\vec\varphi^+,\vec\psi^+)$ be dual feasible on
$\mathcal{I}_+\times\mathcal{J}_+$.
Keep these dual variables and recover the missing coordinates
in the following order:
\begin{equation}\label{eq:zero-marginal-dual-recovery}
\widetilde{\varphi}_i =
\begin{cases}
\varphi_i^+
& \forall i\in\mathcal{I}_+, \\
\displaystyle\min_{j\in\mathcal{J}_+}(C_{ij}-\psi_j^+)
& \forall i\in\mathcal{I}\setminus\mathcal{I}_+,
\end{cases}
\qquad
\widetilde{\psi}_j =
\begin{cases}
\psi_j^+
& \forall j\in\mathcal{J}_+, \\
\displaystyle\min_{i\in\mathcal{I}}(C_{ij}-\widetilde{\varphi}_i)
& \forall j\in\mathcal{J}\setminus\mathcal{J}_+.
\end{cases}
\end{equation}
The recovered pair is a feasible solution of the full dual problem and defines the valid Benders cut $\eta\geq\widetilde\ell(\xx)$, where $\widetilde\ell(\xx)\coloneqq\vec a(\xx)^\top\widetilde{\vec\varphi}+\vec b(\xx)^\top\widetilde{\vec\psi}\leq Q(\xx)$ for every $\xx\in X$. Its value at $\widehat\xx$ equals that of $(\vec\varphi^+,\vec\psi^+)$, because the added dual variables multiply zero marginals.\end{proposition}

Each minimum in~\eqref{eq:zero-marginal-dual-recovery} is the largest feasible value of the recovered dual variable with the active dual variables fixed. Lowering it alone would lower the cut value wherever that marginal is positive. 

\paragraph{Constructing a feasible subproblem solution.}
To obtain an upper bound on $Q(\widehat\xx)$, we round $\vec P^t$ with the procedure of \citet{altschuler2017near}. It scales down the rows and then the columns whose sums exceed $\bar{\vec a}$ and $\bar{\vec b}$, and then restores both marginals. The rounded matrix $\widehat{\vec P}$ satisfies $\norm{\widehat{\vec P}-\vec P^t}_1\leq\norm{\vec P^t\one-\bar{\vec a}}_1+\norm{(\vec P^t)^\top\one-\bar{\vec b}}_1$~\citep[Remark~4.6]{peyre2019computational}, so the upper bound $U=m\langle\vec C,\widehat{\vec P}\rangle$ converges to $m\langle\vec C,\vec P^\varepsilon\rangle$ as $\vec P^t\to\vec P^\varepsilon$. To obtain the feasible subproblem solution $\widehat{\vec{\Pi}}$ used in Algorithm~\ref{alg:otbd}, we multiply the rounded entries by $m$ and insert zeros outside the active support. Appendix~\ref{app:balanced-primal-recovery} gives the formulas.

\subsection{Cut Gaps and Regularization Bias}\label{sec:balanced-gap-analysis}

A valid cut need not be violated at the current candidate solution of the master problem. To examine this limitation, we let $\mathcal{L}^t(\vec a,\vec b)\coloneqq\vec a^\top\vec\varphi^t+\vec b^\top\vec\psi^t$ denote the cut value at the generating point $\widehat\xx$. The following dual representation shows that $\mathcal{L}^t(\vec a,\vec b)$ cannot exceed the regularized value $\mathcal{Q}_\varepsilon(\vec a,\vec b)$.

Define the exponential sum $\Xi_\varepsilon$ and the regularized dual feasible set $\mathcal{D}_{\vec C,\varepsilon}$ on the active support by
\[
\Xi_\varepsilon(\vec\varphi,\vec\psi)\coloneqq\sum_{i,j}\exp\!\left(\frac{\varphi_i+\psi_j-C_{ij}}{\varepsilon}\right),\qquad
\mathcal{D}_{\vec C,\varepsilon}\coloneqq\{(\vec\varphi,\vec\psi)\mid\Xi_\varepsilon(\vec\varphi,\vec\psi)\leq1\}.
\]
The representation follows from the entropic dual problem of \citet[Proposition~4.4]{peyre2019computational} under our entropy and mass conventions.

\begin{proposition}[Dual representation of the regularized value function]\label{prop:balanced-regularized-duality}
For every $\varepsilon>0$ and positive balanced marginals $(\vec a,\vec b)$,
\begin{equation}\label{opt:balanced-regularized-dual}
\mathcal{Q}_\varepsilon(\vec a,\vec b)=\max_{(\vec\varphi,\vec\psi)\in\mathcal{D}_{\vec C,\varepsilon}}\left\{\vec a^\top\vec\varphi+\vec b^\top\vec\psi\right\}.
\end{equation}
Moreover, $\mathcal{D}_{\vec C,\varepsilon}\subseteq\mathcal{D}_{\vec C}$. Hence, every point in $\mathcal{D}_{\vec C,\varepsilon}$ yields an affine lower bound for both the regularized and original subproblem value functions on the active support.
\end{proposition}

By~\eqref{eq:sinkhorn-state}, $\Xi_\varepsilon(\vec\varphi^t,\vec\psi^t)=\sum_{i,j}P^t_{ij}=1$ after every completed marginal update. Proposition~\ref{prop:balanced-regularized-duality} gives
\[
\mathcal{L}^t(\vec a,\vec b)\leq \mathcal{Q}_\varepsilon(\vec a,\vec b)\leq \mathcal{Q}(\vec a,\vec b).
\]
We measure the quality of the cut by the \emph{cut gap} $\mathcal{Q}(\vec a,\vec b)-\mathcal{L}^t(\vec a,\vec b)$, the difference between the original subproblem value and the cut value at $\widehat\xx$.

\paragraph{Decomposition of the gap.}
Define the \emph{regularization bias} by $\mathcal{B}_\varepsilon(\vec a,\vec b)\coloneqq \mathcal{Q}(\vec a,\vec b)-\mathcal{Q}_\varepsilon(\vec a,\vec b)$. The following theorem separates the cut gap into this bias and a KL term that decays as Sinkhorn scaling converges.

\begin{theorem}[Exact decomposition of the gap]\label{thm:balanced-gap-decomposition}
Fix positive balanced marginals $(\vec a,\vec b)$ of mass $m$, and let $(\vec\varphi^t,\vec\psi^t,\vec P^t)$ be the Sinkhorn state after a completed marginal update in~\eqref{eq:sinkhorn-state}. Let $\vec P^\varepsilon$ be the unique minimizer in~\eqref{opt:balanced-regularized-subproblem} at the same regularization parameter $\varepsilon$. Then
\begin{subequations}\label{eq:balanced-gap-decomposition}
\begin{align}
\mathcal{Q}_\varepsilon(\vec a,\vec b)-\mathcal{L}^t(\vec a,\vec b)
&=
\varepsilon m\KL(\vec P^\varepsilon\mathbin\|\vec P^t), \label{eq:balanced-regularized-gap}\\
\mathcal{Q}(\vec a,\vec b)-\mathcal{L}^t(\vec a,\vec b)
&=
\mathcal{B}_\varepsilon(\vec a,\vec b)
+
\varepsilon m\KL(\vec P^\varepsilon\mathbin\|\vec P^t). \label{eq:balanced-original-gap}
\end{align}
\end{subequations}
The matrix $\vec P^\varepsilon$ is also the unique minimizer of $\KL(\vec P\mathbin\|\vec P^t)$ over $\mathcal{U}(\bar{\vec a},\bar{\vec b})$.
\end{theorem}

The cut value at $\widehat\xx$ increases monotonically along the Sinkhorn iterations. A row update multiplies $\vec r$ by $\bar{\vec a}\oslash(\vec P^t\one)$ and leaves $\vec\psi$ unchanged, so $\mathcal{L}^{t+1}-\mathcal{L}^t=\varepsilon m\KL(\bar{\vec a}\mathbin\|\vec P^t\one)$, and column updates behave symmetrically. The same increment measures the progress of Sinkhorn scaling in the analysis of \citet{altschuler2017near}. Since $\vec P^t\to\vec P^\varepsilon$, the KL term in~\eqref{eq:balanced-original-gap} decays to zero, so $\mathcal{L}^t(\vec a,\vec b)$ increases to $\mathcal{Q}_\varepsilon(\vec a,\vec b)$ without exceeding it, and $\mathcal{Q}(\vec a,\vec b)-\mathcal{L}^t(\vec a,\vec b)\to\mathcal{B}_\varepsilon(\vec a,\vec b)$.

\paragraph{Regularization bias.}
To quantify the cut gap that remains after Sinkhorn convergence at a fixed $\varepsilon$, we bound the regularization bias $\mathcal{B}_\varepsilon(\vec a,\vec b)$ on both sides using the marginal entropies $H(\bar{\vec a})$ and $H(\bar{\vec b})$.

\begin{proposition}[Bounds on regularization bias]\label{cor:balanced-regularization-bias}
Fix positive balanced marginals $(\vec a,\vec b)$ of mass $m$. Over $\vec P\in\mathcal{U}(\bar{\vec a},\bar{\vec b})$ satisfying $m\langle\vec C,\vec P\rangle=\mathcal{Q}(\vec a,\vec b)$, let $\vec P^0$ maximize $H(\vec P)$ and set $H^\star\coloneqq H(\vec P^0)$. Then
\begin{equation}\label{eq:balanced-regularization-bias-bounds}
\varepsilon m\max\{H(\bar{\vec a}),H(\bar{\vec b})\}
\leq
\varepsilon m H^\star
\leq
\mathcal{B}_\varepsilon(\vec a,\vec b)
\leq
\varepsilon m[H(\bar{\vec a})+H(\bar{\vec b})]
\leq
\varepsilon m\log n'.
\end{equation}
For fixed $(\vec a,\vec b,\vec C)$, $\mathcal{B}_\varepsilon(\vec a,\vec b)=\varepsilon mH^\star+o(\varepsilon)$ as $\varepsilon\downarrow0$.
\end{proposition}

The entropies $H^\star$ and $H(\bar{\vec a})+H(\bar{\vec b})$ in~\eqref{eq:balanced-regularization-bias-bounds} are those of the limits of $\vec P^\varepsilon$ as $\varepsilon\downarrow0$ and as $\varepsilon\to\infty$, respectively~\citep[Proposition~4.1]{peyre2019computational}. These limits are $\vec P^0$ and $\bar{\vec a}\bar{\vec b}^\top$, the element of $\mathcal{U}(\bar{\vec a},\bar{\vec b})$ with the largest entropy. The last inequality uses the cardinality $n'=|\mathcal{A}|$ of the original index set defined in Section~\ref{sec:model-formulation}. The regularization bias differs from the suboptimality $m\langle\vec C,\vec P^\varepsilon\rangle-\mathcal{Q}(\vec a,\vec b)$ of the regularized solution and from its distance to the optimal face, which \citet{cominetti1994exponential} and \citet{weed2018explicit} bound by quantities that decay exponentially in $1/\varepsilon$ once $\varepsilon$ is sufficiently small. Thus, the regularized solution can be nearly optimal while the cut value at convergence remains $\varepsilon mH^\star+o(\varepsilon)$ below $\mathcal{Q}$.

\paragraph{A computable bound on the gap.}
The decomposition depends on the unknown quantities $\mathcal{Q}$, $\mathcal{Q}_\varepsilon$, and $\vec P^\varepsilon$. Primal recovery supplies a feasible normalized solution $\widehat{\vec P}$ whose transport cost $U=m\langle\vec C,\widehat{\vec P}\rangle$ bounds $\mathcal{Q}$ from above. The following corollary bounds the cut gap by the \emph{computable gap} $U-\mathcal{L}^t$ and expresses this gap in terms of $\vec P^t$ and $\widehat{\vec P}$.

\begin{corollary}[Computable bound on the gap]\label{cor:balanced-computable-gap}
Under the conditions of Theorem~\ref{thm:balanced-gap-decomposition}, let $\widehat{\vec P}\in\mathcal{U}(\bar{\vec a},\bar{\vec b})$ have transport cost $U=m\langle\vec C,\widehat{\vec P}\rangle$. Then
\begin{equation}\label{eq:balanced-computable-gap}
0\leq \mathcal{Q}(\vec a,\vec b)-\mathcal{L}^t(\vec a,\vec b)
\leq g^t\coloneqq U-\mathcal{L}^t(\vec a,\vec b)
=\varepsilon m\left[H(\widehat{\vec P})+\KL(\widehat{\vec P}\mathbin\|\vec P^t)\right].
\end{equation}
\end{corollary}

The quantity $g^t$ is the width of the interval $[L,U]$ used for subproblem evaluation in Section~\ref{sec:subproblem-evaluation}. Since $g^t=(\mathcal{Q}-\mathcal{L}^t)+(U-\mathcal{Q})$, it includes both the gap $\mathcal{Q}-\mathcal{L}^t$ and the suboptimality of the feasible primal solution. When $\widehat{\vec P}$ is obtained by rounding $\vec P^t$, $U-\mathcal{Q}$ converges to the suboptimality of the regularized solution, whereas $\mathcal{Q}-\mathcal{L}^t$ converges to $\mathcal{B}_\varepsilon(\vec a,\vec b)=\varepsilon mH^\star+o(\varepsilon)$. Hence, for small $\varepsilon$, most of $g^t$ lies below $\mathcal{Q}$ near convergence. Because the chain rule of entropy gives $H(\widehat{\vec P})\geq\max\{H(\bar{\vec a}),H(\bar{\vec b})\}$ for every $\widehat{\vec P}\in\mathcal{U}(\bar{\vec a},\bar{\vec b})$, the computable gap of an unstrengthened cut stays at least $\varepsilon m\max\{H(\bar{\vec a}),H(\bar{\vec b})\}$.

\paragraph{Cut gaps in the two-depot example.}
The following example illustrates Theorem~\ref{thm:balanced-gap-decomposition}, Proposition~\ref{cor:balanced-regularization-bias}, and Corollary~\ref{cor:balanced-computable-gap}. Section~\ref{sec:balanced-cut-strengthening} uses the same example.

\begin{figure}[htbp]
\centering
\caption{Sinkhorn iterates and cut gaps in the two-depot example.}
\label{fig:balanced-dual-geometry}
\includegraphics[width=\linewidth]{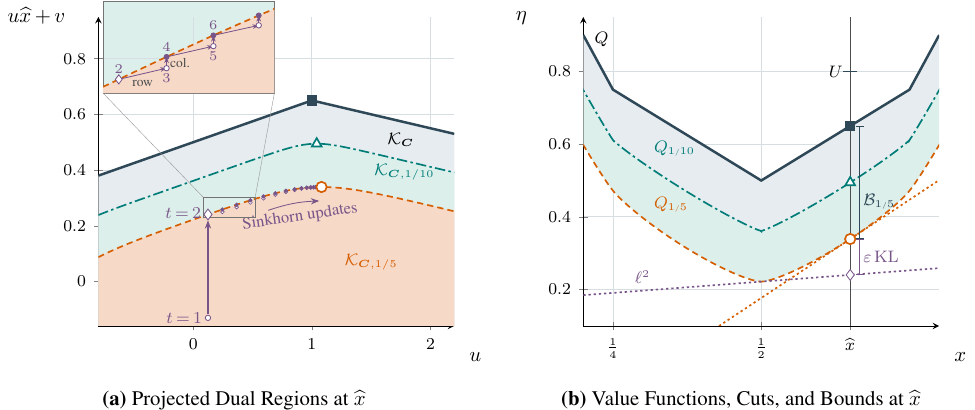}
\end{figure}

\begin{example}[Two-depot OT]\label{ex:two-depot}
Two depots at positions $0$ and $3$ on a line serve four customers at positions $0,1,2,3$, each with demand $1/4$. The master problem variable $x\in[0,1]$ splits one unit of supply between the depots, so $\vec a(x)=(x,1-x)^\top$, $\vec b(x)=\tfrac14(1,1,1,1)^\top$, and $m=1$. With unit costs equal to distances,
\[
\vec C=\begin{bmatrix}0&1&2&3\\3&2&1&0\end{bmatrix},
\qquad
Q(x)=\bigl|x-\tfrac14\bigr|+\bigl|x-\tfrac12\bigr|+\bigl|x-\tfrac34\bigr|.
\]
At $\widehat x=0.65$, we run Sinkhorn scaling with $\varepsilon=1/5$, starting from $\vec s^0=\one$.

Figure~\ref{fig:balanced-dual-geometry}(a) illustrates Proposition~\ref{prop:balanced-regularized-duality} in the space of dual variables. It plots each dual feasible pair, whose cut is $ux+v$, by its slope $u$ and its value $u\widehat x+v$ at $\widehat x$. The regions $\mathcal{K}_{\vec C}$ and $\mathcal{K}_{\vec C,\varepsilon}$ for $\varepsilon\in\{1/10,1/5\}$ are the images of $\mathcal{D}_{\vec C}$ and $\mathcal{D}_{\vec C,\varepsilon}$. The Sinkhorn points rise toward the top of $\mathcal{K}_{\vec C,1/5}$ at height $Q_{1/5}(\widehat x)\approx0.34$, which lies $0.31$ below the top of $\mathcal{K}_{\vec C}$ at height $Q(\widehat x)=0.65$.

Figure~\ref{fig:balanced-dual-geometry}(b) shows the decomposition of Theorem~\ref{thm:balanced-gap-decomposition} at $\widehat x$ as vertical distances. After one full cycle, $t=2$, the cut value is $0.24$, with a gap consisting of a KL term of $0.10$ and a regularization bias of $0.31$. Further Sinkhorn updates remove only the KL term, but the bias remains. The bias lies within the marginal-entropy bounds $0.28$ and $0.41$ of Proposition~\ref{cor:balanced-regularization-bias} and equals $\varepsilon H^\star$ at the displayed precision. Rounding $\vec P^2$ gives the primal upper bound $U\approx0.80$. By Corollary~\ref{cor:balanced-computable-gap}, the computable gap is $g^2=U-\ell^2(\widehat x)\approx0.56$, and $0.41$ of this gap lies below $Q(\widehat x)$.
\Halmos\end{example}

\subsection{Strengthening in the Original Dual Feasible Region}\label{sec:balanced-cut-strengthening}

One way to obtain a stronger cut at $\widehat\xx$ is to use a smaller $\varepsilon$. This reduces the regularization bias but can slow Sinkhorn convergence and cause the kernel entries $\exp(-C_{ij}/\varepsilon)$ to underflow. For fixed $\varepsilon$, the Sinkhorn dual variables lie in the regularized dual feasible set $\mathcal{D}_{\vec C,\varepsilon}$, so their cut value at $\widehat\xx$ is at most $Q_\varepsilon(\widehat\xx)$. Cut validity requires only a point of the larger set $\mathcal{D}_{\vec C}$, the dual feasible region of the original subproblem. We use the reduced costs of the original subproblem to increase the cut value. 

\paragraph{Feasible increases in the dual variables.}
Increasing the row and column dual variables by $\vec\zeta\geq\vzero$ and $\vec\xi\geq\vzero$ raises the cut value at $\widehat\xx$ by $\vec a^\top\vec\zeta+\vec b^\top\vec\xi\geq0$. The reduced costs
\[
\Sigma_{ij}^t\coloneqq C_{ij}-\varphi_i^t-\psi_j^t=-\varepsilon\log P^t_{ij},
\qquad\forall i\in\mathcal{I},\ j\in\mathcal{J}
\]
limit these increases: the increased dual variables stay in $\mathcal{D}_{\vec C}$ if and only if $\zeta_i+\xi_j\leq\Sigma_{ij}^t$ for all $(i,j)$. Therefore, with column dual variables fixed, a common row increase can be as large as $\delta_t\coloneqq\min_{i,j}\Sigma_{ij}^t=-\varepsilon\log\max_{i,j}P^t_{ij}$. It raises the cut value by $m'\delta_t$ at every balanced pair of marginals of mass $m'$ on the active support, not only at $(\vec a,\vec b)$. 

\paragraph{Successive $c$-transforms.}
Each row can use its own minimum reduced cost, $\min_j\Sigma_{ij}^t$, rather than the minimum over the entire support. This gives the discrete $c$-transform~\citep[Section~3.2]{peyre2019computational}. A subsequent column transform uses the updated reduced costs. The following proposition states the feasibility properties and then bounds the gain and remaining cut gap in parts~\ref{part:successive-c-transforms-gain} and~\ref{part:successive-c-transforms-gap}.

\begin{proposition}[Cut strengthening by successive $c$-transforms]\label{prop:successive-c-transforms}
For the Sinkhorn state in~\eqref{eq:sinkhorn-state}, set
\begin{align}\label{eq:row-first-c-transforms}
\varphi_i^c\coloneqq\min_{j\in\mathcal{J}}\{C_{ij}-\psi_j^t\},\qquad
\psi_j^{cc}\coloneqq\min_{i\in\mathcal{I}}\{C_{ij}-\varphi_i^c\}
\end{align}
for all $i\in\mathcal{I}$ and $j\in\mathcal{J}$.
\begin{enumerate}[label=(\alph*),ref=(\alph*),leftmargin=*,itemsep=2pt,topsep=2pt]
\item\label{part:successive-c-transforms-fixed-point} Both $(\vec\varphi^c,\vec\psi^t)$ and $(\vec\varphi^c,\vec\psi^{cc})$ lie in $\mathcal{D}_{\vec C}$, and further $c$-transforms leave $(\vec\varphi^c,\vec\psi^{cc})$ unchanged.
\item\label{part:successive-c-transforms-domination} For every nonnegative balanced pair $(\vec a',\vec b')$ of mass $m'$ on the active support,
\[
\mathcal{L}^{cc}(\vec a',\vec b')\coloneqq(\vec a')^\top\vec\varphi^c+(\vec b')^\top\vec\psi^{cc}\geq \mathcal{L}^t(\vec a',\vec b')+m'\delta_t,
\]
where $\mathcal{L}^t(\vec a',\vec b')\coloneqq(\vec a')^\top\vec\varphi^t+(\vec b')^\top\vec\psi^t$.
\item\label{part:successive-c-transforms-gain} At $\widehat\xx$, the gain $G^{cc}\coloneqq \mathcal{L}^{cc}(\vec a,\vec b)-\mathcal{L}^t(\vec a,\vec b)$ satisfies $G^{cc}\geq\varepsilon m\bigl[H(\bar{\vec a})+\KL(\bar{\vec a}\mathbin\|\vec P^t\one)\bigr]$.
\item\label{part:successive-c-transforms-gap} Consequently,
\begin{equation}\label{eq:strengthened-cut-bounds}
\begin{aligned}
\mathcal{L}^{cc}(\vec a,\vec b)&\geq \mathcal{Q}_\varepsilon(\vec a,\vec b)+\varepsilon m\bigl[H(\bar{\vec a})+\KL(\bar{\vec a}\mathbin\|\vec P^t\one)-\KL(\vec P^\varepsilon\mathbin\|\vec P^t)\bigr],\\
\mathcal{Q}(\vec a,\vec b)-\mathcal{L}^{cc}(\vec a,\vec b)&\leq\varepsilon m\bigl[H(\bar{\vec b})+\KL(\vec P^\varepsilon\mathbin\|\vec P^t)\bigr].
\end{aligned}
\end{equation}
\end{enumerate}
Column-first transforms $\psi_j^c\coloneqq\min_i\{C_{ij}-\varphi_i^t\}$ and $\varphi_i^{cc}\coloneqq\min_j\{C_{ij}-\psi_j^c\}$ satisfy \ref{part:successive-c-transforms-fixed-point}--\ref{part:successive-c-transforms-gap} symmetrically.
\end{proposition}

\begin{figure}[htbp]
\centering
\caption{Cut strengthening by $c$-transforms in the two-depot example.}
\label{fig:balanced-cut-strengthening}
\includegraphics[width=\linewidth]{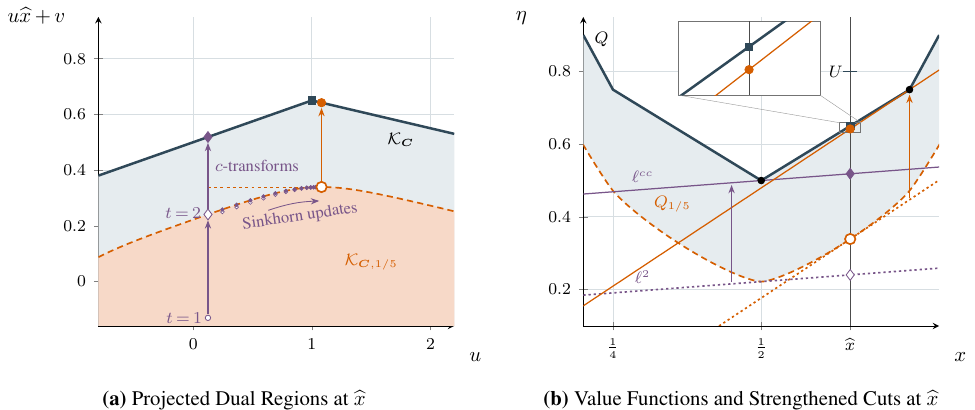}
\end{figure}

\paragraph{Consequences for separation.}
For the row-first transforms, part~\ref{part:successive-c-transforms-gap} gives $\mathcal{L}^{cc}(\vec a,\vec b)>\mathcal{Q}_\varepsilon(\vec a,\vec b)$ after sufficiently many Sinkhorn updates. This holds whenever $H(\bar{\vec a})>0$, because $\KL(\vec P^\varepsilon\mathbin\|\vec P^t)$ tends to zero. Thus, the strengthened cut $\eta\geq\ell^{cc}(\xx)\coloneqq\vec a(\xx)^\top\vec\varphi^c+\vec b(\xx)^\top\vec\psi^{cc}$ is violated at $(\widehat\xx,\widehat\eta)$ whenever $\mathcal{Q}_\varepsilon(\vec a,\vec b)\leq\widehat\eta<\mathcal{L}^{cc}(\vec a,\vec b)$. An unstrengthened Sinkhorn cut at the same $\varepsilon$ is not violated at such a candidate solution, regardless of the number of iterations. Starting from the same iterate, the row-first $c$-transforms increase the cut value by at least $\varepsilon mH(\bar{\vec a})$ more than one additional Sinkhorn row update, and each transform requires the same order of computational work as a Sinkhorn update. Remark~\ref{rem:balanced-transform-order} discusses the transform order, and Remark~\ref{rem:balanced-zero-marginal-strengthening} compares cut strengthening before and after the recovery of omitted dual variables.

For a recovered feasible solution $\widehat{\vec P}\in\mathcal{U}(\bar{\vec a},\bar{\vec b})$ with transport cost $U=m\langle\vec C,\widehat{\vec P}\rangle$, the remaining cut gap satisfies
\[
0\leq \mathcal{Q}(\vec a,\vec b)-\mathcal{L}^{cc}(\vec a,\vec b)
\leq g^{cc}\coloneqq U-\mathcal{L}^{cc}(\vec a,\vec b)
=g^t-G^{cc}.
\]
With the same upper bound $U$, strengthening reduces the computable gap by exactly $G^{cc}$.

\paragraph{Strengthening example.}
Figure~\ref{fig:balanced-cut-strengthening} illustrates the column-first $c$-transforms of Proposition~\ref{prop:successive-c-transforms} in Example~\ref{ex:two-depot}.

\addtocounter{example}{-1}
\begin{example}[Two-depot OT, continued]
Figure~\ref{fig:balanced-cut-strengthening}(a) shows the gain of Proposition~\ref{prop:successive-c-transforms}\ref{part:successive-c-transforms-gain} in the space of dual variables. At $t=2$, the transforms raise the cut value from $0.24$ to $0.52$, above the limiting unstrengthened value $Q_{1/5}(\widehat x)\approx0.34$. The KL term in Proposition~\ref{prop:successive-c-transforms}\ref{part:successive-c-transforms-gain} is zero after the column update at $t=2$, so the guarantee is $\varepsilon H(\bar{\vec b})\approx0.28$, and the gain nearly attains it. As $t$ grows, the strengthened cut value converges to approximately $0.64$, below $Q(\widehat x)=0.65$. This limit is a fixed point in the sense of Proposition~\ref{prop:successive-c-transforms}\ref{part:successive-c-transforms-fixed-point}, so a fixed point of the $c$-transforms need not solve the original dual problem.

Figure~\ref{fig:balanced-cut-strengthening}(b) shows the consequence for separation. The strengthened cut $\ell^{cc}$ is violated at every candidate solution of the master problem with $Q_{1/5}(\widehat x)\leq\widehat\eta<0.52$, whereas no unstrengthened Sinkhorn cut at the same regularization parameter is violated there. With the same upper bound $U\approx0.80$, the computable gap falls by the gain, from $g^2\approx0.56$ to $g^{cc}\approx0.28$.
\Halmos\end{example}

\section{Extension to OT Subproblems with Inequality Constraints}\label{sec:inequality-constrained-transport}

Practical applications often impose more complex constraints such as capacity constraints or bounds on individual flows in addition to marginal constraints. We extend the constructions of Section~\ref{sec:balanced-transport} to the broader class of OT subproblems with equality and inequality constraints described below. We use Bregman--Dykstra iterations to approximate the regularized solution and show how to construct valid cuts from the iterates. The additional inequalities introduce a complementary slackness term into the gap decomposition of Section~\ref{sec:balanced-gap-analysis}. We analyze this term and extend the cut-strengthening procedure to the dual variables of these constraints.

\subsection{Block Structure}\label{sec:constrained-formulation}
We return to the general formulation of subproblem~\eqref{opt:transport-subproblem}, with fixed matrices $\vec E,\vec S$, affine right-hand sides $\vec e(\xx),\vec w(\xx)$, and mass determined by~\eqref{eq:equality-determined-mass}. Each constraint $r$ now has the form $c_r\sum_{\alpha\in\mathcal{S}_r}\Pi_\alpha=e_r(\xx)$ or $c_r\sum_{\alpha\in\mathcal{S}_r}\Pi_\alpha\leq w_r(\xx)$, where $c_r>0$ and the nonempty set $\mathcal{S}_r\subseteq\mathcal{A}$ contains the indices of the variables in the constraint. We call $\mathcal{S}_r$ the \emph{group} of constraint $r$. For each constraint, the Bregman--Dykstra iterations multiply all entries in its group by the same factor, as the Sinkhorn updates of Section~\ref{sec:sinkhorn-cut-generation} rescale a whole row or column. We call a set of constraints a \emph{block} if no two of them contain the same variable. The updates for the constraints in a block then change different entries, so they can be computed in parallel, and we update each block at a time. For example, in balanced OT, the row marginal constraints form one block and the column marginal constraints form another. The marginal constraints for row~$i$ and column~$j$ both contain $\Pi_{ij}$, so they cannot be in the same block. Section~\ref{sec:dykstra-cut-generation} gives the projection formulas and describes the Bregman--Dykstra iterations. Semi-relaxed, partial, and capacity-constrained OT in Table~\ref{table:transport-applications} have constraints of this form, and Appendix~\ref{app:benchmark-formulations} shows that the benchmark subproblems of Section~\ref{sec:computational-study} do as well. 

\subsection{Benders Cuts and Bounds from Bregman--Dykstra Iterates}\label{sec:dykstra-cut-generation}

\paragraph{KL projection onto the feasible set.}
We use the notation of Section~\ref{sec:regularized-cuts-bounds}. In balanced OT, Sinkhorn scaling alternates between two KL projections. The row update finds the matrix closest in KL divergence to the current iterate among all matrices with the prescribed row sums, and the column update does the same for the column sums. With the additional constraints of Section~\ref{sec:constrained-formulation}, the same idea applies: each update enforces one block of constraints by KL projection.

Define $K_\alpha=\exp(-C_\alpha/\varepsilon)$. For any nonnegative array $\vec P$ of unit mass,
\[
\langle\vec C,\vec P\rangle-\varepsilon H(\vec P)
=\varepsilon\KL(\vec P\mathbin\|\vec K)
+\varepsilon\left(1-\sum_{\alpha\in\mathcal A}K_\alpha\right).
\]
The last term is independent of $\vec P$. Thus, minimizing the regularized objective is equivalent to finding the feasible solution closest to $\vec K$ in KL divergence~\citep{bregman1967relaxation,benamou2015iterative}:
\[
\vec P^\varepsilon
=\arg\min_{\vec P\in\mathcal F(\bar{\vec e},\bar{\vec w})}
\KL(\vec P\mathbin\|\vec K).
\]
This minimizer is unique because the objective is continuous and strictly convex on the nonempty compact feasible set.
The feasible set $\mathcal F(\bar{\vec e},\bar{\vec w})$ is the intersection of the feasible sets for the individual blocks. To compute the projection onto this intersection, we use the Bregman--Dykstra iterations described below, which require only a KL projection onto one block at a time. For a positive array $\vec Z$ and a nonempty closed convex set $\Gamma\subseteq\mathbb R_+^{\mathcal A}$, we write this projection as
\[
\operatorname{Proj}^{\rm KL}_{\Gamma}(\vec Z)
\coloneqq\arg\min_{\vec P\in\Gamma}\KL(\vec P\mathbin\|\vec Z).
\]

\paragraph{Zero right-hand sides and omitted dual variables.}
A constraint whose right-hand side is zero at $\widehat\xx$ forces the variables in its group to zero. We remove those variables and constraints from the computation, so every remaining right-hand side is positive. In the rest of this section, $\mathcal{A}$, $\vec E$, $\vec S$, $\vec e$, $\vec w$, and $\vec{C}$ refer to this restricted problem, which has the same original and regularized values as the full problem. As with zero marginals in Section~\ref{sec:sinkhorn-cut-generation}, a valid cut also needs dual variables for the removed constraints. Before generating the cut, we choose them so that every removed variable has a nonnegative reduced cost.

\paragraph{Bregman--Dykstra updates.}
Let $\Gamma_1,\ldots,\Gamma_{n_b}$ be the block feasible sets, whose intersection is $\mathcal{F}(\bar{\vec e},\bar{\vec w})$. Each block admits a simple KL projection, as shown below. However, with inequality constraints, repeated projections onto the individual blocks need not give the KL projection onto their intersection. Thus, we use Bregman--Dykstra iterations, which apply a stored correction before each block projection~\citep[Section~2.2]{benamou2015iterative}. The following lemma gives the block projections used in these iterations, extending the marginal projections of \citet{benamou2015iterative} to the disjoint groups of Section~\ref{sec:constrained-formulation}.

\begin{lemma}[Closed-form KL projections]
\label{lem:block-kl-projections}
Let $\mathcal{S}_1,\ldots,\mathcal{S}_{n_g}$ be nonempty, pairwise disjoint subsets of $\mathcal{A}$, and let $c_l,h_l>0$. Consider the set $\Gamma_{\leq}=\{\vec{P}\geq\vzero\mid c_l\sum_{\alpha\in\mathcal{S}_l}P_\alpha\leq h_l\text{ for }l=1,\ldots,n_g\}$, and let $\Gamma_{=}$ denote the set obtained by replacing these inequalities with equalities. For any $\vec{Z}>\vzero$, the KL projection onto either set has the following entries for each $l\in\{1,\ldots,n_g\}$ and $\alpha\in\mathcal{S}_l$:
\begin{equation}\label{eq:block-kl-projection}
P^\star_\alpha=s_lZ_\alpha,\qquad
s_l=
\begin{cases}
\displaystyle\min\left\{1,\frac{h_l}{c_l\sum_{\alpha'\in\mathcal{S}_l}Z_{\alpha'}}\right\}
& \text{for }\Gamma_{\leq}\\[1.1em]
\displaystyle\frac{h_l}{c_l\sum_{\alpha'\in\mathcal{S}_l}Z_{\alpha'}}
& \text{for }\Gamma_{=}
\end{cases}.
\end{equation}
All other entries remain unchanged.
\end{lemma}

Initialize $\widetilde{\vec{P}}=\vec{K}$ and $\vec{V}^{(b)}=\one$ for every block. Visit the blocks cyclically and perform the following updates in order at block $b$:
\[
\widetilde{\vec{P}}'=\widetilde{\vec{P}}\odot\vec{V}^{(b)},\qquad
\widetilde{\vec{P}}\leftarrow\operatorname{Proj}^{\rm KL}_{\Gamma_b}(\widetilde{\vec{P}}'),\qquad
\vec{V}^{(b)}\leftarrow\widetilde{\vec{P}}'\oslash\widetilde{\vec{P}}.
\]
We call this sequence a \emph{block update} and let $t$ count completed block updates. Each block uses its stored correction before projection and replaces that correction afterward, leaving the other corrections unchanged. If the restricted problem has a positive feasible solution, the Bregman--Dykstra iterates converge to $\vec{P}^\varepsilon$~\citep{censor1998dykstra,bauschke2000dykstra}, and their constraint residual tends to zero.

All entries of $\widetilde{\vec P}$ remain strictly positive throughout the iterations because $\vec K>\vzero$ and the positive right-hand sides ensure that every projection factor in Lemma~\ref{lem:block-kl-projections} is positive. The logarithms of these factors are therefore well defined. For an equality block, the correction has no effect. It multiplies each group by a constant, and the projection onto the block removes that constant when it rescales the group to its prescribed sum. With only row and column marginal constraints, the procedure therefore reduces to the Sinkhorn scaling updates of Section~\ref{sec:sinkhorn-cut-generation}.

\paragraph{Valid cuts from any intermediate iterate.}
The corrections also provide the dual variables needed to generate a Benders cut. For a constraint $r$ with common coefficient $c_r>0$, let $s_r>0$ be its most recent projection factor, taking $s_r=1$ before its first update. Before each projection, the correction undoes the previous factor of that block, so the iterate always satisfies
\[
\widetilde P_\alpha=K_\alpha\prod_{r:\,\alpha\in\mathcal{S}_r}s_r\qquad\forall\alpha\in\mathcal{A}.
\]
This generalizes the scaling form of the Sinkhorn iterate in~\eqref{eq:sinkhorn-state}. Taking logarithms gives the dual variable $\widetilde\varphi_r=(\varepsilon/c_r)\log s_r$ for an equality and $\widetilde\lambda_r=-(\varepsilon/c_r)\log s_r$ for an inequality. Since an inequality projection has $s_r\leq1$, the corresponding dual variable is nonnegative. Arranging these entries in the original constraint order gives the dual pair $(\widetilde{\vec\varphi},\widetilde{\vec\lambda})$.

A valid cut needs dual variables in the region $\mathcal{D}_{\vec C}$ of Section~\ref{sec:subproblem-evaluation}. In terms of the reduced costs
\[
\vec{\Sigma}(\vec\varphi,\vec\lambda)\coloneqq\vec{C}-\vec E^\top\vec\varphi+\vec S^\top\vec\lambda,
\]
membership in $\mathcal{D}_{\vec C}$ means $\vec\lambda\geq\vzero$ and $\vec\Sigma\geq\vzero$. The pair $(\widetilde{\vec\varphi},\widetilde{\vec\lambda})$ already satisfies $\widetilde{\vec\lambda}\geq\vzero$, so only its reduced costs remain to be checked. These are $\vec\Sigma(\widetilde{\vec\varphi},\widetilde{\vec\lambda})=-\varepsilon\log\widetilde{\vec P}$, so they are nonnegative when every entry of $\widetilde{\vec P}$ is at most one. As in Section~\ref{sec:sinkhorn-cut-generation}, unit mass ensures this. Unlike a Sinkhorn iterate, a Bregman--Dykstra iterate need not have unit mass after a block projection. We therefore shift $\widetilde{\vec\varphi}$ along $\vec q^{\,m}$ in~\eqref{eq:equality-determined-mass}. Since $\vec E^\top\vec q^{\,m}=\one$, the shift changes all reduced costs by the same amount and rescales $\widetilde{\vec{P}}$ to unit mass.

\begin{proposition}[Benders cuts from Bregman--Dykstra iterates]
\label{prop:dykstra-benders-cuts}
Suppose the constraints are grouped as in Lemma~\ref{lem:block-kl-projections}. For any Bregman--Dykstra iterate $\widetilde{\vec{P}}^t$, the corrections determine dual variables $(\widetilde{\vec\varphi}^t,\widetilde{\vec\lambda}^t)$ with $\widetilde{\vec\lambda}^t\geq\vzero$ satisfying
$
\vec E^\top\widetilde{\vec\varphi}^t-\vec S^\top\widetilde{\vec\lambda}^t-\vec{C}
=\varepsilon\log\widetilde{\vec{P}}^t.
$
Define
\begin{equation}\label{eq:dykstra-cut-state}
\vec{P}^t\coloneqq\frac{\widetilde{\vec{P}}^t}{\sum_{\alpha\in\mathcal{A}}\widetilde P_\alpha^t},\qquad
\vec\varphi^t\coloneqq\widetilde{\vec\varphi}^t-\varepsilon\log\Bigl(\sum_{\alpha\in\mathcal{A}}\widetilde P_\alpha^t\Bigr)\vec q^{\,m},\qquad
\vec\lambda^t\coloneqq\widetilde{\vec\lambda}^t.
\end{equation}
The normalized pair has reduced costs $-\varepsilon\log\vec P^t\geq\vzero$ and is feasible for the dual problem of the restricted subproblem. After the dual variables associated with the removed constraints are recovered, holding all dual variables fixed gives the valid Benders cut $\eta\geq\ell^t(\xx)\coloneqq\vec e(\xx)^\top\vec\varphi^t-\vec w(\xx)^\top\vec\lambda^t$ for every $\xx\in X$.
If $\sum_{\alpha\in\mathcal{A}}\widetilde P_\alpha^t=1$, the dual variables and the iterate are unchanged.
\end{proposition}

\paragraph{Constructing a feasible subproblem solution.}
As in Section~\ref{sec:sinkhorn-cut-generation}, we obtain an upper bound on $Q(\widehat\xx)$ from a feasible subproblem solution. Restoring the marginals alone does not guarantee feasibility under additional inequality constraints. The primal recovery procedure therefore depends on the structure of these constraints. Appendix~\ref{app:capacitated-primal-recovery} describes a recovery procedure for transport through capacitated hubs and its application to facility location problems.

\subsection{Cut Gaps and Complementary Slackness}\label{sec:constrained-gap-analysis}
We next examine how inequality constraints change the decomposition of the cut gap in Section~\ref{sec:balanced-gap-analysis}. The regularization bias and KL term remain, but the inequality dual variables also contribute through their products with the values of the primal slack variables at the regularized solution.

For the normalized dual variables $(\vec\varphi^t,\vec\lambda^t)$ in~\eqref{eq:dykstra-cut-state}, write $L^t(\vec e,\vec w)=\vec e^\top\vec\varphi^t-\vec w^\top\vec\lambda^t=\ell^t(\widehat\xx)$ for the cut value at $\widehat\xx$. We omit the arguments $(\vec e,\vec w)$ when they are fixed. By Proposition~\ref{prop:dykstra-benders-cuts}, this pair has reduced costs $\vec{\Sigma}^t\coloneqq\vec{\Sigma}(\vec\varphi^t,\vec\lambda^t)=-\varepsilon\log\vec{P}^t$, where the normalized iterate $\vec P^t$ is positive and has unit mass.
As in Section~\ref{sec:balanced-gap-analysis}, define the exponential sum and the regularized dual feasible set by
\[
\Xi_\varepsilon(\vec\varphi,\vec\lambda)\coloneqq\sum_{\alpha\in\mathcal{A}}\exp(-\Sigma_\alpha(\vec\varphi,\vec\lambda)/\varepsilon),\quad
\mathcal{D}_{\vec{C},\varepsilon}\coloneqq\left\{(\vec\varphi,\vec\lambda)\in\mathbb R^{n_e}\times\mathbb R_+^{n_s}\mid\Xi_\varepsilon(\vec\varphi,\vec\lambda)\leq1\right\}.
\]
If $\Xi_\varepsilon\leq1$, every exponential term is at most one, so $\vec\Sigma\geq\vzero$. Hence, $\mathcal{D}_{\vec C,\varepsilon}\subseteq\mathcal{D}_{\vec C}$, as in Proposition~\ref{prop:balanced-regularized-duality}. The exponential terms of $(\vec\varphi^t,\vec\lambda^t)$ are the entries of $\vec P^t$, so $\Xi_\varepsilon(\vec\varphi^t,\vec\lambda^t)=1$ and $(\vec\varphi^t,\vec\lambda^t)\in\mathcal{D}_{\vec C,\varepsilon}$.

\paragraph{Decomposition of the gap.}
Write $B_\varepsilon(\vec e,\vec w)=Q(\vec e,\vec w)-Q_\varepsilon(\vec e,\vec w)$ for the regularization bias. For every $\vec{P}\in\mathcal{F}(\bar{\vec e},\bar{\vec w})$, the equality constraints $m\vec E\vec{P}=\vec e$ and the reduced-cost identity above give
\[
m\bigl[\langle\vec{C},\vec{P}\rangle-\varepsilon H(\vec{P})\bigr]-L^t
=\varepsilon m\KL(\vec{P}\mathbin\|\vec{P}^t)
+(\vec\lambda^t)^\top(\vec w-m\vec S\vec{P}).
\]
The entries of $\vec w-m\vec S\vec{P}$ are the values of the primal slack variables, whose products with the dual variables give the additional term in the following decomposition.

\begin{theorem}[Exact decomposition of the gap with inequality constraints]\label{thm:constrained-gap-decomposition}
Suppose $\mathcal{F}(\bar{\vec e},\bar{\vec w})\neq\varnothing$. Let $(\vec\varphi^t,\vec\lambda^t)$ be a pair of dual vectors with finite entries satisfying $\vec\lambda^t\geq\vzero$ and $\Xi_\varepsilon(\vec\varphi^t,\vec\lambda^t)=1$, and define $P^t_\alpha=\exp[-\Sigma_\alpha(\vec\varphi^t,\vec\lambda^t)/\varepsilon]$ and $L^t=\vec e^\top\vec\varphi^t-\vec w^\top\vec\lambda^t$. Let $\vec{P}^\varepsilon$ be the unique normalized regularized solution at the same regularization parameter $\varepsilon$. Then
\begin{subequations}\label{eq:constrained-gap-decomposition}
\begin{align}
Q_\varepsilon(\vec e,\vec w)-L^t
&=
\varepsilon m\KL(\vec{P}^\varepsilon\mathbin\|\vec{P}^t)
+(\vec\lambda^t)^\top(\vec w-m\vec S\vec{P}^\varepsilon),
\label{eq:constrained-regularized-gap}\\
Q(\vec e,\vec w)-L^t
&=
B_\varepsilon(\vec e,\vec w)
+\varepsilon m\KL(\vec{P}^\varepsilon\mathbin\|\vec{P}^t)
+(\vec\lambda^t)^\top(\vec w-m\vec S\vec{P}^\varepsilon).
\label{eq:constrained-original-gap}
\end{align}
\end{subequations}
\end{theorem}

The first two terms in~\eqref{eq:constrained-original-gap} are the regularization bias and KL term from the balanced case. The third measures the failure of complementary slackness between $\vec\lambda^t$ and $\vec{P}^\varepsilon$: it is positive when a primal slack variable is positive at $\vec{P}^\varepsilon$ and its associated dual variable is also positive. Thus, even a small KL term need not make the cut value close to $Q_\varepsilon$.

The primal iterate alone does not determine the cut value. Suppose an inequality block has unit coefficients and groups that partition $\mathcal{A}$. Adding $\theta>0$ to each dual variable of that block and $\theta\vec q^{\,m}$ to $\vec\varphi^t$ leaves all reduced costs and $\vec{P}^t$ unchanged. Yet it changes the cut value by $\theta(m-\sum_rw_r)$, where the sum runs over that block. If total capacity exceeds $m$, the cut value decreases.

If the restricted problem has a positive feasible solution, $L^t$ converges to $Q_\varepsilon$. The convergence result in Section~\ref{sec:dykstra-cut-generation} implies that the KL term tends to zero. If the slack variable of an inequality is positive at $\vec{P}^\varepsilon$, its value is also positive at all sufficiently late iterates. The projection factor for that inequality then returns to one, and the associated dual variable becomes zero after finitely many block updates. Therefore, the complementary slackness term vanishes. Under the same condition, Proposition~\ref{prop:regularized-dual-attainment} shows that a dual solution with finite entries attains $Q_\varepsilon$. Unlike the Sinkhorn cut value, $L^t$ need not increase at every update.

\paragraph{Regularization bias.}
The following proposition bounds the regularization bias using the entropies of feasible subproblem solutions.

\begin{proposition}[Bounds on regularization bias with inequality constraints]\label{cor:constrained-regularization-bias}
Suppose $\mathcal{F}(\bar{\vec e},\bar{\vec w})\neq\varnothing$. Over $\vec{P}\in\mathcal{F}(\bar{\vec e},\bar{\vec w})$ satisfying $m\langle\vec{C},\vec{P}\rangle=Q(\vec e,\vec w)$, let $\vec{P}^0$ maximize entropy and set $H^\star=H(\vec{P}^0)$. Then
\begin{equation}\label{eq:constrained-regularization-bias-bounds}
\varepsilon mH^\star
\leq B_\varepsilon(\vec e,\vec w)
\leq
\varepsilon m
\max_{\vec{P}\in\mathcal{F}(\bar{\vec e},\bar{\vec w})}
H(\vec{P})
\leq \varepsilon m\log n'.
\end{equation}
\end{proposition}

The upper bound implies that the bias tends to zero as $\varepsilon\downarrow0$. For fixed $\varepsilon>0$, the lower bound shows that it is positive whenever $H^\star>0$, even if the regularized subproblem is solved exactly.

\paragraph{A computable bound on the gap.}
The decomposition in Theorem~\ref{thm:constrained-gap-decomposition} depends on unknown optimal values and the regularized solution $\vec{P}^\varepsilon$. Applying the identity preceding that theorem to a feasible normalized subproblem solution $\widehat{\vec{P}}$ gives a computable bound on $Q-L^t$. Every term in~\eqref{eq:constrained-computable-gap} can be evaluated once primal recovery returns $\widehat{\vec P}$.

\begin{corollary}[Computable bound on the gap with inequality constraints]\label{cor:constrained-computable-gap}
Under the conditions of Theorem~\ref{thm:constrained-gap-decomposition}, let $\widehat{\vec{P}}\in\mathcal{F}(\bar{\vec e},\bar{\vec w})$ have transport cost $U=m\langle\vec{C},\widehat{\vec{P}}\rangle$. Then
\begin{equation}\label{eq:constrained-computable-gap}
g^t\coloneqq U-L^t
=
\varepsilon m
\left[
H(\widehat{\vec{P}})
+\KL(\widehat{\vec{P}}\mathbin\|\vec{P}^t)
\right]
+(\vec\lambda^t)^\top
(\vec w-m\vec S\widehat{\vec{P}}).
\end{equation}
In particular, $0\leq Q(\vec e,\vec w)-L^t\leq g^t$.
\end{corollary}


\subsection{Cut Strengthening by Adjusting Dual Variables}\label{sec:constrained-cut-strengthening}
The dual variables $(\vec\varphi^t,\vec\lambda^t)$ lie in $\mathcal{D}_{\vec C,\varepsilon}$, so their cut value at $\widehat\xx$ is at most $Q_\varepsilon$. As in Section~\ref{sec:balanced-cut-strengthening}, cut validity requires only a point of the larger set $\mathcal{D}_{\vec C}$, so we adjust the dual variables within that set. We first state the conditions that preserve original dual feasibility, then give explicit adjustments for equality and inequality constraints and an entropy bound on their gain, and show how their order affects this bound. These adjustments use the reduced costs and do not require further projection updates or primal recovery.

\paragraph{Feasible adjustments to the dual variables.}
Starting from $(\vec\varphi^t,\vec\lambda^t)$, changes $\vec\zeta$ and $\vec\kappa$ give the pair $(\vec\varphi^t+\vec\zeta,\vec\lambda^t+\vec\kappa)$ and reduced costs $\vec{\Sigma}^t-\vec E^\top\vec\zeta+\vec S^\top\vec\kappa$. Thus, original dual feasibility is preserved if and only if
\begin{equation}\label{const:constrained-dual-adjustments}
\vec E^\top\vec\zeta-\vec S^\top\vec\kappa\leq\vec{\Sigma}^t,
\qquad \vec\kappa\geq-\vec\lambda^t.
\end{equation}
The first inequality limits the adjustments by the reduced costs, and the second keeps the dual variables for inequality constraints nonnegative. The gain at $\widehat\xx$ is $G=\vec e^\top\vec\zeta-\vec w^\top\vec\kappa$. The largest feasible gain is $Q-L^t$, attained by an optimal dual solution, but finding it requires solving the dual problem of the subproblem. We instead use simple adjustments with $G\geq0$ that require only the reduced costs.

\paragraph{Successive adjustments to the dual variables.}
Raising the dual variable of an equality constraint $c_l\sum_{\alpha\in\mathcal{S}_l}\Pi_\alpha=e_l$ by $\zeta_l$ lowers the reduced cost of every variable in its group by $c_l\zeta_l$ and raises the cut value at $\widehat\xx$ by $e_l\zeta_l$. Let $\vec{\Sigma}$ denote the current reduced costs. With all other dual variables fixed, the largest increase that keeps these reduced costs nonnegative is $\zeta_l=c_l^{-1}\min_{\alpha\in\mathcal{S}_l}\Sigma_\alpha$, and its gain is $e_l\zeta_l\geq0$. In balanced OT, this increase is the $c$-transform of Section~\ref{sec:balanced-cut-strengthening}. The constraints of one block have disjoint groups, so their increases do not interact and can be applied together.  The blocks are processed in turn, and each block uses the reduced costs left by the previous one. Proposition~\ref{prop:equality-group-adjustment} in Appendix~\ref{app:equality-multiplier-adjustments} shows that the update of one block preserves dual feasibility and gives the largest cut value at $\widehat\xx$ among changes to the dual variables of that block. If the groups of a block cover all variables, the following entropy bound quantifies the gain.

\begin{proposition}[Gain from a partitioning equality block]\label{prop:partition-block-gain}
Let the groups of an equality block $c_l\sum_{\alpha\in\mathcal{S}_l}\Pi_\alpha=e_l$, $l=1,\ldots,n_g$, partition $\mathcal{A}$, and let $(\vec\varphi,\vec\lambda)$ be feasible for the dual problem of the restricted subproblem, with reduced costs $\vec{\Sigma}$ and $\Xi=\Xi_\varepsilon(\vec\varphi,\vec\lambda)$. Set $\gamma_l=e_l/(mc_l)$ and $\varrho_l=\Xi^{-1}\sum_{\alpha\in\mathcal{S}_l}\exp(-\Sigma_\alpha/\varepsilon)$. The block update $\zeta_l=c_l^{-1}\min_{\alpha\in\mathcal{S}_l}\Sigma_\alpha$ raises the cut value at $\widehat\xx$ by
\[
G\geq\varepsilon m\bigl[H(\vec\gamma)+\KL(\vec\gamma\mathbin\|\vec\varrho)-\log\Xi\bigr].
\]
For the normalized dual variables in~\eqref{eq:dykstra-cut-state}, $\Xi=1$ and $\varrho_l=\sum_{\alpha\in\mathcal{S}_l}P^t_\alpha$. Moreover, the entropy $H^\star$ in Proposition~\ref{cor:constrained-regularization-bias} satisfies $H^\star\geq H(\vec\gamma)$.
\end{proposition}

For an inequality constraint $c_r\sum_{\alpha\in\mathcal{S}_r}\Pi_\alpha\leq w_r$, the dual variable $\lambda_r$ enters the cut with coefficient $-w_r$, so the adjustment lowers $\lambda_r$ instead of raising it. Lowering $\lambda_r$ raises the cut value at $\widehat\xx$ by $w_r$ times the decrease. It also lowers the reduced cost of every variable in its group by $c_r$ times the decrease. With the other dual variables fixed, the largest decrease that keeps $\lambda_r$ and these reduced costs nonnegative is $\min\{\lambda_r,c_r^{-1}\min_{\alpha\in\mathcal{S}_r}\Sigma_\alpha\}$. Because these decreases lower the reduced costs, they interact with the equality adjustments, as discussed next.

The two kinds of adjustments can be applied in either order, and the order changes the guaranteed gain. Supply or demand equality blocks partition $\mathcal{A}$, so Proposition~\ref{prop:partition-block-gain} applies to them. If the partitioning block with the largest $H(\vec\gamma)$ is updated first, starting from the normalized dual variables, the gain is at least $\varepsilon mH(\vec\gamma)$. If $L^t$ converges to $Q_\varepsilon$ and $H(\vec\gamma)>0$, the adjusted cut value then exceeds $Q_\varepsilon$ for all large $t$. If the inequality dual variables are lowered first, the cut value rises by some $G^{\rm ineq}\geq0$. The lower reduced costs raise $\Xi$ to some $\Xi'\geq1$, so the equality block then gains at least $\varepsilon m[H(\vec\gamma)-\log\Xi']$. Neither guarantee dominates the other in general. Regardless of the order, each adjustment increases the cut value at $\widehat\xx$ or leaves it unchanged.

When no constraint has been removed, the adjusted cut value is at least the unadjusted one at every $\xx\in X$, not only at $\widehat\xx$. This value is $\vec e(\xx)^\top\vec\varphi-\vec w(\xx)^\top\vec\lambda$ with $\vec e(\xx),\vec w(\xx)\geq\vzero$, so raising $\vec\varphi$ or lowering $\vec\lambda$ cannot lower it. When constraints have been removed, the adjustments are applied to the restricted problem first and the removed dual variables are recovered afterward. The resulting cut is valid and its value at $\widehat\xx$ rises to $L^{\rm new}=L^t+G$, where $G$ is the total gain of the adjustments, so the computable gap $g^t$ falls by $G$. Propositions~\ref{prop:facility-cut-strengthening} and~\ref{prop:hub-cut-strengthening} give the updates for the facility location and hub transport models of Section~\ref{sec:computational-study}. In the hub transport model, the largest possible gain in cut value with fixed hub dual variables equals the optimal value of a two-index balanced OT problem. For efficiency, we avoid solving this auxiliary problem by updating the origin and destination dual variables in turn using closed-form formulas. 

\section{Computational Experiments}\label{sec:computational-study}

We evaluate the efficiency of OTBD through three questions. First, how does OTBD compare with classical BD, BD using the PDHG algorithm~\citep{lu2025cupdlp}, and direct MILP solution in the lower bounds obtained and the percentage of instances solved within a time limit? Second, how do subproblem evaluation, exact fallback, cut strengthening, and GPU execution affect its performance? Third, how does performance vary with instance size and subproblem structure, and is a stronger formulation worth its harder subproblem? We use the capacitated $p$-median problem (CPMP) to study balanced OT subproblems, the capacitated three-index hub transport problem (HUB) to study OT subproblems with shared capacity constraints, and the capacitated facility location problem (CFLP) to compare two formulations, one whose subproblems reduce to balanced OT problems and a stronger one whose OT subproblems have additional inequality constraints.

We compare four OTBD variants. The variants \texttt{OT-CPU} and \texttt{OT-GPU} use CPU and GPU execution, respectively. Their counterparts \texttt{OT-CPU raw} and \texttt{OT-GPU raw} omit cut strengthening. In these experiments, OTBD invokes exact fallback (FB) whenever the cut obtained from the OT iterates is not violated. We compare these variants with two BD baselines. In \texttt{CBD}, Gurobi~\citep{gurobi} solves each LP subproblem to optimality on the CPU. In \texttt{PDHG}, Gurobi applies its GPU primal--dual hybrid gradient algorithm, followed by crossover and simplex cleanup to obtain an optimal LP subproblem solution. On CPMP and HUB, we also solve the full MILP formulation directly with \texttt{Gurobi}.

We report the optimality gap returned by Gurobi, computed from the global lower bound and incumbent objective of the same run. Unless otherwise stated, gaps and bounds are measured at termination. To compare lower bounds independently of the incumbents found by individual runs, let $U^\ast$ be the best incumbent objective for an instance across all experiments and $L$ the lower bound of a run. The \emph{lower-bound gap} is $100(U^\ast-L)/U^\ast$, which remains defined when a run has no incumbent. For CFLP, improvements over the final lower bound $L_{\mathrm{CBD}}$ of \texttt{CBD} with the stronger formulation are expressed as percentages of $U^\ast-L_{\mathrm{CBD}}$. Evaluation time covers a complete evaluation within BD, including exact fallback for OTBD and crossover and simplex cleanup for \texttt{PDHG}. Timing summaries assign equal total weight to each instance. \emph{FB calls} is the percentage of OTBD evaluations that require fallback, and \emph{FB time} is the percentage of evaluation time spent in fallback. We call the rest of an OTBD evaluation the \emph{transport evaluation}. These statistics are collected along each method's trajectory. The study comprises 2860 runs on 190 instances across the three benchmarks. Each run has a 3600-second time limit and a relative optimality gap tolerance of $10^{-8}$. 

\subsection{Capacitated \texorpdfstring{$p$}{p}-Median Problem}\label{sec:cpmp-results}

The CPMP benchmark selects $p$ of $I=|\mathcal{I}|$ facilities to serve $J=|\mathcal{J}|$ unit-demand customers. Each facility has capacity $J/p$, so open capacity equals total demand, and each subproblem is a balanced OT problem. We generate ten instances for each $I\in\{1000,2000,3000,4000,8000\}$, with $J=I/5$ and $p=I/100$. Evaluating all seven methods on the 50 instances gives 350 runs in the main comparison. All runs reach the time limit, so we compare the final lower bounds and optimality gaps.

\begin{figure}[htbp]
\centering
\renewcommand{\baselinestretch}{1}\selectfont
\captionsetup{position=top,skip=4pt}
\captionsetup[subfloat]{farskip=1pt,captionskip=2pt}
\caption{Computational performance on CPMP.}
\label{fig:cpmp-performance}
\includegraphics[width=\linewidth]{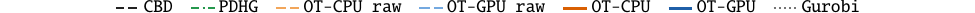}
\par\vspace{2pt}
\subfloat[Subproblem evaluation times\label{fig:cpmp-evaluation-times}]{%
  \includegraphics[width=0.60\linewidth]{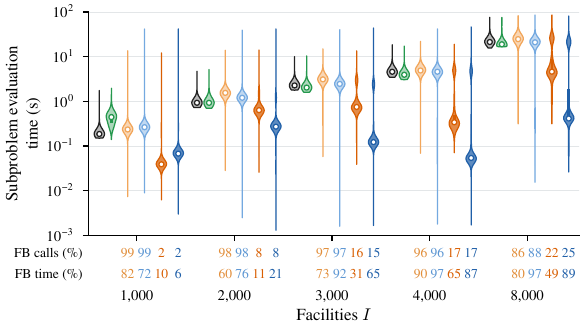}%
}\hfill
\subfloat[Optimality gaps\label{fig:cpmp-gap-attainment}]{%
  \includegraphics[width=0.38\linewidth]{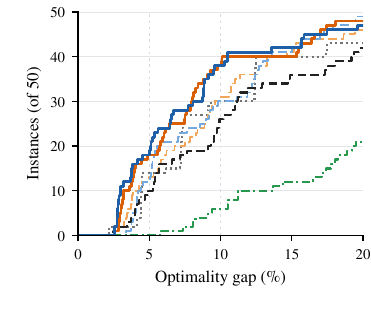}%
}
\par\vspace{2pt}
\subfloat[Shares of total run time\label{fig:cpmp-time-shares}]{%
  \includegraphics[width=0.60\linewidth]{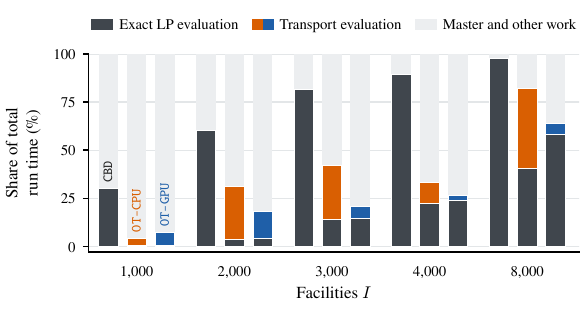}%
}\hfill
\subfloat[Lower-bound gaps over time\label{fig:cpmp-lower-bound-time}]{%
  \includegraphics[width=0.38\linewidth]{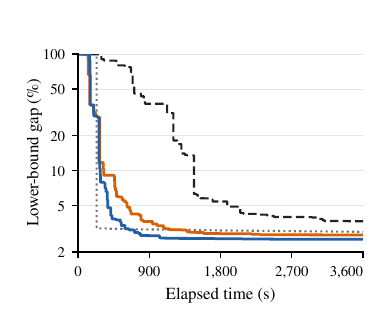}%
}
\FloatNote{In subfigure~(a), white symbols mark medians and vertical lines mark interquartile ranges. Subfigure~(b) counts instances whose optimality gap does not exceed the horizontal-axis value. In subfigure~(c), each segment is the mean share of total run time over ten instances. Subfigure~(d) shows, at each time, the median lower-bound gap over the ten instances with $I=8000$.}
\end{figure}

\paragraph{Overall performance.}
With cut strengthening, OTBD evaluates subproblems faster than \texttt{CBD} and \texttt{PDHG} and finishes within a 10\% optimality gap more often than any baseline. In Figure~\ref{fig:cpmp-evaluation-times}, the median evaluation time of \texttt{OT-GPU} is below those of \texttt{CBD} and \texttt{PDHG} at every size. At $I=8000$, it is 0.41 seconds, compared with 21.29 seconds for \texttt{CBD}. In Figure~\ref{fig:cpmp-gap-attainment}, both strengthened OTBD variants finish within a 10\% optimality gap on 38 of the 50 instances, compared with 30 for each raw variant and for direct \texttt{Gurobi}, 26 for \texttt{CBD}, and 6 for \texttt{PDHG}. Furthermore, \texttt{OT-GPU} gives a larger lower bound than direct \texttt{Gurobi} on 48 instances. 

\paragraph{Subproblem evaluation and exact fallback.}
The mean evaluation time over all 50 instances is 1.53 seconds for \texttt{OT-GPU}, compared with 5.34 seconds for \texttt{PDHG} and 5.94 seconds for \texttt{CBD}. The reduction relative to \texttt{CBD} is 74.3\%. The $c$-transforms are important to this result: omitting them raises the mean to 5.52 seconds for \texttt{OT-GPU raw}, close to that of \texttt{CBD}. The increase comes from exact fallback: across the five sizes, enabling the $c$-transforms reduces FB calls from 86--99\% to 2--25\%, as Figure~\ref{fig:cpmp-evaluation-times} shows. An unstrengthened cut is rarely violated because its value at the candidate solution is below the subproblem value by at least the regularization bias. The lower bound $\varepsilon J\log J$ on this bias from Proposition~\ref{cor:balanced-regularization-bias} amounts to 6--11\% of $U^\ast$ in these runs. Further Sinkhorn iterations at a fixed $\varepsilon$ cannot remove this bias, whereas the $c$-transforms can increase the cut value and thereby avoid exact fallback. Reducing $\varepsilon$ lowers the bias but does not consistently reduce fallback in the sensitivity analysis of Appendix~\ref{app:cpmp-regularization}.

\paragraph{Effect of instance size.}
The advantage of OTBD over \texttt{CBD} grows with instance size. The lower bound of \texttt{OT-GPU} exceeds that of \texttt{CBD} on 5, 6, 6, 8, and 10 of the ten instances at the five sizes, respectively. At $I=8000$, \texttt{OT-GPU} reaches the final lower bound of \texttt{CBD} within 275 to 712 seconds on all ten instances, less than a fifth of the time limit. Faster subproblem evaluation can save only the time that subproblem evaluation takes. Figure~\ref{fig:cpmp-time-shares} shows that exact LP evaluation takes 30.0\% of \texttt{CBD} run time at $I=1000$, where the master problem takes most of the run time, but 97.9\% at $I=8000$. Table~\ref{table:cpmp-time-shares} shows that, with the time saved, \texttt{OT-GPU} completes 2.64 times as many evaluations as \texttt{CBD} at $I=8000$.

\paragraph{Effect of GPU execution.}
GPU execution shortens subproblem evaluation by an order of magnitude at the largest size but changes the final optimality gaps little. In Figure~\ref{fig:cpmp-evaluation-times}, the median evaluation time at $I=8000$ is 0.41 seconds for \texttt{OT-GPU}, compared with 4.62 seconds for \texttt{OT-CPU}. The median final gaps of the two variants differ by at most 0.73 percentage points at every size. GPU execution speeds up only transport evaluation, so it can save only the time that transport evaluation takes in \texttt{OT-CPU}. Figure~\ref{fig:cpmp-time-shares} shows that transport evaluation takes at most 27.9\% of \texttt{OT-CPU} run time for $I\leq4000$. At $I=8000$, it takes 41.6\%, and GPU execution reduces this share to 5.8\%. Exact fallback, which runs on the CPU in both variants, then takes 58.3\% of \texttt{OT-GPU} run time. GPU execution still makes the lower bound rise faster at $I=8000$, as the median curves in Figure~\ref{fig:cpmp-lower-bound-time} show. \texttt{OT-GPU} reaches the final lower bound of \texttt{CBD} before \texttt{OT-CPU} on all ten instances, after a median of 539 seconds compared with 787 seconds.

\subsection{Capacitated Hub Transport Problem}\label{sec:hub-results}

The HUB benchmark adds shared hub-capacity inequalities to the marginal constraints and uses the Bregman--Dykstra construction in Section~\ref{sec:inequality-constrained-transport}. Write $O=|\mathcal{O}|$ and $H=|\mathcal{H}|$ for the numbers of origins and hubs, respectively, and let $J$ count destinations. We use $O\times H=200\times50$ with $J\in\{100,200,400,800\}$ and $O\times H\times J=300\times75\times300$, with ten instances per configuration, giving 50 instances and 350 runs. Most runs finish within the time limit, so we compare the percentage of instances solved and solution times.

\begin{figure}[htbp]
\centering
\captionsetup{position=top}
\captionsetup[subfloat]{farskip=2pt,captionskip=2pt}
\caption{Subproblem evaluation times and instances solved on HUB.}
\label{fig:hub-performance}
\includegraphics[width=\linewidth]{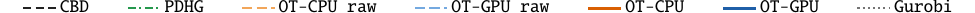}
\par\smallskip
\subfloat[Subproblem evaluation times\label{fig:hub-evaluation-times}]{%
  \includegraphics[width=0.65\linewidth]{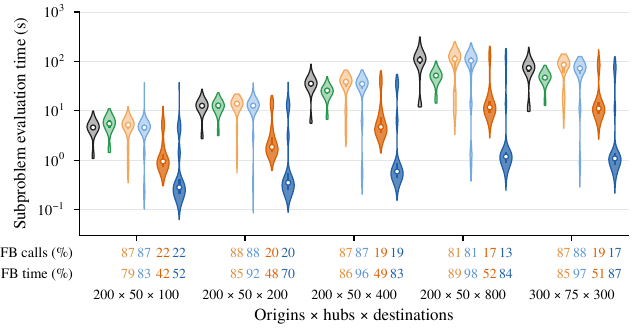}%
}\hfill
\subfloat[Instances solved over time\label{fig:hub-solution-profile}]{%
  \includegraphics[width=0.33\linewidth]{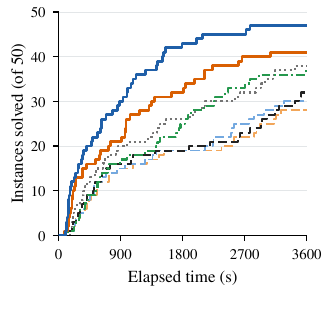}%
}
\FloatNote{White symbols mark medians and vertical lines mark interquartile ranges.}
\end{figure}

\paragraph{Overall performance.}
With cut strengthening, OTBD evaluates subproblems faster than \texttt{CBD} and \texttt{PDHG} and solves more instances than any baseline. In Figure~\ref{fig:hub-evaluation-times}, the median evaluation time of \texttt{OT-GPU} is the lowest among the six decomposition methods in every configuration. At $200\times50\times800$, it is 1.18 seconds, compared with 107.36 seconds for \texttt{CBD}. In Figure~\ref{fig:hub-solution-profile}, \texttt{OT-GPU} solves 94\% of the instances, compared with 64\% for \texttt{CBD}, 74\% for \texttt{PDHG}, and 76\% for direct \texttt{Gurobi}. It solves every instance solved by any other method. Within 1800 seconds, it has already solved 86\%, more than any other method solves within the time limit. Table~\ref{table:hub-solved-by-configuration} shows that these differences arise at the three larger configurations. At $300\times75\times300$, \texttt{OT-GPU} solves all ten and \texttt{CBD} solves only one. Table~\ref{table:hub-solution-summary} reports a shifted geometric mean solution time of 589.1 seconds for \texttt{OT-GPU}, compared with 1548.5 seconds for \texttt{CBD}. On the 32 instances solved by \texttt{CBD}, \texttt{OT-GPU} is faster in every case, reducing the shifted geometric mean from 961.7 to 318.4 seconds.

\begin{table}[htbp]
\centering
\caption{Computational performance on HUB.}
\label{table:hub-solution-summary}
\begingroup\small
\setlength{\tabcolsep}{3pt}
\renewcommand{\arraystretch}{1.0}
\begin{tabular*}{\textwidth}{@{\extracolsep{\fill}}l|rrrrrrr@{}}
\toprule[1pt]\midrule
\textbf{Measure} & {\texttt{CBD}} & {\texttt{PDHG}} & \shortstack{{\texttt{OT-CPU}}\\{\texttt{raw}}} & \shortstack{{\texttt{OT-GPU}}\\{\texttt{raw}}} & {\texttt{OT-CPU}} & {\texttt{OT-GPU}} & {\texttt{Gurobi}} \\
\midrule
Instances solved & $32$ & $37$ & $28$ & $30$ & $41$ & $47$ & $38$ \\
Solution time [s] & $1548.5$ & $1366.5$ & $1663.7$ & $1593.9$ & $867.3$ & $589.1$ & $1201.1$ \\
Evaluation time [s] & $44.17$ & $26.39$ & $43.76$ & $38.99$ & $11.77$ & $6.34$ & --- \\
\midrule\bottomrule[1pt]
\end{tabular*}
\endgroup
\FloatNote[\vspace{6pt}]{Solution times are shifted geometric means with a 10-second shift and unsolved runs counted at 3600 seconds. Evaluation times are arithmetic means of the per-instance means. All summaries use the same 50 instances.}
\end{table}

\paragraph{Subproblem evaluation and exact fallback.}
Table~\ref{table:hub-time-shares} shows that exact LP evaluation accounts for 98.7--99.9\% of \texttt{CBD} run time across the five configurations, so faster evaluation can save a large share of the run time in every configuration. The mean evaluation time falls from 44.17 seconds for \texttt{CBD} to 11.77 seconds for \texttt{OT-CPU} and 6.34 seconds for \texttt{OT-GPU}. The latter is an 85.7\% reduction. Both OTBD variants are faster on this measure than \texttt{PDHG}, which requires 26.39 seconds. As in CPMP, enabling the cut strengthening in Proposition~\ref{prop:hub-cut-strengthening} reduces FB calls, from 81--88\% to 13--22\% in Figure~\ref{fig:hub-evaluation-times}. It also increases the percentage of instances solved from 56\% to 82\% on the CPU and from 60\% to 94\% on the GPU.

\paragraph{Effect of GPU execution.}
GPU execution accelerates the Bregman--Dykstra iterations, reducing the median evaluation time by a factor of 3.3 to 10.2 across the five configurations in Figure~\ref{fig:hub-evaluation-times}. Table~\ref{table:hub-time-shares} shows that, unlike in CPMP, transport evaluation accounts for 48--55\% of \texttt{OT-CPU} run time in every configuration. As a result, \texttt{OT-GPU} is faster than \texttt{OT-CPU} on 40 of the 41 instances that both solve, and it solves six more instances within the time limit. 

\subsection{Capacitated Facility Location Problem}\label{sec:cflp-results}

The CFLP benchmark compares two formulations of the same problem. CFLP-3C, the strong formulation, includes facility--customer linking bounds, which tighten the LP relaxation. CFLP-2C, the weak formulation, omits them. The subproblems of the two formulations have the same optimal value at each integer candidate solution, but the OT representations, parameter settings, and evaluation costs differ. Appendix~\ref{app:implementation-settings} gives the settings for each formulation. Classical cuts use the dual solution directly as in~\eqref{eq:benders-affine-lower-bound}, whereas Knapsack cuts~\citep{fischetti2016benders} recompute the facility coefficients by continuous knapsack pricing, as described in Appendix~\ref{app:facility-location-benchmark}. We use nine facility--customer sizes, a capacity ratio of 5, and ten instances per size, giving 90 instances. Running all six decomposition methods with both formulations and both cut families gives 2160 runs. Every run reaches the time limit, so we compare final lower-bound gaps. Unless otherwise stated, the comparisons use Knapsack cuts, which give a larger final lower bound than Classical cuts on all 90 instances with either formulation for each of \texttt{CBD}, \texttt{PDHG}, \texttt{OT-GPU raw}, and \texttt{OT-GPU}. 

On CFLP, \texttt{CBD} gains from the strong formulation, CFLP-3C. For OTBD, CFLP-3C increases mean evaluation time without consistently improving the final lower bounds. With the weak formulation, CFLP-2C, \texttt{OT-GPU} gives larger lower bounds than \texttt{CBD} with either formulation at the five largest sizes.

\begin{figure}[htbp]
\centering
\captionsetup{position=top,skip=4pt}
\captionsetup[subfloat]{farskip=2pt,captionskip=2pt}
\caption{Formulation choice and lower bounds on CFLP.}
\label{fig:cflp-formulation-choice}
\subfloat[Evaluation times and lower-bound gaps\label{fig:cflp-cost-by-method}]{%
  \includegraphics[width=0.49\linewidth]{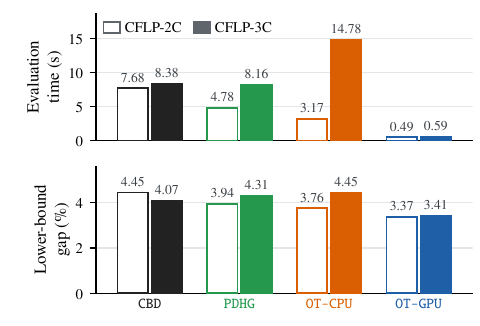}%
}\hfill
\subfloat[\texttt{OT-GPU} with CFLP-2C against \texttt{CBD} with CFLP-3C\label{fig:cflp-otgpu-vs-cbd-3c}]{%
  \includegraphics[width=0.49\linewidth]{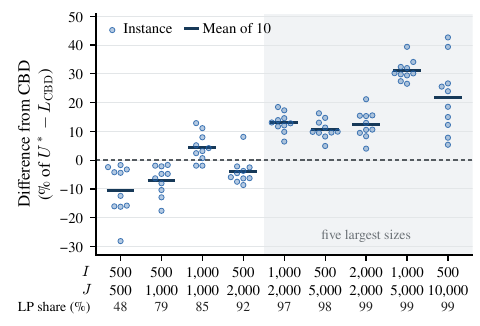}%
}
\FloatNote{In subfigure~(a), bars show means over the 90 instances. In subfigure~(b), each circle shows the final lower bound of \texttt{OT-GPU} with CFLP-2C minus that of \texttt{CBD} with CFLP-3C on one instance, as a percentage of $U^\ast-L_{\mathrm{CBD}}$. Sizes are ordered by $I\times J$.}
\end{figure}

\paragraph{Cost and benefit of the strong formulation.}
After adding a zero-cost dummy customer, the subproblem of CFLP-2C is a balanced OT problem, and Sinkhorn updates are enough. CFLP-3C requires Bregman--Dykstra iterations with an additional block of inequality constraints. The extra cost is visible on the CPU. Figure~\ref{fig:cflp-cost-by-method} shows that the mean evaluation time of \texttt{OT-CPU} rises from 3.17 seconds on CFLP-2C to 14.78 seconds on CFLP-3C. CFLP-2C gives \texttt{OT-CPU} the larger final lower bound on 89 of the 90 instances. For \texttt{OT-GPU}, the increase is small, from 0.49 to 0.59 seconds. \texttt{PDHG} also runs on the GPU, but its mean evaluation time rises from 4.78 seconds on CFLP-2C to 8.16 seconds on CFLP-3C, so the small increase for \texttt{OT-GPU} does not come from GPU execution alone. For \texttt{OT-GPU}, the mean lower-bound gaps of the two formulations in Table~\ref{table:cflp-lower-bound-gaps} differ by at most 0.28 percentage points. CFLP-2C has the smaller mean gap at eight of the nine sizes. At $500\times10000$, however, CFLP-3C has the smaller mean gap, 12.81\% versus 13.04\% for CFLP-2C.

\paragraph{Lower bounds with CFLP-2C.}
\texttt{CBD} gains from the strong formulation, which gives it the larger final lower bound on 71 of the 90 instances. Figure~\ref{fig:cflp-otgpu-vs-cbd-3c} therefore compares \texttt{OT-GPU} with CFLP-2C against \texttt{CBD} with CFLP-3C. At the five largest sizes, \texttt{OT-GPU} with CFLP-2C gives a larger final lower bound than \texttt{CBD} with either formulation on all 50 instances. At the other four sizes, where exact LP evaluation takes a smaller share of the \texttt{CBD} run time, the count is 9 of the 40 instances. As in CPMP, this share grows with the size, from below 50\% at $500\times500$ to above 99\% at $500\times10000$ in the bottom row of Figure~\ref{fig:cflp-otgpu-vs-cbd-3c}. At $500\times10000$, the mean lower-bound gap of \texttt{OT-GPU} with CFLP-2C is 13.04\%, compared with 17.06\% and 19.06\% for \texttt{CBD} with CFLP-3C and CFLP-2C, respectively.

\begin{table}[htbp]
\centering
\caption{Mean lower-bound gaps [\%] on CFLP with Knapsack cuts.}
\label{table:cflp-lower-bound-gaps}
\begingroup\small
\setlength{\tabcolsep}{2pt}\renewcommand{\arraystretch}{1.0}
\begin{tabular*}{\textwidth}{@{\extracolsep{\fill}}ll|cccc|ccccc@{}}
\toprule[1pt]\midrule
\textbf{Method} & \multicolumn{1}{r|}{$I$} & $500$ & $500$ & $1000$ & $500$ & $1000$ & $500$ & $2000$ & $1000$ & $500$ \\
\textbf{and formulation} & \multicolumn{1}{r|}{$J$} & $500$ & $1000$ & $1000$ & $2000$ & $2000$ & $5000$ & $2000$ & $5000$ & $10000$ \\
\midrule
\texttt{CBD} & CFLP-2C & $0.42$ & $1.39$ & $0.40$ & $3.18$ & $1.13$ & $9.45$ & $0.37$ & $4.68$ & $19.06$ \\
\texttt{CBD} & CFLP-3C & $\boldsymbol{0.36}$ & $\boldsymbol{1.24}$ & $0.38$ & $\boldsymbol{2.84}$ & $1.13$ & $8.68$ & $0.36$ & $4.62$ & $17.06$ \\
\texttt{OT-GPU} & CFLP-2C & $0.40$ & $1.32$ & $\boldsymbol{0.37}$ & $2.96$ & $\boldsymbol{0.98}$ & $\boldsymbol{7.74}$ & $\boldsymbol{0.31}$ & $\boldsymbol{3.18}$ & $13.04$ \\
\texttt{OT-GPU} & CFLP-3C & $0.42$ & $1.34$ & $0.39$ & $3.04$ & $1.01$ & $8.02$ & $0.32$ & $3.38$ & $\boldsymbol{12.81}$ \\
\midrule\bottomrule[1pt]
\end{tabular*}\endgroup
\FloatNote[\vspace{6pt}]{Entries are means over ten instances. Boldface identifies the smallest mean gap in each column.}
\end{table}

\paragraph{Source of cut strength.}
In these experiments, faster evaluation yields more consistent lower-bound improvements when combined with cut strengthening or knapsack pricing. With Classical cuts on CFLP-2C, \texttt{OT-GPU raw} has a mean evaluation time of 0.78 seconds, compared with 8.04 seconds for \texttt{CBD}, yet it gives a larger final lower bound on only 11 of the 90 instances. With cut strengthening, \texttt{OT-GPU} gives a larger bound than \texttt{CBD} on 84. With Knapsack cuts, \texttt{OT-GPU raw} already does so on 89, and cut strengthening makes no further difference, with 88 for \texttt{OT-GPU}. Tables~\ref{table:cflp-2c-full-results} and~\ref{table:cflp-adjustment-ablation} report the mean lower-bound gaps and the effect of cut strengthening.

\section{Conclusions}\label{sec:conclusions}
OTBD constructs a valid Benders cut from any Sinkhorn or Bregman--Dykstra iterate. These computations can be performed on the CPU or GPU. Recovered feasible subproblem solutions provide upper bounds on the original subproblem value. When the available bounds do not determine whether a violated cut exists, OTBD solves the original LP subproblem to optimality. For balanced OT, the cut gap decomposition separates regularization bias from incomplete convergence. Further iterations at a fixed regularization parameter reduce the latter contribution but leave the bias unchanged, so solving the regularized subproblem to optimality may still fail to produce a violated cut. We use the reduced costs of the original LP subproblem to strengthen the cuts without further Sinkhorn iterations. Marginal entropies bound the bias and give lower bounds on the increase in cut value. With structured inequality constraints, the complementary slackness term explains why a primal iterate close to the regularized solution need not give a cut value close to the regularized optimum. Therefore, the strengthening procedure also adjusts the dual variables for these constraints.

On hub transport, OTBD on the GPU solves 94\% of the instances within one hour, compared with 64\% for classical BD. Cut strengthening is important to this result: it reduces exact fallback on the $p$-median and hub benchmarks from more than 80\% of the evaluations to at most 25\%. Across the benchmarks, the gains of OTBD are more significant when exact LP evaluations dominate the run time of classical BD. GPU execution provides further gains when transport evaluation takes a substantial share of the run time of OTBD on the CPU. On facility location with Knapsack cuts, the strong formulation gives classical BD a higher final lower bound on 71 of the 90 instances. For OTBD, its higher evaluation cost does not consistently translate into higher final lower bounds under the tested settings. On each of the largest instances, OTBD on the GPU with the weak formulation obtains a larger lower bound than classical BD with either formulation.

The remaining exact LP optimizations can account for most of the evaluation time. One direction for further work is to choose the regularization parameter and the iteration limit jointly. Another direction is to extend OTBD to two-stage stochastic models in which each scenario has one OT subproblem. These subproblems could be evaluated in parallel on a GPU.

\section*{AI Declaration}
AI tools were used to assist with manuscript editing and code organization. The AI-generated content has been reviewed, verified, and appropriately edited by the authors.

\bibliographystyle{informs2014}
\bibliography{Refs}

\clearpage
\pagestyle{headings}

\begin{APPENDICES}
\renewcommand*{\theHsection}{appendix.\arabic{section}}
\renewcommand*{\theHequation}{appendix.\arabic{equation}}
\renewcommand*{\theHtable}{appendix.\arabic{table}}
\renewcommand*{\theHfigure}{appendix.\arabic{figure}}
\renewcommand*{\theHproposition}{appendix.\arabic{proposition}}
\renewcommand*{\theHtheorem}{appendix.\arabic{theorem}}
\renewcommand*{\theHcorollary}{appendix.\arabic{corollary}}
\renewcommand*{\theHlemma}{appendix.\arabic{lemma}}
\renewcommand*{\theHremark}{appendix.\arabic{remark}}
\renewcommand*{\theHexample}{appendix.\arabic{example}}

\section{Proofs and Technical Details}\label{app:proofs-and-technical-details}

\subsection{Proof of Proposition~\ref{prop:otbd-evaluation-correctness}}\label{app:proof-otbd-evaluation-correctness}

\begin{repeatproposition}[Proposition~\ref*{prop:otbd-evaluation-correctness} {\bf(Correctness of subproblem evaluation)}.]
Whenever Algorithm~\ref{alg:otbd} terminates at a candidate solution $(\widehat\xx,\widehat\eta)$ with $\widehat\xx\in X$, it either returns a valid Benders cut violated by $(\widehat\xx,\widehat\eta)$ or establishes that $\widehat\eta\geq Q(\widehat\xx)$. In the latter case, it returns a feasible subproblem solution with transport cost at most $\widehat\eta$, obtained through primal recovery or exact fallback.
\end{repeatproposition}

\begin{proof}{Proof.}
Algorithm~\ref{alg:otbd} obtains $(\vec\varphi,\vec\lambda)\in\mathcal{D}_{\vec{C}}$ from the last iterate. By weak duality, this dual solution gives $\ell_{\vec\varphi,\vec\lambda}(\xx)\leq Q(\xx)$ for every $\xx\in X$. Thus, if $L>\widehat\eta+\tau_{\mathrm{cut}}$, the returned cut is valid and violated by the candidate solution. Any finite primal bound satisfies $Q(\widehat\xx)\leq U$, so $U\leq\widehat\eta$ gives $\widehat\eta\geq Q(\widehat\xx)$ and supplies a feasible subproblem solution with transport cost at most $\widehat\eta$. Otherwise, strong duality gives $\ell_{\vec\varphi^\star,\vec\lambda^\star}(\widehat\xx)=Q(\widehat\xx)=\langle\vec{C},\vec{\Pi}^\star\rangle$ at the exact fallback. The optimal dual solution defines a valid cut, and comparing this value with $\widehat\eta$ resolves the remaining case.
\Halmos\end{proof}

\subsection{Proof of Proposition~\ref{prop:otbd-finite-convergence}}\label{app:proof-otbd-finite-convergence}

\begin{repeatproposition}[Proposition~\ref*{prop:otbd-finite-convergence} {\bf(Finite convergence)}.]
Suppose $X$ is bounded, $\tau_{\mathrm{cut}}>0$ is fixed, and every call to Algorithm~\ref{alg:otbd} terminates. The iterative method terminates after finitely many iterations with an optimal solution of~\eqref{opt:transport-milp}. The callback-based method adds only finitely many distinct cuts if each candidate solution that generates a new cut satisfies all previously added cuts.
\end{repeatproposition}

\begin{proof}{Proof.}
Let $\eta\geq\ell^k(\xx)$ be the $k$th distinct cut, generated at $(\widehat\xx^k,\widehat\eta^k)$, where $\widehat\eta^k\geq\ell^i(\widehat\xx^k)$ for all $i<k$.

\emph{Cuts from OT iterates.} The bounded set $X$ is a finite union of polytopes, one for each feasible assignment of its integer variables. Thus, $\operatorname{conv}(X)$ is a polytope with vertex set $V\subseteq X$. If cut $k$ comes from an OT iterate, $\ell^k(\widehat\xx^k)>\widehat\eta^k+\tau_{\mathrm{cut}}$. Since $\ell^k-\ell^i$ is affine,
\[
\tau_{\mathrm{cut}}<\ell^k(\widehat\xx^k)-\ell^i(\widehat\xx^k)
\leq\max_{\vv\in V}\{\ell^k(\vv)-\ell^i(\vv)\}\qquad\forall i<k.
\]
Suppose there are infinitely many such cuts. Applying the monotone subsequence theorem successively at the vertices gives an infinite subsequence with monotone cut values at every vertex. Each nondecreasing sequence converges since $\ell^k(\vv)\leq Q(\vv)<\infty$ by~\eqref{eq:benders-affine-lower-bound} and Assumption~\ref{assump:subproblem-feasibility}. The other sequences have nonpositive increments. Since $V$ is finite, the maximum above is at most $\tau_{\mathrm{cut}}$ for all sufficiently late pairs in the subsequence, a contradiction.

\emph{Exact fallback.} The dual solution defining a fallback cut $i$ remains optimal at any later point $\widehat\xx^k$ where~\eqref{opt:transport-dual} has the same optimal face as at $\widehat\xx^i$. Then $\widehat\eta^k\geq\ell^i(\widehat\xx^k)=Q(\widehat\xx^k)$, ruling out a new cut. Thus, each of the finitely many faces of $\mathcal D_{\vec C}$ accounts for at most one fallback cut~\citep[cf.][Lemma~2]{mazzi2021adaptive}.

The iterative method terminates because each nonterminal iteration adds a new cut. By Proposition~\ref{prop:otbd-evaluation-correctness}, the resulting feasible solution of~\eqref{opt:transport-milp} has cost at most that of relaxation~\eqref{opt:benders-master} and is therefore optimal.
\Halmos\end{proof}

\subsection{Proof of Proposition~\ref{prop:zero-marginal-dual-recovery}}\label{app:proof-zero-marginal-dual-recovery}

\begin{repeatproposition}[Proposition~\ref*{prop:zero-marginal-dual-recovery} {\bf(Dual recovery for zero marginals)}.]
Fix $\widehat\xx\in X$
and let $(\vec\varphi^+,\vec\psi^+)$ be dual feasible on
$\mathcal{I}_+\times\mathcal{J}_+$.
Keep these dual variables and recover the missing coordinates
in the following order:
\begin{equation*}\tag{\ref*{eq:zero-marginal-dual-recovery}}
\widetilde{\varphi}_i =
\begin{cases}
\varphi_i^+
& \forall i\in\mathcal{I}_+, \\
\displaystyle\min_{j\in\mathcal{J}_+}(C_{ij}-\psi_j^+)
& \forall i\in\mathcal{I}\setminus\mathcal{I}_+,
\end{cases}
\qquad
\widetilde{\psi}_j =
\begin{cases}
\psi_j^+
& \forall j\in\mathcal{J}_+, \\
\displaystyle\min_{i\in\mathcal{I}}(C_{ij}-\widetilde{\varphi}_i)
& \forall j\in\mathcal{J}\setminus\mathcal{J}_+.
\end{cases}
\end{equation*}
The recovered pair is a feasible solution of the full dual problem and defines the valid Benders cut $\eta\geq\widetilde\ell(\xx)$, where $\widetilde\ell(\xx)\coloneqq\vec a(\xx)^\top\widetilde{\vec\varphi}+\vec b(\xx)^\top\widetilde{\vec\psi}\leq Q(\xx)$ for every $\xx\in X$. Its value at $\widehat\xx$ equals that of $(\vec\varphi^+,\vec\psi^+)$, because the added dual variables multiply zero marginals.\end{repeatproposition}

\begin{proof}{Proof.}
Since $m(\widehat\xx)>0$, both active index sets are nonempty. Since $\vec C$ and the active dual variables are finite, every recovered dual variable is finite. The active dual variables remain feasible on $\mathcal{I}_+\times\mathcal{J}_+$. For $i\notin\mathcal{I}_+$ and $j\in\mathcal{J}_+$, the first minimum in~\eqref{eq:zero-marginal-dual-recovery} gives $\widetilde\varphi_i+\psi_j^+\leq C_{ij}$. For any $i\in\mathcal{I}$ and $j\notin\mathcal{J}_+$, the second minimum gives $\widetilde\varphi_i+\widetilde\psi_j\leq C_{ij}$. These cases cover every dual constraint of the original subproblem, and weak duality proves the stated cut inequality. The added dual variables have zero coefficients in the objective at $\widehat\xx$, so the dual objective value is unchanged.
\Halmos\end{proof}

\begingroup
\subsection{Primal Recovery for Balanced OT}\label{app:balanced-primal-recovery}

We apply the rounding procedure of \citet{altschuler2017near} on the active support. For a positive unit-mass matrix $\vec F$, the procedure first scales down rows whose sums exceed their prescribed marginals, then scales down columns in the same way, and finally fills the remaining deficits. For each row $i\in\mathcal{I}$ and column $j\in\mathcal{J}$, define the scaling factors and the resulting matrices by
\begin{subequations}\label{eq:balanced-rounding}
\setlength{\abovedisplayskip}{5pt} \setlength{\belowdisplayskip}{5pt} \setlength{\abovedisplayshortskip}{5pt} \setlength{\belowdisplayshortskip}{5pt}
\begin{alignat}{2}
d_i^{\rm r}&\coloneqq\min\left\{\frac{\bar a_i}{(\vec F\one)_i},1\right\},\qquad
&\vec F^{\rm r}&\coloneqq\diag(\vec d^{\rm r})\vec F\label{eq:balanced-row-scaling}\\
d_j^{\rm c}&\coloneqq\min\left\{\frac{\bar b_j}{((\vec F^{\rm r})^\top\one)_j},1\right\},\qquad
&\vec F^{\rm rc}&\coloneqq\vec F^{\rm r}\diag(\vec d^{\rm c}).\label{eq:balanced-column-scaling}
\end{alignat}
The marginal deficits and the rounded matrix are
\begin{gather}
\uu\coloneqq\bar{\vec a}-\vec F^{\rm rc}\one,
\quad
\vv\coloneqq\bar{\vec b}-(\vec F^{\rm rc})^\top\one,
\quad
\omega\coloneqq\one^\top\uu=\one^\top\vv,
\label{eq:balanced-marginal-deficits}\\
\operatorname{Round}(\vec F;\bar{\vec a},\bar{\vec b})
\coloneqq
\begin{cases}
\vec F^{\rm rc}+\dfrac{\uu\vv^\top}{\omega} & \omega>0\\[2pt]
\vec F^{\rm rc} & \omega=0
\end{cases}.
\label{eq:balanced-residual-correction}
\end{gather}
\end{subequations}

The row scaling gives $\vec F^{\rm r}\one\leq\bar{\vec a}$. The column scaling gives $(\vec F^{\rm rc})^\top\one\leq\bar{\vec b}$ and preserves the row inequalities because $\vec F^{\rm rc}\leq\vec F^{\rm r}$. Therefore, the deficits $\uu,\vv$ are nonnegative and satisfy $\one^\top\uu=\one^\top\vv=1-\one^\top\vec F^{\rm rc}\one=\omega$, because both prescribed marginals have unit mass. When $\omega>0$, the correction $\uu\vv^\top/\omega$ has row sums $\uu$ and column sums $\vv$, restoring both marginals. When $\omega=0$, nonnegativity implies that both deficit vectors are zero, so the marginal constraints already hold.

Applying the procedure with $\vec F=\vec P^t$ gives $\widehat{\vec P}=\operatorname{Round}(\vec P^t;\bar{\vec a},\bar{\vec b})\in\mathcal{U}(\bar{\vec a},\bar{\vec b})$. Multiplying by $m$ and restoring omitted entries as zeros gives a feasible solution of the original subproblem with transport cost $U=m\langle\vec C,\widehat{\vec P}\rangle$.

For this fixed feasible subproblem solution, any dual-feasible pair $(\vec\varphi,\vec\psi)$ on the same support gives $L=\vec a^\top\vec\varphi+\vec b^\top\vec\psi$. Using the marginal constraints,
\begin{equation}\label{eq:balanced-reduced-cost-gap}
g\coloneqq U-L
=m\sum_{i,j}(C_{ij}-\varphi_i-\psi_j)\widehat P_{ij}\geq0.
\end{equation}
Thus, $g$ bounds $Q(\widehat\xx)-L$ from above and, for fixed $U$, decreases by the increase in $L$.
\par\endgroup

\subsection{Proof of Proposition~\ref{prop:balanced-regularized-duality}}\label{app:proof-balanced-regularized-duality}

\begin{repeatproposition}[Proposition~\ref*{prop:balanced-regularized-duality} {\bf(Dual representation of the regularized value function)}.]
For every $\varepsilon>0$ and positive balanced marginals $(\vec a,\vec b)$,
\begin{equation*}\tag{\ref*{opt:balanced-regularized-dual}}
\mathcal{Q}_\varepsilon(\vec a,\vec b)=\max_{(\vec\varphi,\vec\psi)\in\mathcal{D}_{\vec C,\varepsilon}}\left\{\vec a^\top\vec\varphi+\vec b^\top\vec\psi\right\}.
\end{equation*}
Moreover, $\mathcal{D}_{\vec C,\varepsilon}\subseteq\mathcal{D}_{\vec C}$. Hence, every point in $\mathcal{D}_{\vec C,\varepsilon}$ yields an affine lower bound for both the regularized and original subproblem value functions on the active support.
\end{repeatproposition}

\begin{proof}{Proof.}
Consider the second minimization problem in~\eqref{opt:balanced-regularized-subproblem}. The strictly positive feasible matrix $\bar{\vec a}\bar{\vec b}^\top$ ensures strong Lagrangian duality and attainment of the dual optimum. Minimizing the Lagrangian over the nonnegative entries of $\vec P$, multiplying the resulting dual objective by $m$, and adding $\varepsilon m$ yields $\mathcal{Q}_\varepsilon(\vec a,\vec b)=\max_{\vec\varphi,\vec\psi}\{\vec a^\top\vec\varphi+\vec b^\top\vec\psi+\varepsilon m[1-\Xi_\varepsilon(\vec\varphi,\vec\psi)]\}$.
For any $\theta\in\R$, jointly shifting the dual variables to $(\vec\varphi+\theta\one/2,\vec\psi+\theta\one/2)$ changes the linear term by $\theta m$ and multiplies $\Xi_\varepsilon$ by $e^{\theta/\varepsilon}$. For fixed dual variables, the shifted objective is maximized over $\theta$ at $\theta=-\varepsilon\log\Xi_\varepsilon$, where the shifted exponential sum equals one and the objective reduces to its linear term. Any pair with $\Xi_\varepsilon<1$ can also be shifted to this boundary while increasing its linear objective. This proves \eqref{opt:balanced-regularized-dual}. Finally, if $\Xi_\varepsilon(\vec\varphi,\vec\psi)\leq1$, every nonnegative exponential in the sum is at most one. Thus, $\varphi_i+\psi_j\leq C_{ij}$ for all $(i,j)$, which proves $\mathcal{D}_{\vec C,\varepsilon}\subseteq\mathcal{D}_{\vec C}$.
\Halmos\end{proof}

\subsection{Proof of Theorem~\ref{thm:balanced-gap-decomposition}}\label{app:proof-balanced-gap-decomposition}

\begin{repeattheorem}[Theorem~\ref*{thm:balanced-gap-decomposition} {\bf(Exact decomposition of the gap)}.]
Fix positive balanced marginals $(\vec a,\vec b)$ of mass $m$, and let $(\vec\varphi^t,\vec\psi^t,\vec P^t)$ be the Sinkhorn state after a completed marginal update in~\eqref{eq:sinkhorn-state}. Let $\vec P^\varepsilon$ be the unique minimizer in~\eqref{opt:balanced-regularized-subproblem} at the same regularization parameter $\varepsilon$. Then
\begin{align*}
\mathcal{Q}_\varepsilon(\vec a,\vec b)-\mathcal{L}^t(\vec a,\vec b)
&=
\varepsilon m\KL(\vec P^\varepsilon\mathbin\|\vec P^t), \tag{\ref*{eq:balanced-regularized-gap}}\\
\mathcal{Q}(\vec a,\vec b)-\mathcal{L}^t(\vec a,\vec b)
&=
\mathcal{B}_\varepsilon(\vec a,\vec b)
+
\varepsilon m\KL(\vec P^\varepsilon\mathbin\|\vec P^t). \tag{\ref*{eq:balanced-original-gap}}
\end{align*}
The matrix $\vec P^\varepsilon$ is also the unique minimizer of $\KL(\vec P\mathbin\|\vec P^t)$ over $\mathcal{U}(\bar{\vec a},\bar{\vec b})$.
\end{repeattheorem}

\begin{proof}{Proof.}
For any $\vec P\in\mathcal{U}(\bar{\vec a},\bar{\vec b})$, substituting $\varepsilon\log P^t_{ij}=\varphi_i^t+\psi_j^t-C_{ij}$ and using the marginal constraints gives $m[\langle\vec C,\vec P\rangle-\varepsilon H(\vec P)]-\mathcal{L}^t(\vec a,\vec b)=\varepsilon m\KL(\vec P\mathbin\|\vec P^t)$. The linear terms in the KL divergence cancel because $\vec P$ and $\vec P^t$ both have unit mass. Evaluating this identity at $\vec P^\varepsilon$ proves~\eqref{eq:balanced-regularized-gap}. Adding $\mathcal{B}_\varepsilon(\vec a,\vec b)=\mathcal{Q}(\vec a,\vec b)-\mathcal{Q}_\varepsilon(\vec a,\vec b)$ proves~\eqref{eq:balanced-original-gap}. Moreover, $\varepsilon m>0$ and $\mathcal{L}^t(\vec a,\vec b)$ is independent of $\vec P$, so minimizing either side of this identity over $\mathcal{U}(\bar{\vec a},\bar{\vec b})$ gives the same unique minimizer $\vec P^\varepsilon$.
\Halmos\end{proof}

\subsection{Proof of Proposition~\ref{cor:balanced-regularization-bias}}\label{app:proof-balanced-regularization-bias}

\begin{repeatproposition}[Proposition~\ref*{cor:balanced-regularization-bias} {\bf(Bounds on regularization bias)}.]
Fix positive balanced marginals $(\vec a,\vec b)$ of mass $m$. Over $\vec P\in\mathcal{U}(\bar{\vec a},\bar{\vec b})$ satisfying $m\langle\vec C,\vec P\rangle=\mathcal{Q}(\vec a,\vec b)$, let $\vec P^0$ maximize $H(\vec P)$ and set $H^\star\coloneqq H(\vec P^0)$. Then
\begin{equation*}\tag{\ref*{eq:balanced-regularization-bias-bounds}}
\varepsilon m\max\{H(\bar{\vec a}),H(\bar{\vec b})\}
\leq
\varepsilon m H^\star
\leq
\mathcal{B}_\varepsilon(\vec a,\vec b)
\leq
\varepsilon m[H(\bar{\vec a})+H(\bar{\vec b})]
\leq
\varepsilon m\log n'.
\end{equation*}
For fixed $(\vec a,\vec b,\vec C)$, $\mathcal{B}_\varepsilon(\vec a,\vec b)=\varepsilon mH^\star+o(\varepsilon)$ as $\varepsilon\downarrow0$.
\end{repeatproposition}

\begin{proof}{Proof.}
The bounds follow from the optimality inequality in
\citet[Eq.~(4.5)]{peyre2019computational} and the standard bounds on joint entropy in terms of its marginal entropies, each of which is at most the logarithm of the marginal dimension. The first-order expansion follows from continuity of entropy and the convergence of $\vec P^\varepsilon$ to the maximum-entropy optimal solution $\vec P^0$ \citep[Proposition~4.1]{peyre2019computational}.
\Halmos\end{proof}

\subsection{Proof of Corollary~\ref{cor:balanced-computable-gap}}\label{app:proof-balanced-computable-gap}

\begin{repeatcorollary}[Corollary~\ref*{cor:balanced-computable-gap} {\bf(Computable bound on the gap)}.]
Under the conditions of Theorem~\ref{thm:balanced-gap-decomposition}, let $\widehat{\vec P}\in\mathcal{U}(\bar{\vec a},\bar{\vec b})$ have transport cost $U=m\langle\vec C,\widehat{\vec P}\rangle$. Then
\begin{equation*}\tag{\ref*{eq:balanced-computable-gap}}
0\leq \mathcal{Q}(\vec a,\vec b)-\mathcal{L}^t(\vec a,\vec b)
\leq g^t\coloneqq U-\mathcal{L}^t(\vec a,\vec b)
=\varepsilon m\left[H(\widehat{\vec P})+\KL(\widehat{\vec P}\mathbin\|\vec P^t)\right].
\end{equation*}
\end{repeatcorollary}

\begin{proof}{Proof.}
Primal and dual feasibility give $0\leq \mathcal{Q}(\vec a,\vec b)-\mathcal{L}^t(\vec a,\vec b)\leq U-\mathcal{L}^t(\vec a,\vec b)$. The marginal constraints of $\widehat{\vec P}$ and~\eqref{eq:sinkhorn-state} give $U-\mathcal{L}^t=-\varepsilon m\sum_{i,j}\widehat P_{ij}\log P^t_{ij}$. Since $\widehat{\vec P}$ and $\vec P^t$ both have unit mass, the definitions of entropy and KL divergence yield~\eqref{eq:balanced-computable-gap}.
\Halmos\end{proof}

\subsection{Proof of Proposition~\ref{prop:successive-c-transforms}}\label{app:proof-successive-c-transforms}

\begin{repeatproposition}[Proposition~\ref*{prop:successive-c-transforms} {\bf(Cut strengthening by successive $c$-transforms)}.]
For the Sinkhorn state in~\eqref{eq:sinkhorn-state}, set
\begin{align*}
\varphi_i^c\coloneqq\min_{j\in\mathcal{J}}\{C_{ij}-\psi_j^t\},\qquad
\psi_j^{cc}\coloneqq\min_{i\in\mathcal{I}}\{C_{ij}-\varphi_i^c\}\tag{\ref*{eq:row-first-c-transforms}}
\end{align*}
for all $i\in\mathcal{I}$ and $j\in\mathcal{J}$.
\begin{enumerate}[label=(\alph*),ref=(\alph*),leftmargin=*,itemsep=2pt,topsep=2pt]
\item Both $(\vec\varphi^c,\vec\psi^t)$ and $(\vec\varphi^c,\vec\psi^{cc})$ lie in $\mathcal{D}_{\vec C}$, and further $c$-transforms leave $(\vec\varphi^c,\vec\psi^{cc})$ unchanged.
\item For every nonnegative balanced pair $(\vec a',\vec b')$ of mass $m'$ on the active support,
\[
\mathcal{L}^{cc}(\vec a',\vec b')\coloneqq(\vec a')^\top\vec\varphi^c+(\vec b')^\top\vec\psi^{cc}\geq \mathcal{L}^t(\vec a',\vec b')+m'\delta_t,
\]
where $\mathcal{L}^t(\vec a',\vec b')\coloneqq(\vec a')^\top\vec\varphi^t+(\vec b')^\top\vec\psi^t$.
\item At $\widehat\xx$, the gain $G^{cc}\coloneqq \mathcal{L}^{cc}(\vec a,\vec b)-\mathcal{L}^t(\vec a,\vec b)$ satisfies $G^{cc}\geq\varepsilon m\bigl[H(\bar{\vec a})+\KL(\bar{\vec a}\mathbin\|\vec P^t\one)\bigr]$.
\item Consequently,
\begin{equation*}\tag{\ref*{eq:strengthened-cut-bounds}}
\begin{aligned}
\mathcal{L}^{cc}(\vec a,\vec b)&\geq \mathcal{Q}_\varepsilon(\vec a,\vec b)+\varepsilon m\bigl[H(\bar{\vec a})+\KL(\bar{\vec a}\mathbin\|\vec P^t\one)-\KL(\vec P^\varepsilon\mathbin\|\vec P^t)\bigr],\\
\mathcal{Q}(\vec a,\vec b)-\mathcal{L}^{cc}(\vec a,\vec b)&\leq\varepsilon m\bigl[H(\bar{\vec b})+\KL(\vec P^\varepsilon\mathbin\|\vec P^t)\bigr].
\end{aligned}
\end{equation*}
\end{enumerate}
Column-first transforms $\psi_j^c\coloneqq\min_i\{C_{ij}-\varphi_i^t\}$ and $\varphi_i^{cc}\coloneqq\min_j\{C_{ij}-\psi_j^c\}$ satisfy \ref{part:successive-c-transforms-fixed-point}--\ref{part:successive-c-transforms-gap} symmetrically.
\end{repeatproposition}

\begin{proof}{Proof.}
Write $\vec\zeta\coloneqq\vec\varphi^c-\vec\varphi^t$ and $\vec\xi\coloneqq\vec\psi^{cc}-\vec\psi^t$. For every $i\in\mathcal{I}$ and $j\in\mathcal{J}$, equation~\eqref{eq:row-first-c-transforms} gives
\[
\zeta_i=\min_{j\in\mathcal{J}}\Sigma_{ij}^t,\qquad
\xi_j=\min_{i\in\mathcal{I}}\{C_{ij}-\varphi_i^c-\psi_j^t\}.
\]

\emph{Part~\ref{part:successive-c-transforms-fixed-point}.} For every $(i,j)$, the definition of $\zeta_i$ gives $\Sigma_{ij}^t-\zeta_i\geq0$, so $(\vec\varphi^c,\vec\psi^t)\in\mathcal{D}_{\vec C}$. The definition of $\xi_j$ then gives $C_{ij}-\varphi_i^c-\psi_j^{cc}\geq0$, proving $(\vec\varphi^c,\vec\psi^{cc})\in\mathcal{D}_{\vec C}$. Feasibility of $(\vec\varphi^c,\vec\psi^t)$ also gives $\vec\xi\geq\vzero$, so
\[
\min_{j\in\mathcal{J}}\{C_{ij}-\psi_j^{cc}\}\leq\min_{j\in\mathcal{J}}\{C_{ij}-\psi_j^t\}=\varphi_i^c.
\]
Feasibility of $(\vec\varphi^c,\vec\psi^{cc})$ gives the reverse inequality. Together with the definition of the column transform, this yields, for every $i\in\mathcal{I}$ and $j\in\mathcal{J}$,
\begin{equation}\label{eq:c-transform-idempotence}
\min_{j\in\mathcal{J}}\{C_{ij}-\psi_j^{cc}\}=\varphi_i^c,\qquad
\min_{i\in\mathcal{I}}\{C_{ij}-\varphi_i^c\}=\psi_j^{cc},
\end{equation}
so further alternating transforms leave the pair unchanged.

\emph{Part~\ref{part:successive-c-transforms-domination}.} Since $\delta_t$ is the smallest entry of $\vec\Sigma^t$, we have $\vec\zeta\geq\delta_t\one$. For any nonnegative balanced pair $(\vec a',\vec b')$ of mass $m'$ on the active support, $\vec\xi\geq\vzero$ gives
\[\mathcal{L}^{cc}(\vec a',\vec b')-\mathcal{L}^t(\vec a',\vec b')=(\vec a')^\top\vec\zeta+(\vec b')^\top\vec\xi\geq m'\delta_t.\]

\emph{Part~\ref{part:successive-c-transforms-gain}.} By~\eqref{eq:sinkhorn-state}, $\zeta_i=-\varepsilon\log\max_jP^t_{ij}\geq-\varepsilon\log(\vec P^t\one)_i$, because $\max_jP^t_{ij}\leq\sum_jP^t_{ij}$. Weighting by $a_i=m\bar a_i$ and summing gives
\[
\vec a^\top\vec\zeta\geq-\varepsilon m\sum_i\bar a_i\log(\vec P^t\one)_i=\varepsilon m\bigl[H(\bar{\vec a})+\KL(\bar{\vec a}\mathbin\|\vec P^t\one)\bigr],
\]
where the equality uses that $\vec P^t\one$ has unit mass. Since $\vec b^\top\vec\xi\geq0$, this proves the bound on $G^{cc}$.

\emph{Part~\ref{part:successive-c-transforms-gap}.} Theorem~\ref{thm:balanced-gap-decomposition} gives $\mathcal{L}^t(\vec a,\vec b)=\mathcal{Q}_\varepsilon(\vec a,\vec b)-\varepsilon m\KL(\vec P^\varepsilon\mathbin\|\vec P^t)$, and adding part~\ref{part:successive-c-transforms-gain} proves the first inequality in~\eqref{eq:strengthened-cut-bounds}. Theorem~\ref{thm:balanced-gap-decomposition} and Proposition~\ref{cor:balanced-regularization-bias} give $\mathcal{Q}(\vec a,\vec b)-\mathcal{L}^t(\vec a,\vec b)\leq\varepsilon m[H(\bar{\vec a})+H(\bar{\vec b})+\KL(\vec P^\varepsilon\mathbin\|\vec P^t)]$. Subtracting part~\ref{part:successive-c-transforms-gain} and dropping the nonnegative term $\varepsilon m\KL(\bar{\vec a}\mathbin\|\vec P^t\one)$ proves the second inequality. For a feasible normalized subproblem solution $\widehat{\vec P}$ with transport cost $U=m\langle\vec C,\widehat{\vec P}\rangle$, the same argument with~\eqref{eq:balanced-computable-gap} and $H(\widehat{\vec P})\leq H(\bar{\vec a})+H(\bar{\vec b})$ gives $U-\mathcal{L}^{cc}(\vec a,\vec b)\leq\varepsilon m[H(\bar{\vec b})+\KL(\widehat{\vec P}\mathbin\|\vec P^t)]$. Interchanging rows and columns proves the statements for the column-first transforms.
\Halmos\end{proof}

\paragraph{Comparison with a Sinkhorn row update.}
Starting from the Sinkhorn state in~\eqref{eq:sinkhorn-state}, one further row update increases the cut value at $\widehat\xx$ by $\varepsilon m\KL(\bar{\vec a}\mathbin\|\vec P^t\one)$. This quantity is zero immediately after a row update. Part~\ref{part:successive-c-transforms-gain} guarantees that the row-first $c$-transforms increase the cut value by at least this amount plus $\varepsilon mH(\bar{\vec a})$. Each transform requires one pass of minima over the reduced costs, the same order of computational work as a single Sinkhorn marginal update.

\begin{remark}[Order of the transforms]\label{rem:balanced-transform-order}
On the active support, the bound in part~\ref{part:successive-c-transforms-gain} involves only the entropy of the marginal transformed first. Choosing the marginal with the larger entropy for the first transform therefore guarantees $G^{cc}\geq\varepsilon m\max\{H(\bar{\vec a}),H(\bar{\vec b})\}$, which equals the lower bound on the regularization bias in Proposition~\ref{cor:balanced-regularization-bias}, and gives the first inequality in
\begin{align*}
\mathcal{Q}-\mathcal{L}^{cc}&\leq\varepsilon m[\min\{H(\bar{\vec a}),H(\bar{\vec b})\}+\KL(\vec P^\varepsilon\mathbin\|\vec P^t)]\\
&\leq\varepsilon m[\max\{H(\bar{\vec a}),H(\bar{\vec b})\}+\KL(\vec P^\varepsilon\mathbin\|\vec P^t)]\leq \mathcal{Q}-\mathcal{L}^t.
\end{align*}
The last inequality follows from Theorem~\ref{thm:balanced-gap-decomposition} and Proposition~\ref{cor:balanced-regularization-bias}. With this transform order, $g^{cc}\leq\varepsilon m[\min\{H(\bar{\vec a}),H(\bar{\vec b})\}+\KL(\widehat{\vec P}\mathbin\|\vec P^t)]$, whereas Section~\ref{sec:balanced-gap-analysis} shows that $g^t\geq\varepsilon m\max\{H(\bar{\vec a}),H(\bar{\vec b})\}$ for every unstrengthened cut. This choice maximizes the entropy term in the gain guarantee, but it need not maximize the actual gain at an iterate.

The fixed-point property in part~\ref{part:successive-c-transforms-fixed-point} is standard~\citep[Proposition~3.1]{peyre2019computational}: two transforms suffice to reach a fixed point, but their tight constraints need not support a feasible solution satisfying both marginals. The remaining gap $\mathcal{Q}-\mathcal{L}^{cc}$ can therefore stay positive.
\end{remark}

\begin{remark}[Zero marginals]\label{rem:balanced-zero-marginal-strengthening}
We now distinguish the full index sets $\mathcal{I},\mathcal{J}$ from the active sets $\mathcal{I}_+,\mathcal{J}_+$. Applying either transform order on the active support and then recovering omitted dual variables preserves the strengthened cut value at $\widehat\xx$, so all gain and gap bounds at that point continue to hold. Proposition~\ref{prop:zero-marginal-dual-recovery} gives validity for every $\xx\in X$. Part~\ref{part:successive-c-transforms-domination} of Proposition~\ref{prop:successive-c-transforms} compares marginals on the active support, so it does not imply domination at every $\xx\in X$ after the omitted dual variables of the unstrengthened and strengthened cuts are recovered separately.

Recovering first and then applying either transform order over the full index sets also gives a valid cut. Starting from a feasible pair, each transform can only increase the dual variables it updates, so this cut dominates the recovered unstrengthened cut at every $\xx\in X$. If only rows have zero marginals, every column is active, so the row transform over the full index sets gives the active rows the values in~\eqref{eq:row-first-c-transforms}, and the subsequent column transform can only increase the column dual variables. Therefore, parts~\ref{part:successive-c-transforms-gain} and~\ref{part:successive-c-transforms-gap} for the row-first transforms continue to hold. The case in which only columns have zero marginals is symmetric. Otherwise, the lower bounds on the gain in terms of marginal entropy need not hold because constraints involving the recovered coordinates can prevent increases in the active dual variables.
\end{remark}

\subsection{Proof of Lemma~\ref{lem:block-kl-projections}}\label{app:proof-block-kl-projections}

\begin{repeatlemma}[Lemma~\ref*{lem:block-kl-projections} {\bf(Closed-form KL projections)}.]
Let $\mathcal{S}_1,\ldots,\mathcal{S}_{n_g}$ be nonempty, pairwise disjoint subsets of $\mathcal{A}$, and let $c_l,h_l>0$. Consider the set $\Gamma_{\leq}=\{\vec{P}\geq\vzero\mid c_l\sum_{\alpha\in\mathcal{S}_l}P_\alpha\leq h_l\text{ for }l=1,\ldots,n_g\}$, and let $\Gamma_{=}$ denote the set obtained by replacing these inequalities with equalities. For any $\vec{Z}>\vzero$, the KL projection onto either set has the following entries for each $l\in\{1,\ldots,n_g\}$ and $\alpha\in\mathcal{S}_l$:
\begin{equation*}\tag{\ref*{eq:block-kl-projection}}
P^\star_\alpha=s_lZ_\alpha,\qquad
s_l=
\begin{cases}
\displaystyle\min\left\{1,\frac{h_l}{c_l\sum_{\alpha'\in\mathcal{S}_l}Z_{\alpha'}}\right\}
& \text{for }\Gamma_{\leq}\\[1.1em]
\displaystyle\frac{h_l}{c_l\sum_{\alpha'\in\mathcal{S}_l}Z_{\alpha'}}
& \text{for }\Gamma_{=}
\end{cases}.
\end{equation*}
All other entries remain unchanged.
\end{repeatlemma}

\begin{proof}{Proof.}
Because the sets $\mathcal{S}_l$ are pairwise disjoint, the KL objective and the constraints separate over these sets. Let $\vec{P}^\star$ be given by~\eqref{eq:block-kl-projection}, with $P^\star_\alpha=Z_\alpha$ outside their union. The assumptions $c_l,h_l>0$ and $\vec{Z}>\vzero$ ensure that $\vec{P}^\star>\vzero$. For inequality constraint $l$, choose the dual variable $\mu_l=-(\log s_l)/c_l\geq0$. Then $\log(P^\star_\alpha/Z_\alpha)+\mu_lc_l=0$ for every $\alpha\in\mathcal{S}_l$, verifying stationarity. The candidate satisfies the constraint by construction. If $s_l<1$, the constraint holds with equality, and if $s_l=1$, then $\mu_l=0$. Thus, complementary slackness also holds for every group.

For an equality constraint, the same dual variable is unrestricted, and the prescribed factor satisfies both the constraint and stationarity. Each KL term outside the sets $\mathcal{S}_l$ is minimized at $P^\star_\alpha=Z_\alpha$. Hence, the candidate satisfies the Karush--Kuhn--Tucker (KKT) conditions for either projection problem. These conditions are sufficient for optimality, and strict convexity of the KL objective gives uniqueness.
\Halmos\end{proof}

\subsection{Optimal Dual Solutions with Finite Entries}\label{app:proof-regularized-dual-attainment}

We use the normalization in Section~\ref{sec:dykstra-cut-generation} and the regularized dual feasible set $\mathcal{D}_{\vec{C},\varepsilon}$ from Section~\ref{sec:constrained-gap-analysis}.

\begin{proposition}[Optimal dual solutions with finite entries]\label{prop:regularized-dual-attainment}
Fix $\varepsilon>0$ and $\xx\in X$, and write $\vec e=\vec e(\xx)$, $\vec w=\vec w(\xx)$, and $m=m(\xx)$. Suppose $\mathcal{F}(\bar{\vec e},\bar{\vec w})\neq\varnothing$. There exists a feasible pair of dual vectors $(\vec\varphi,\vec\lambda)\in\mathcal{D}_{\vec{C},\varepsilon}$ with finite entries satisfying
\[
\vec e^\top\vec\varphi-\vec w^\top\vec\lambda
=Q_\varepsilon(\vec e,\vec w)
\]
if and only if $\mathcal{F}(\bar{\vec e},\bar{\vec w})$ contains a strictly positive feasible subproblem solution. In this case,
\begin{equation}\label{opt:constrained-regularized-dual}
Q_\varepsilon(\vec e,\vec w)
=
\max_{(\vec{\varphi},\vec\lambda)\in\mathcal{D}_{\vec{C},\varepsilon}}
\left\{\vec e^\top\vec{\varphi}-\vec w^\top\vec\lambda\right\}.
\end{equation}
Every pair in $\mathcal{D}_{\vec{C},\varepsilon}$ is also feasible for the dual problem of the original subproblem, so $\mathcal{D}_{\vec{C},\varepsilon}\subseteq\mathcal{D}_{\vec{C}}$.
\end{proposition}

\begin{proof}{Proof.}
For finite dual variables $(\vec\varphi,\vec\lambda)$, write $T_\alpha=\exp(-\Sigma_\alpha(\vec\varphi,\vec\lambda)/\varepsilon)$, so that $\sum_\alpha T_\alpha=\Xi_\varepsilon(\vec\varphi,\vec\lambda)$. For any feasible normalized subproblem solution $\vec P$, the definition of KL divergence and $\vec E\vec P=\bar{\vec e}$ give
\[
\langle\vec C,\vec P\rangle-\varepsilon H(\vec P)-\bar{\vec e}^\top\vec\varphi+\bar{\vec w}^\top\vec\lambda
=\varepsilon\KL(\vec P\mathbin\|\vec T)+\varepsilon\Bigl(1-\sum_\alpha T_\alpha\Bigr)+\vec\lambda^\top(\bar{\vec w}-\vec S\vec P).
\]
If the dual variables lie in $\mathcal D_{\vec C,\varepsilon}$, all three terms on the right are nonnegative. Minimizing over $\vec P$ and multiplying by $m$ gives $\vec e^\top\vec\varphi-\vec w^\top\vec\lambda\leq Q_\varepsilon(\vec e,\vec w)$. If equality holds, the KL term must vanish at the primal optimum $\vec P^\varepsilon$, so $\vec P^\varepsilon=\vec T>\vzero$. This proves necessity.

Conversely, suppose a strictly positive feasible subproblem solution exists. By Section~\ref{sec:dykstra-cut-generation}, $\vec P^\varepsilon$ minimizes $\KL(\vec P\mathbin\|\vec K)$ over the feasible set. Normalizing $\vec K$ to unit mass does not change this minimizer. By \citet[Theorem~3.1]{csiszar2004information}, the KL projection is positive wherever any feasible subproblem solution is positive. Hence, $\vec P^\varepsilon>\vzero$. Since all constraints are affine, the refined Slater condition holds \citep[Section~5.2.3]{boyd2004convex}. The KKT conditions for minimizing $\varepsilon\KL(\vec P\mathbin\|\vec K)$ therefore give finite dual variables $\vec\varphi$ and $\vec\lambda\geq\vzero$ satisfying
\[
\vec\Sigma(\vec\varphi,\vec\lambda)=-\varepsilon\log\vec P^\varepsilon,
\qquad
\vec\lambda^\top(\bar{\vec w}-\vec S\vec P^\varepsilon)=0.
\]
Thus, $\vec T=\vec P^\varepsilon$ has unit mass, so the dual variables are feasible and all three terms in the gap vanish. This proves~\eqref{opt:constrained-regularized-dual}. Finally, $\sum_\alpha T_\alpha\leq1$ implies $T_\alpha\leq1$ and hence $\Sigma_\alpha\geq0$ for every $\alpha$, proving $\mathcal D_{\vec C,\varepsilon}\subseteq\mathcal D_{\vec C}$.
\Halmos\end{proof}

\begingroup
\paragraph{Positive solutions and tight inequalities.}\label{para:positive-feasibility-examples}
Two examples show that the condition of Proposition~\ref{prop:regularized-dual-attainment} concerns positivity and not slack in the inequalities, and that Theorem~\ref{thm:constrained-gap-decomposition} does not require it. Take $m=1$, $\vec E=(1,1)$, $e=1$, and $\vec{C}=(0,0)$. Under $P_1\leq1/2$ and $P_2\leq1/2$, the only feasible solution is $(1/2,1/2)>\vzero$, although both inequalities are tight. The finite dual solution $\varphi=-\varepsilon\log2$ and $\vec\lambda=\vzero$ attains $Q_\varepsilon=-\varepsilon\log2$.

With the single inequality $P_1\leq0$, the only feasible solution is $(0,1)$ and $Q_\varepsilon=0$. Every pair $(\varphi,\lambda)$ in $\mathcal{D}_{\vec{C},\varepsilon}$ with finite entries satisfies
\[
\varphi\leq-\varepsilon\log(1+e^{-\lambda/\varepsilon})<0,
\qquad\lambda\geq0.
\]
The supremum of the regularized dual objective is zero, approached as $\lambda\to\infty$ but not attained by any dual solution with finite entries. Nevertheless, $\varphi^t=-\varepsilon\log2$, $\lambda^t=0$, and $\vec{P}^t=(1/2,1/2)$ satisfy the conditions of Theorem~\ref{thm:constrained-gap-decomposition}, with $Q_\varepsilon-L^t=\varepsilon\log2$.
\par\endgroup

\subsection{Proof of Proposition~\ref{prop:dykstra-benders-cuts}}\label{app:proof-dykstra-benders-cuts}

\begin{repeatproposition}[Proposition~\ref*{prop:dykstra-benders-cuts} {\bf(Benders cuts from Bregman--Dykstra iterates)}.]
Suppose the constraints are grouped as in Lemma~\ref{lem:block-kl-projections}. For any Bregman--Dykstra iterate $\widetilde{\vec{P}}^t$, the corrections determine dual variables $(\widetilde{\vec\varphi}^t,\widetilde{\vec\lambda}^t)$ with $\widetilde{\vec\lambda}^t\geq\vzero$ satisfying
$
\vec E^\top\widetilde{\vec\varphi}^t-\vec S^\top\widetilde{\vec\lambda}^t-\vec{C}
=\varepsilon\log\widetilde{\vec{P}}^t.
$
Define
\begin{equation*}\tag{\ref*{eq:dykstra-cut-state}}
\vec{P}^t\coloneqq\frac{\widetilde{\vec{P}}^t}{\sum_{\alpha\in\mathcal{A}}\widetilde P_\alpha^t},\qquad
\vec\varphi^t\coloneqq\widetilde{\vec\varphi}^t-\varepsilon\log\Bigl(\sum_{\alpha\in\mathcal{A}}\widetilde P_\alpha^t\Bigr)\vec q^{\,m},\qquad
\vec\lambda^t\coloneqq\widetilde{\vec\lambda}^t.
\end{equation*}
The normalized pair has reduced costs $-\varepsilon\log\vec P^t\geq\vzero$ and is feasible for the dual problem of the restricted subproblem. After the dual variables associated with the removed constraints are recovered, holding all dual variables fixed gives the valid Benders cut $\eta\geq\ell^t(\xx)\coloneqq\vec e(\xx)^\top\vec\varphi^t-\vec w(\xx)^\top\vec\lambda^t$ for every $\xx\in X$.
If $\sum_{\alpha\in\mathcal{A}}\widetilde P_\alpha^t=1$, the dual variables and the iterate are unchanged.
\end{repeatproposition}

\begin{proof}{Proof.}
Fix $\widehat\xx\in X$ at which the updates are performed, with each subproblem constraint assigned to exactly one block. For constraint $r$ in block $b$, let $\mathcal{S}_{b,r}$ contain its variable indices and let $c_{b,r}>0$ be their common coefficient, as in Lemma~\ref{lem:block-kl-projections}. These sets are pairwise disjoint within each block but may overlap across blocks. Set $\vec\nu^{(b)}=\log\vec{V}^{(b)}$. The correction entries on each $\mathcal{S}_{b,r}$ equal the reciprocal of the corresponding projection factor, so $\nu^{(b)}_\alpha$ is constant on this set and zero outside the union of the variable groups in block $b$. For any $\alpha\in\mathcal{S}_{b,r}$, define
\[
\begin{aligned}
\widetilde\varphi_{b,r}&=-\frac{\varepsilon}{c_{b,r}}\nu^{(b)}_\alpha
&&\text{for equality constraints},\\
\widetilde\lambda_{b,r}&=\frac{\varepsilon}{c_{b,r}}\nu^{(b)}_\alpha
&&\text{for inequality constraints}.
\end{aligned}
\]
Arrange these entries in the original constraint order to obtain $\widetilde{\vec\varphi}$ and $\widetilde{\vec\lambda}$. The factors in Lemma~\ref{lem:block-kl-projections} are positive and finite. Consequently, every iterate has positive, finite entries, and all associated dual variables have finite entries. For an inequality constraint, the projection factor is at most one, so the correction is at least one and $\nu^{(b)}_\alpha\geq0$. Hence, $\widetilde{\vec\lambda}\geq\vzero$.

Initialization and every Bregman--Dykstra block update preserve
\[
\log\vec{K}=\log\widetilde{\vec{P}}+\sum_b\vec\nu^{(b)}.
\]
For an update of block $b$, the sum $\log\widetilde{\vec{P}}+\vec\nu^{(b)}$ equals $\log\widetilde{\vec{P}}'$ both before and after the projection, while all other corrections remain unchanged. By the definitions of the dual variables and $\log\vec{K}=-\vec{C}/\varepsilon$,
\[
\vec E^\top\widetilde{\vec\varphi}
-\vec S^\top\widetilde{\vec\lambda}-\vec{C}
=-\varepsilon\sum_b\vec\nu^{(b)}-\vec{C}
=\varepsilon\log\widetilde{\vec{P}}.
\]
At update $t$, this proves the stated identity for the dual variables.

Let $T=\sum_{\alpha\in\mathcal{A}}\widetilde P_\alpha^t>0$. Since $\vec E^\top\vec q^{\,m}=\one$, the dual variables in~\eqref{eq:dykstra-cut-state} satisfy
\[
\vec{\Sigma}(\vec\varphi^t,\vec\lambda^t)
=-\varepsilon\log\widetilde{\vec{P}}^t+(\varepsilon\log T)\one
=-\varepsilon\log\vec{P}^t.
\]
The entries of $\vec{P}^t$ sum to one and each is at most one. Hence, $\Xi_\varepsilon(\vec\varphi^t,\vec\lambda^t)=1$, the reduced costs are nonnegative, and $\vec\lambda^t=\widetilde{\vec\lambda}^t\geq\vzero$. The pair is feasible for the dual problem of the restricted subproblem. The dual variables of the removed constraints, chosen as in Section~\ref{sec:dykstra-cut-generation}, extend it to a feasible solution of the full dual problem with the same value at $\widehat\xx$, and weak duality gives the stated Benders cut for every $\xx\in X$. If $T=1$, the adjustment is zero.
\Halmos\end{proof}

\begin{remark}[Recovery of omitted dual variables]\label{rem:omitted-dual-multipliers}
For the augmented balanced formulation of CFLP-2C and for CPMP, Proposition~\ref{prop:zero-marginal-dual-recovery} recovers the omitted dual variables. For CFLP-3C and HUB, all benchmark demands and marginals are positive. We keep all demand or marginal equalities but restrict the computation to facilities or hubs with positive capacity at $\widehat\xx$, omitting the other flow variables and their capacity and linking constraints.

For CFLP-3C, let $\varphi_j$ denote the dual variable associated with the demand constraint for customer $j$, and let $\lambda_i^{\rm cap}$ and $\lambda_{ij}^{\rm link}$ denote the dual variables associated with the facility capacity and linking constraints, respectively. For HUB, let $\varphi_p$ and $\psi_j$ denote the dual variables associated with the origin and destination marginal constraints, respectively, and let $\lambda_h^{\rm hub}$ denote the dual variable associated with the hub capacity constraint. Given a feasible dual solution of the restricted problem, use the first two formulas below for each facility $i\in\mathcal{I}$ with $s_i\widehat x_i=0$ and each customer $j\in\mathcal{J}$, and the third for each hub $h\in\mathcal{H}$ with $s_h\widehat x_h=0$:
\begin{equation}\label{eq:omitted-dual-multiplier-recovery}
\begin{aligned}
\lambda_i^{\rm cap}&=\left[\max_{j\in\mathcal{J}}\{\varphi_j-C_{ij}\}\right]_+\\
\lambda_{ij}^{\rm link}&=0\\
\lambda_h^{\rm hub}&=\left[\max_{p\in\mathcal{O},\,j\in\mathcal{J}}\{\varphi_p+\psi_j-C_{phj}\}\right]_+.
\end{aligned}
\end{equation}
Here, $[z]_+\coloneqq\max\{z,0\}$. These dual variables satisfy every omitted dual inequality and make zero contribution to the cut value at $\widehat\xx$. A feasible solution of the restricted problem extends to the full problem by inserting zeros, which preserves its transport cost, total mass, and entropy. Therefore, the state $\vec{P}^t$ of the restricted problem gives the gap decomposition, while the full set of recovered dual variables gives a valid cut. The recovered dual variables need not satisfy $\Xi_\varepsilon=1$ in the full problem.
\end{remark}

\subsection{Primal Recovery with Hub Capacities}\label{app:capacitated-primal-recovery}

Suppose each origin $p\in\mathcal O$ can ship to each destination $j\in\mathcal J$ through any hub $h\in\mathcal H$. The nonnegative supply and demand vectors $\bar{\vec a}$ and $\bar{\vec b}$ each have unit mass, and the normalized hub capacities $\bar s_h\geq0$ satisfy $\sum_h\bar s_h\geq1$. Starting from any nonnegative flow tensor $\vec F$, first scale down excess flow at each origin, then at each destination, and finally at each hub:
\begin{equation}\label{eq:capacitated-downward-scalings}
\begin{aligned}
F^{(1)}_{phj}&=F_{phj}\min\left\{1,\frac{\bar a_p}{\sum_{g,l}F_{pgl}}\right\}\\
F^{(2)}_{phj}&=F^{(1)}_{phj}\min\left\{1,\frac{\bar b_j}{\sum_{q,g}F^{(1)}_{qgj}}\right\}\\
G_{phj}&=F^{(2)}_{phj}\min\left\{1,\frac{\bar s_h}{\sum_{q,l}F^{(2)}_{qhl}}\right\}.
\end{aligned}
\end{equation}
Use a scaling factor of one when the denominator is zero. Since the three steps only reduce flow, the remaining supplies $u_p$, unmet demands $v_j$, and unused capacities $r_h$ are all nonnegative:
\begin{align*}
u_p&=\bar a_p-\sum_{h,j}G_{phj}\\
v_j&=\bar b_j-\sum_{p,h}G_{phj}\\
r_h&=\bar s_h-\sum_{p,j}G_{phj}.
\end{align*}
The total remaining supply equals the total unmet demand: $\omega\coloneqq\sum_p u_p=\sum_j v_j=1-\sum_{p,h,j}G_{phj}$. The unused capacity $W\coloneqq\sum_h r_h$ is at least $\omega$, since $\sum_h\bar s_h\geq1$. Distribute the remaining flow in proportion to unmet demand and unused capacity:
\begin{equation}\label{eq:capacitated-residual-correction}
\widehat P_{phj}=
\begin{cases}
G_{phj}+u_pr_hv_j/(\omega W)&\omega>0\\
G_{phj}&\omega=0
\end{cases}.
\end{equation}
If $\omega>0$, the added flow sums to $u_p$ at each origin and $v_j$ at each destination, while hub $h$ receives only $\omega r_h/W\leq r_h$. If $\omega=0$, $\vec G$ already satisfies both marginals. Thus, $m\widehat{\vec P}$ is feasible for the subproblem with these marginals and hub capacities, and $U=m\langle\vec C,\widehat{\vec P}\rangle$ is an upper bound on its value.

For hub transport, set $m=D=\one^\top\vec a=\one^\top\vec b$, use marginals $\vec a/D$ and $\vec b/D$, and let $\bar s_h=s_h\widehat x_h/D$. For the facility subproblem with customer-demand equalities and facility-capacity inequalities, take a single origin with marginal one, identify the intermediate index with facility $i$, and set $\bar b_j=d_j/D$ and $\bar s_i=s_i\widehat x_i/D$, where $D=\sum_jd_j$. The aggregate capacity constraint in the master problem implies $\sum_i\bar s_i\geq1$.

\begingroup
\paragraph{Linking constraints and fractional decisions.}
For binary facility decisions, the recovered subproblem solution also satisfies $\Pi_{ij}\leq d_j\widehat x_i$. If $\widehat x_i=0$, the capacity constraint forces all shipments from facility $i$ to zero. If $\widehat x_i=1$, nonnegativity and the customer-demand equality give $\Pi_{ij}\leq\sum_k\Pi_{kj}=d_j$.

At fractional values of the master problem variables, demand and capacity feasibility need not imply $\Pi_{ij}\leq d_j\widehat x_i$. The recovered subproblem solution must satisfy all linking bounds before its transport cost can be used as an upper bound. If any bound fails, a recovery procedure enforcing these bounds or exact LP optimization of the subproblem is needed.

Likewise, restricted routes or additional capacity constraints require a recovery procedure that respects them, or exact subproblem optimization.
\par\endgroup

\paragraph{Positive feasible solutions on the active support.}
On the active support, the benchmark problems admit positive feasible primal solutions even with tight total capacity. For HUB with positive origin and destination marginals, the tensor $P^\circ_{phj}=\bar a_p(\bar s_h/\sum_g\bar s_g)\bar b_j$ is positive on the active support and satisfies all capacities. With a singleton origin, the same formula is positive and satisfies all three CFLP-3C blocks for binary $\widehat\xx$. The constraint blocks of these restricted problems have positive right-hand sides, so the results on optimal dual solutions with finite entries and closed-form projections apply.

\subsection{Proof of Theorem~\ref{thm:constrained-gap-decomposition}}\label{app:proof-constrained-gap-decomposition}

\begin{repeattheorem}[Theorem~\ref*{thm:constrained-gap-decomposition} {\bf(Exact decomposition of the gap with inequality constraints)}.]
Suppose $\mathcal{F}(\bar{\vec e},\bar{\vec w})\neq\varnothing$. Let $(\vec\varphi^t,\vec\lambda^t)$ be a pair of dual vectors with finite entries satisfying $\vec\lambda^t\geq\vzero$ and $\Xi_\varepsilon(\vec\varphi^t,\vec\lambda^t)=1$, and define $P^t_\alpha=\exp[-\Sigma_\alpha(\vec\varphi^t,\vec\lambda^t)/\varepsilon]$ and $L^t=\vec e^\top\vec\varphi^t-\vec w^\top\vec\lambda^t$. Let $\vec{P}^\varepsilon$ be the unique normalized regularized solution at the same regularization parameter $\varepsilon$. Then
\begin{align*}
Q_\varepsilon(\vec e,\vec w)-L^t
&=
\varepsilon m\KL(\vec{P}^\varepsilon\mathbin\|\vec{P}^t)
+(\vec\lambda^t)^\top(\vec w-m\vec S\vec{P}^\varepsilon),
\tag{\ref*{eq:constrained-regularized-gap}}\\
Q(\vec e,\vec w)-L^t
&=
B_\varepsilon(\vec e,\vec w)
+\varepsilon m\KL(\vec{P}^\varepsilon\mathbin\|\vec{P}^t)
+(\vec\lambda^t)^\top(\vec w-m\vec S\vec{P}^\varepsilon).
\tag{\ref*{eq:constrained-original-gap}}
\end{align*}
\end{repeattheorem}

\begin{proof}{Proof.}
By~\eqref{eq:equality-determined-mass}, the nonempty normalized feasible set is a closed convex subset of the unit simplex and hence compact. The regularized objective is continuous and strictly convex on this set, so it has a unique minimizer $\vec{P}^\varepsilon$ in $\mathcal{F}(\bar{\vec e},\bar{\vec w})$.

By definition, $\vec{P}^t>\vzero$ and $\sum_{\alpha\in\mathcal{A}}P_\alpha^t=\Xi_\varepsilon(\vec\varphi^t,\vec\lambda^t)=1$. For any $\vec{P}\in\mathcal{F}(\bar{\vec e},\bar{\vec w})$, the equality constraints give $\vec E(m\vec{P})=\vec e$. Combining this identity with $\vec{C}-\vec E^\top\vec\varphi^t+\vec S^\top\vec\lambda^t=-\varepsilon\log\vec{P}^t$ gives
\begin{align*}
&m\langle\vec{C},\vec{P}\rangle-\varepsilon mH(\vec{P})
-\vec e^\top\vec\varphi^t+\vec w^\top\vec\lambda^t\\
&\quad=
-\varepsilon m\sum_\alpha P_\alpha\log P^t_\alpha
-\varepsilon mH(\vec{P})
+(\vec\lambda^t)^\top(\vec w-m\vec S\vec{P})\\
&\quad=
\varepsilon m\KL(\vec{P}\mathbin\|\vec{P}^t)
+(\vec\lambda^t)^\top(\vec w-m\vec S\vec{P}),
\end{align*}
where the last equality uses $\sum_{\alpha\in\mathcal{A}}P_\alpha=\sum_{\alpha\in\mathcal{A}}P_\alpha^t=1$. Minimizing over the normalized feasible set gives
\[
Q_\varepsilon(\vec e,\vec w)-L^t
=\min_{\vec{P}\in\mathcal{F}(\bar{\vec e},\bar{\vec w})}
\left\{
\varepsilon m\KL(\vec{P}\mathbin\|\vec{P}^t)
+(\vec\lambda^t)^\top(\vec w-m\vec S\vec{P})
\right\}.
\]
Since $L^t$ is independent of $\vec{P}$, this minimum is attained uniquely at $\vec{P}^\varepsilon$. Evaluating at this minimizer proves~\eqref{eq:constrained-regularized-gap}, and adding $B_\varepsilon(\vec e,\vec w)=Q(\vec e,\vec w)-Q_\varepsilon(\vec e,\vec w)$ proves~\eqref{eq:constrained-original-gap}.
\Halmos\end{proof}

\subsection{Proof of Proposition~\ref{cor:constrained-regularization-bias}}\label{app:proof-constrained-regularization-bias}

\begin{repeatproposition}[Proposition~\ref*{cor:constrained-regularization-bias} {\bf(Bounds on regularization bias with inequality constraints)}.]
Suppose $\mathcal{F}(\bar{\vec e},\bar{\vec w})\neq\varnothing$. Over $\vec{P}\in\mathcal{F}(\bar{\vec e},\bar{\vec w})$ satisfying $m\langle\vec{C},\vec{P}\rangle=Q(\vec e,\vec w)$, let $\vec{P}^0$ maximize entropy and set $H^\star=H(\vec{P}^0)$. Then
\begin{equation*}\tag{\ref*{eq:constrained-regularization-bias-bounds}}
\varepsilon mH^\star
\leq B_\varepsilon(\vec e,\vec w)
\leq
\varepsilon m
\max_{\vec{P}\in\mathcal{F}(\bar{\vec e},\bar{\vec w})}
H(\vec{P})
\leq \varepsilon m\log n'.
\end{equation*}
\end{repeatproposition}

\begin{proof}{Proof.}

Compactness of the normalized feasible set and continuity of entropy guarantee the existence of $\vec{P}^0$ and an entropy maximizer on this set. Evaluating the regularized objective at $\vec{P}^0$ gives $Q_\varepsilon(\vec e,\vec w)\leq Q(\vec e,\vec w)-\varepsilon mH^\star$, proving the lower bound. The normalized regularized minimizer $\vec{P}^\varepsilon$ is feasible and satisfies $m\langle\vec{C},\vec{P}^\varepsilon\rangle\geq Q(\vec e,\vec w)$, so
\[
\begin{aligned}
B_\varepsilon(\vec e,\vec w)
&=Q(\vec e,\vec w)-m\langle\vec{C},\vec{P}^\varepsilon\rangle+\varepsilon mH(\vec{P}^\varepsilon)
\leq\varepsilon mH(\vec{P}^\varepsilon)
\leq\varepsilon m\max_{\vec{P}\in\mathcal{F}(\bar{\vec e},\bar{\vec w})}H(\vec{P}).
\end{aligned}
\]
Finally, every feasible normalized subproblem solution has at most $n'$ entries and unit mass, so its entropy is at most $\log n'$. This proves the last inequality in~\eqref{eq:constrained-regularization-bias-bounds}.
\Halmos\end{proof}

\subsection{Proof of Corollary~\ref{cor:constrained-computable-gap}}\label{app:proof-constrained-computable-gap}

\begin{repeatcorollary}[Corollary~\ref*{cor:constrained-computable-gap} {\bf(Computable bound on the gap with inequality constraints)}.]
Under the conditions of Theorem~\ref{thm:constrained-gap-decomposition}, let $\widehat{\vec{P}}\in\mathcal{F}(\bar{\vec e},\bar{\vec w})$ have transport cost $U=m\langle\vec{C},\widehat{\vec{P}}\rangle$. Then
\begin{equation*}\tag{\ref*{eq:constrained-computable-gap}}
g^t\coloneqq U-L^t
=
\varepsilon m
\left[
H(\widehat{\vec{P}})
+\KL(\widehat{\vec{P}}\mathbin\|\vec{P}^t)
\right]
+(\vec\lambda^t)^\top
(\vec w-m\vec S\widehat{\vec{P}}).
\end{equation*}
In particular, $0\leq Q(\vec e,\vec w)-L^t\leq g^t$.
\end{repeatcorollary}

\begin{proof}{Proof.}
Apply the identity in the proof of Theorem~\ref{thm:constrained-gap-decomposition} with $\vec{P}=\widehat{\vec{P}}$ and add $\varepsilon mH(\widehat{\vec{P}})$ to both sides. This gives~\eqref{eq:constrained-computable-gap}. Feasibility for the original dual problem and primal feasibility yield $L^t\leq Q(\vec e,\vec w)\leq U$. Hence, $0\leq Q(\vec e,\vec w)-L^t\leq U-L^t=g^t$.
\Halmos\end{proof}

\subsection{Adjustments to Dual Variables for Equality Constraints}\label{app:equality-multiplier-adjustments}

\begin{proposition}[Increasing dual variables of equality constraints]\label{prop:equality-group-adjustment}
Fix a candidate solution $\widehat\xx\in X$ and a feasible solution of the original dual problem. Consider one equality constraint $c\sum_{\alpha\in\mathcal S}\Pi_\alpha=e$, where $\mathcal S\subseteq\mathcal A$ is nonempty, $c>0$, and $e\geq0$ is the right-hand side at $\widehat\xx$. For each $\alpha\in\mathcal S$, the reduced cost $\Sigma_\alpha$ is the slack in the dual constraint for $\Pi_\alpha$. With all other dual variables fixed, the largest feasible increase in the dual variable of this equality is
\[
\zeta=\frac{1}{c}\min_{\alpha\in\mathcal S}\Sigma_\alpha.
\]
The cut value at $\widehat\xx$ increases by $e\zeta\geq0$. If several such equalities involve disjoint sets of variables, their dual variables can be increased independently in this way. The resulting cut value at $\widehat\xx$ is the largest attainable by changing only these dual variables.
\end{proposition}

\begin{proof}{Proof.}
Increasing the dual variable by $\zeta$ uses $c\zeta$ of slack in each affected dual constraint, so feasibility requires $c\zeta\leq\Sigma_\alpha$ for every $\alpha\in\mathcal S$. The smallest slack therefore determines the largest feasible increase. Since the dual variable enters the cut with coefficient $e\geq0$, this increase maximizes the cut value with the other dual variables fixed. When the equalities involve disjoint sets of variables, no two updates affect the same dual constraint, so their gains add.
\Halmos\end{proof}

\paragraph{Expression in terms of the iteration state.}
For the normalized state $\vec P^t$ in Section~\ref{sec:constrained-gap-analysis}, the reduced costs satisfy $\Sigma^t_\alpha=-\varepsilon\log P^t_\alpha$, so the update for a single equality becomes
\begin{equation}\label{eq:equality-adjustment-from-iterate}
\zeta=\frac{1}{c}\min_{\alpha\in\mathcal S}\Sigma^t_\alpha
=-\frac{\varepsilon}{c}\log\max_{\alpha\in\mathcal S}P^t_\alpha.
\end{equation}
The update makes at least one dual constraint for $\alpha\in\mathcal S$ tight and leaves those outside $\mathcal S$ unchanged. For successive block updates, recompute the reduced costs from the current dual variables. For a fixed feasible subproblem solution, evaluate the bound on the cut gap using $\vec{P}^t$ before the adjustments to the dual variables and subtract the total gain, as described in Section~\ref{sec:constrained-cut-strengthening}.

\paragraph{Maximum possible improvement.}
Fix a feasible subproblem with finite value $Q(\vec e,\vec w)$ and a feasible dual solution $(\vec\varphi^t,\vec\lambda^t)$ with value $L^t$. Let $G^\star$ be the maximum of $\vec e^\top\vec\zeta-\vec w^\top\vec\kappa$ over the adjustments in~\eqref{const:constrained-dual-adjustments}. Every feasible solution of the original dual problem can be written as $(\vec\varphi^t+\vec\zeta,\vec\lambda^t+\vec\kappa)$ for such an adjustment. Its objective value is $L^t+G$, so LP strong duality gives
\begin{equation}\label{eq:maximum-dual-improvement}
G^\star=Q(\vec e,\vec w)-L^t.
\end{equation}
Holding the dual variables for inequality constraints fixed restricts the maximum improvement to
\begin{subequations}\label{opt:equality-multiplier-improvement}
\begin{align}
G^\star_{\rm eq}\coloneqq\max_{\vec\zeta}\quad &\vec e^\top\vec\zeta\\
\st\quad &\vec E^\top\vec\zeta\leq\vec{\Sigma}^t\\
&\vec\zeta\in\mathbb R^{n_e}.
\end{align}
\end{subequations}
The zero adjustment is feasible, and fixing $\vec\kappa=\vzero$ restricts the available choices. These observations give $0\leq G^\star_{\rm eq}\leq G^\star$. For any feasible adjustment with gain $G$, the remaining cut gap is $Q-L^{\rm new}=G^\star-G$.

If all equality constraints form a single block satisfying the conditions of Proposition~\ref{prop:equality-group-adjustment}, the update attains $G^\star_{\rm eq}$. When variable groups from different blocks overlap, adjustments to their dual variables affect the same dual constraints in~\eqref{const:constrained-dual-adjustments}. Therefore, sequential block updates need not attain $G^\star_{\rm eq}$. For balanced OT, $G^\star_{\rm eq}=\mathcal{Q}(\vec a,\vec b)-\mathcal{L}^t(\vec a,\vec b)$, yet Figure~\ref{fig:balanced-cut-strengthening} shows that in Example~\ref{ex:two-depot} the row and column transforms of the limiting Sinkhorn pair stop at a fixed point whose cut value remains about $0.01$ below $Q(\widehat x)$.

\subsection{Proof of Proposition~\ref{prop:partition-block-gain}}\label{app:proof-partition-block-gain}

\begin{repeatproposition}[Proposition~\ref*{prop:partition-block-gain} {\bf(Gain from a partitioning equality block)}.]
Let the groups of an equality block $c_l\sum_{\alpha\in\mathcal{S}_l}\Pi_\alpha=e_l$, $l=1,\ldots,n_g$, partition $\mathcal{A}$, and let $(\vec\varphi,\vec\lambda)$ be feasible for the dual problem of the restricted subproblem, with reduced costs $\vec{\Sigma}$ and $\Xi=\Xi_\varepsilon(\vec\varphi,\vec\lambda)$. Set $\gamma_l=e_l/(mc_l)$ and $\varrho_l=\Xi^{-1}\sum_{\alpha\in\mathcal{S}_l}\exp(-\Sigma_\alpha/\varepsilon)$. The block update $\zeta_l=c_l^{-1}\min_{\alpha\in\mathcal{S}_l}\Sigma_\alpha$ raises the cut value at $\widehat\xx$ by
\[
G\geq\varepsilon m\bigl[H(\vec\gamma)+\KL(\vec\gamma\mathbin\|\vec\varrho)-\log\Xi\bigr].
\]
For the normalized dual variables in~\eqref{eq:dykstra-cut-state}, $\Xi=1$ and $\varrho_l=\sum_{\alpha\in\mathcal{S}_l}P^t_\alpha$. Moreover, the entropy $H^\star$ in Proposition~\ref{cor:constrained-regularization-bias} satisfies $H^\star\geq H(\vec\gamma)$.
\end{repeatproposition}

\begin{proof}{Proof.}
Group $l$ must carry $e_l/c_l$ units of flow, or a fraction $\gamma_l=e_l/(mc_l)$ of the total mass. To obtain the current share $\varrho_l$, sum the normalized weights $\exp(-\Sigma_\alpha/\varepsilon)/\Xi$ over $\alpha\in\mathcal S_l$. For the normalized iterate in~\eqref{eq:dykstra-cut-state}, these weights are simply $P^t_\alpha$ and $\Xi=1$. Since the groups partition $\mathcal A$, both the prescribed shares and the current shares sum to one: $\sum_l\gamma_l=\sum_l\varrho_l=1$.

No individual weight exceeds its group's total. Thus, $\exp(-\Sigma_\alpha/\varepsilon)/\Xi\leq\varrho_l$ for every $\alpha\in\mathcal S_l$. Taking logarithms gives a lower bound on the smallest reduced cost in the group:
\[
c_l\zeta_l=\min_{\alpha\in\mathcal S_l}\Sigma_\alpha\geq-\varepsilon\log(\Xi\varrho_l).
\]
Group $l$ contributes $e_l\zeta_l$ to the increase in cut value. Using $e_l=mc_l\gamma_l$ and summing over the groups gives
\[
G=\sum_l e_l\zeta_l
\geq-\varepsilon m\sum_l\gamma_l\log(\Xi\varrho_l)
=\varepsilon m\left[-\sum_l\gamma_l\log\varrho_l-\log\Xi\right].
\]
In $\KL(\vec\gamma\mathbin\|\vec\varrho)$ the linear terms cancel because $\sum_l(-\gamma_l+\varrho_l)=0$. Hence, $-\sum_l\gamma_l\log\varrho_l=H(\vec\gamma)+\KL(\vec\gamma\mathbin\|\vec\varrho)$, which gives the stated bound.

Finally, summing any feasible normalized subproblem solution $\vec P$ within each group gives $\vec\gamma$. This aggregation cannot increase entropy, so $H(\vec P)\geq H(\vec\gamma)$ and, in particular, $H^\star\geq H(\vec\gamma)$.
\Halmos\end{proof}

\subsection{Cut Strengthening for Facility Location}\label{app:proof-facility-cut-strengthening}

\begin{proposition}[Cut strengthening for facility location]\label{prop:facility-cut-strengthening}
Consider facility--customer pairs $(i,j)$, customer demands $d_j\geq0$, facility capacities $s_i\geq0$, and facility-opening variables $x_i\in\{0,1\}$. The primal constraints are $\sum_i\Pi_{ij}=d_j$, $\sum_j\Pi_{ij}\leq s_i x_i$, and $\Pi_{ij}\leq d_jx_i$, with $\Pi_{ij}\geq0$. Let $\varphi_j\in\mathbb R$ denote the dual variable associated with the demand equality for customer $j$, and let $\lambda_i^{\rm cap},\lambda_{ij}^{\rm link}\geq0$ denote the capacity and linking dual variables, respectively. The dual constraints are $\varphi_j-\lambda_i^{\rm cap}-\lambda_{ij}^{\rm link}\leq C_{ij}$. Fix a feasible dual solution $(\vec\varphi^t,\vec\lambda^{\rm cap,t},\vec\lambda^{\rm link,t})$ and define $\Sigma^t_{ij}\coloneqq C_{ij}-\varphi_j^t+\lambda_i^{\rm cap,t}+\lambda_{ij}^{\rm link,t}$. For each $j\in\mathcal{J}$, set
\[
\zeta_j=\min_{i\in\mathcal{I}}\Sigma^t_{ij},\qquad
\varphi_j\leftarrow\varphi_j^t+\zeta_j.
\]
Next update the capacity dual variables using the initial linking dual variables, then update the linking dual variables using the new capacity dual variables:
\begin{align*}
\lambda_i^{\rm cap}&\leftarrow\left[\max_{j\in\mathcal{J}}\{\varphi_j-C_{ij}-\lambda_{ij}^{\rm link,t}\}\right]_+\\
\lambda_{ij}^{\rm link}&\leftarrow[\varphi_j-C_{ij}-\lambda_i^{\rm cap}]_+.
\end{align*}
With the capacity and linking dual variables fixed at their initial values, the demand update maximizes the cut intercept $\sum_j d_j\varphi_j$. The subsequent capacity and linking updates preserve dual feasibility and can only reduce the amount subtracted for each open facility. Thus, the resulting cut
\[
\eta\geq\sum_j d_j\varphi_j-\sum_i\Bigl(s_i\lambda_i^{\rm cap}+\sum_j d_j\lambda_{ij}^{\rm link}\Bigr)x_i
\]
is at least as strong as the initial cut at every feasible opening decision $\xx$.
\end{proposition}

\begin{proof}{Proof.}
Each shipment variable $\Pi_{ij}$ belongs to just one demand equality, that of customer $j$. Proposition~\ref{prop:equality-group-adjustment} therefore gives the maximum gain $G^\star_{\rm eq}$ with the capacity and linking dual variables fixed. Since the other terms in the cut are unchanged, this is precisely the maximum increase in the intercept.

With the new $\varphi_j$ and the initial $\lambda_{ij}^{\rm link,t}$, the dual constraint for $(i,j)$ requires $\lambda_i^{\rm cap}\geq\varphi_j-C_{ij}-\lambda_{ij}^{\rm link,t}$. The capacity update chooses the smallest nonnegative value satisfying this bound for every $j$. Similarly, with the new $\lambda_i^{\rm cap}$ fixed, the linking update takes the smallest nonnegative value allowed by each dual constraint. The old values are feasible at each step, so neither update increases a dual variable. Their coefficients in the cut are $-s_ix_i$ and $-d_jx_i$, respectively, both nonpositive for every feasible $\xx$.
\Halmos\end{proof}

\subsection{Cut Strengthening for Hub Transport}\label{app:proof-hub-cut-strengthening}

\begin{proposition}[Cut strengthening for hub transport]\label{prop:hub-cut-strengthening}
Fix an opening decision $\widehat\xx$ in the HUB model~\eqref{opt:hub-transport}, and let $\mathcal H_+\subseteq\mathcal H$ be the set of open hubs. The origin supplies $\vec a$ and destination demands $\vec b$ are nonnegative and have equal total mass. In the subproblem restricted to these hubs, the origin and destination dual variables $\varphi_p,\psi_j$ and the capacity dual variables $\lambda_h^{\rm hub}\geq0$ must satisfy $\varphi_p+\psi_j-\lambda_h^{\rm hub}\leq C_{phj}$ on every active route $(p,h,j)\in\mathcal{O}\times\mathcal{H}_+\times\mathcal{J}$.

\begin{enumerate}[label=(\alph*),leftmargin=*,itemsep=3pt,topsep=2pt]
\item \textup{Successive updates.} Starting from $(\vec\varphi^t,\vec\psi^t)$, OTBD updates the hub, origin, and destination dual variables in that order:
\begin{align*}
\lambda_h^{\rm hub}&\leftarrow\Bigl[\max_{p\in\mathcal{O},\,j\in\mathcal{J}}\{\varphi^t_p+\psi^t_j-C_{phj}\}\Bigr]_+\\
\varphi_p&\leftarrow\min_{h\in\mathcal{H}_+,\,j\in\mathcal{J}}\{C_{phj}+\lambda_h^{\rm hub}-\psi^t_j\}\\
\psi_j&\leftarrow\min_{p\in\mathcal{O},\,h\in\mathcal{H}_+}\{C_{phj}+\lambda_h^{\rm hub}-\varphi_p\}.
\end{align*}
With $(\vec\varphi^t,\vec\psi^t)$ fixed, the first update sets each hub dual variable to its smallest feasible value and maximizes the cut value at $\widehat\xx$ over the hub dual variables alone. The origin and destination updates preserve dual feasibility for the original subproblem on the open hubs, and neither decreases the cut value at the candidate solution $\widehat\xx$.

\item \textup{Maximum additional gain after the hub update.} Keep the hub dual variables from the first update fixed. For each pair $(p,j)$, let
\[
M_{pj}=\min_{h\in\mathcal H_+}\{C_{phj}+\lambda_h^{\rm hub}-\varphi^t_p-\psi^t_j\}
\]
be the smallest remaining slack among the routes from $p$ to $j$. Changes $u_p$ and $v_j$ from the initial origin and destination dual variables preserve all route constraints exactly when $u_p+v_j\leq M_{pj}$ for every $(p,j)$. The maximum additional gain from choosing these changes jointly is the optimal value of the balanced transport problem
\[
G^\star_{\rm eq}=\min_{\vec Z\geq\vzero}\bigl\{\langle\vec M,\vec Z\rangle \mid \vec Z\one=\vec a,\ \vec Z^\top\one=\vec b\bigr\}.
\]
OTBD does not solve this transport problem: the origin and destination updates perform one row and one column $c$-transform, whose combined gain need not attain $G^\star_{\rm eq}$.
\end{enumerate}
\end{proposition}

\begin{proof}{Proof.}
For a fixed hub $h$, each route through $h$ requires $\lambda_h^{\rm hub}\geq\varphi^t_p+\psi^t_j-C_{phj}$. The first update takes the smallest nonnegative value satisfying all these bounds. Since $\lambda_h^{\rm hub}$ enters the cut with coefficient $-s_h\widehat x_h\leq0$, this choice maximizes the cut value with $(\vec\varphi^t,\vec\psi^t)$ fixed. Each route belongs to one origin and one destination. The origin equalities thus form a block with disjoint variable sets, as do the destination equalities. Applying Proposition~\ref{prop:equality-group-adjustment} to each block in turn proves the remaining claims in part~(a).

With the hub dual variables fixed, changing $\varphi_p^t$ by $u_p$ and $\psi_j^t$ by $v_j$ adds the same $u_p+v_j$ to the left-hand side of every route constraint for $(p,j)$. Only the tightest of those bounds matters, giving $u_p+v_j\leq M_{pj}$. The gain is $\sum_p a_pu_p+\sum_j b_jv_j$. Maximizing this gain over the unrestricted $u_p,v_j$ subject to these bounds is the dual problem of the transport problem in part~(b). Balanced marginals and finite costs make that problem feasible and bounded, so LP strong duality gives the stated value. In the same variables, the successive updates take $u_p=\min_j M_{pj}$ and then $v_j=\min_p(M_{pj}-u_p)$, the two balanced $c$-transforms. Even in the single-hub case a fixed point of these transforms need not be dual optimal, as in Example~\ref{ex:two-depot}.
\Halmos\end{proof}

\section{Formulation of Subproblems with Optimal Transport Structure}\label{app:transport-formulations}

Table~\ref{table:transport-formulations} gives transport formulations associated with the applications in Table~\ref{table:transport-applications}. In the matrix formulations, $\vec\Pi\geq\vzero$ contains the shipment variables, $\vec C$ contains their unit costs, and $\vec a$ and $\vec b$ specify source and destination quantities. The row and column sums are $\vec\Pi\one$ and $\vec\Pi^\top\one$. The vector $\vec p\geq\vzero$ contains penalties per unit of unmet demand, and $\vec U\geq\vzero$ contains bounds on individual shipments. The arrays $\vec G_r$ and scalars $g_r$ specify additional linear constraints, indexed by $r=1,\ldots,q$. Marginal and capacity vectors are evaluated at a fixed solution of the master problem and inherit any affine dependence on $\xx$ from the underlying model. In the graph formulations, $\vec N$ is a node--arc incidence matrix and $\mathcal{K}$ indexes commodities. For each $k\in\mathcal{K}$, $\vec J^k\geq\vzero$ and $\vec\ell^k$ are the arc flow and unit-cost vectors, and $\vec b^k$ contains net supplies at the nodes, with $\one^\top\vec b^k=0$. The vector $\vec u\geq\vzero$ contains arc capacities shared by all commodities. A subscript $\mathcal{T}$ denotes the corresponding quantities on a time-expanded graph, including holdover arcs.

\begin{table}[htbp]
\centering
\caption{Mathematical statements of the transport formulations.\label{table:transport-formulations}}
\begingroup
\footnotesize
\setlength{\tabcolsep}{5pt}
\renewcommand{\arraystretch}{1.1}
\begin{tabular}{@{}>{\raggedright\arraybackslash}p{.30\textwidth}>{$}l<{$}@{}}
\toprule[1pt]\midrule
\textbf{Problem} & \text{\textbf{Formulation}}\\
\midrule
Balanced OT\newline\citep{hitchcock1941distribution,kantorovich1942translocation} &
\begin{aligned}[t]
\min_{\vec\Pi\geq\vzero}\quad &\langle\vec C,\vec\Pi\rangle\\
\st\quad &\vec\Pi\one=\vec a,\quad\vec\Pi^\top\one=\vec b
\end{aligned}\\[8pt]
Semi-relaxed OT\newline\citep{rabin2014adaptive} &
\begin{aligned}[t]
\min_{\vec\Pi\geq\vzero}\quad &\langle\vec C,\vec\Pi\rangle\\
\st\quad &\vec\Pi^\top\one=\vec b,\quad\vec\Pi\one\leq\vec a
\end{aligned}\\[8pt]
Partial OT of prescribed mass\newline\citep{caffarelli2010free,figalli2010optimal,chapel2020partial} &
\begin{aligned}[t]
\min_{\vec\Pi\geq\vzero}\quad &\langle\vec C,\vec\Pi\rangle\\
\st\quad &\vec\Pi\one\leq\vec a,\quad\vec\Pi^\top\one\leq\vec b,\quad\one^\top\vec\Pi\one=m
\end{aligned}\\[8pt]
Unbalanced OT with linear penalties\newline\citep{piccoli2014generalized,chizat2018scaling} &
\begin{aligned}[t]
\min_{\vec\Pi\geq\vzero}\quad &\langle\vec C,\vec\Pi\rangle+\vec p^\top(\vec b-\vec\Pi^\top\one)\\
\st\quad &\vec\Pi^\top\one\leq\vec b,\quad\vec\Pi\one\leq\vec a
\end{aligned}\\[8pt]
Capacity-constrained OT\newline\citep{korman2015optimal} &
\begin{aligned}[t]
\min_{\vec\Pi\geq\vzero}\quad &\langle\vec C,\vec\Pi\rangle\\
\st\quad &\vec\Pi^\top\one=\vec b,\quad\vec\Pi\one\leq\vec a\\
&\vec\Pi\leq\vec U
\end{aligned}\\[8pt]
Linearly constrained OT\newline\citep{zaev2015monge,tang2024constrained} &
\begin{aligned}[t]
\min_{\vec\Pi\geq\vzero}\quad &\langle\vec C,\vec\Pi\rangle\\
\st\quad &\vec\Pi^\top\one=\vec b\\
&\langle\vec G_r,\vec\Pi\rangle\leq g_r&&\forall r\in\{1,\ldots,q\}
\end{aligned}\\[8pt]
Multi-marginal OT\newline\citep{gangbo1998optimal,pass2015multi} &
\begin{aligned}[t]
\min_{\vec\Pi\geq\vzero}\quad &\langle\vec C,\vec\Pi\rangle\\
\st\quad &\textstyle\sum_{h,j}\Pi_{phj}=a_p&&\forall p\in\mathcal{O}\\
&\textstyle\sum_{p,h}\Pi_{phj}=b_j&&\forall j\in\mathcal{J}\\
&\textstyle\sum_{p,j}\Pi_{phj}\leq s_h&&\forall h\in\mathcal{H}
\end{aligned}\\[8pt]
Multicommodity flow with shared capacities\newline\citep{rahmaniani2018accelerating} &
\begin{aligned}[t]
\min_{(\vec J^k)_{k\in\mathcal{K}}}\quad &\textstyle\sum_{k\in\mathcal{K}}\langle\vec\ell^k,\vec J^k\rangle\\
\st\quad &\vec N\vec J^k=\vec b^k&&\forall k\in\mathcal{K}\\
&\textstyle\sum_{k\in\mathcal{K}}\vec J^k\leq\vec u\\
&\vec J^k\geq\vzero&&\forall k\in\mathcal{K}
\end{aligned}\\[8pt]
Flow on a time-expanded graph\newline\citep{ford1958constructing,skutella2009introduction} &
\begin{aligned}[t]
\min_{\vec J}\quad &\langle\vec\ell_{\mathcal{T}},\vec J\rangle\\
\st\quad &\vec N_{\mathcal{T}}\vec J=\vec b_{\mathcal{T}}\\
&\vzero\leq\vec J\leq\vec u_{\mathcal{T}}
\end{aligned}\\
\midrule\bottomrule[1pt]
\end{tabular}
\endgroup
\FloatNote[\vspace{6pt}]{Balanced OT requires $\one^\top\vec a=\one^\top\vec b$. In the three-index formulation, $\mathcal{O}$, $\mathcal{H}$, and $\mathcal{J}$ index origins, intermediate nodes, and destinations, and $s_h$ is node $h$'s capacity. The last formulation imposes flow balance and arc capacities on a time-expanded graph.}
\end{table}

\paragraph{Mass and feasibility.}
For formulations with destination marginal equalities, summing those equalities gives $m(\xx)=\one^\top\vec b(\xx)$ and a vector $\vec q^{\,m}$ satisfying Assumption~\ref{assump:equality-determined-mass} whenever this mass is positive throughout $X$. In partial OT, the total-mass equality is imposed explicitly~\citep[Section~5.1]{benamou2015iterative}. For the facility example with a prescribed service quantity in Table~\ref{table:transport-applications}, set $a_i(\xx)=s_ix_i$, where $s_i\geq0$ is facility $i$'s capacity and $x_i\in\{0,1\}$ is its opening decision. Let $b_j\geq0$ be customer $j$'s demand and $m>0$ the prescribed total served demand. The subproblem of this example is the partial OT formulation in Table~\ref{table:transport-formulations}. When no route is excluded, $\sum_i s_ix_i\geq m$ and $\sum_jb_j\geq m$ ensure feasibility. Restricted routes or additional capacity constraints require further feasibility conditions.

\paragraph{Dummy variables and linear penalties.}
A semi-relaxed problem with $\one^\top\vec a\geq\one^\top\vec b$ becomes balanced after adding a zero-cost dummy sink of mass $\one^\top\vec a-\one^\top\vec b$. The unbalanced row uses linear penalties for unmet demand and makes unused source mass free, and its displayed formulation allows the total shipped mass to vary. It becomes balanced after adding a dummy source of mass $\one^\top\vec b$ with cost row $\vec p^\top$ and a dummy sink of mass $\one^\top\vec a$ with zero cost column. The augmented problem is feasible for every $\vec a,\vec b\geq\vzero$. The two augmented formulations have total masses $\one^\top\vec a$ and $\one^\top\vec a+\one^\top\vec b$, respectively, determined by their marginal equalities. They satisfy Assumption~\ref{assump:equality-determined-mass} when the corresponding mass is positive throughout $X$. Both extensions preserve the optimal value of the original LP subproblem. The dummy variables participate in entropy regularization, so the entropy term depends on the chosen representation. Nonlinear marginal penalties, including KL penalties~\citep{chizat2018scaling}, are not covered by these extensions.

\paragraph{Projection requirements.}
Flow conservation alone does not fix total arc flow: when both a direct route and a two-arc route are available, unit demand can give total arc flows of one and two. Thus, the displayed arc-flow representations need not satisfy Assumption~\ref{assump:equality-determined-mass}. Incidence rows with both positive and negative coefficients, and resource constraints with coefficients that vary within a row, also fall outside the block structure of Section~\ref{sec:constrained-formulation}. For these formulations, the mass condition must be verified and suitable projection procedures must be provided for the chosen representation. The fleet row of Table~\ref{table:transport-applications} refers specifically to the network approximation proposed by~\citet{beaujon1991model}. 

\paragraph{Decision-dependent support and scenarios.}
In fixed-charge transportation, the subproblem is balanced OT with shipment bounds $\vec\Pi\leq\vec U$, where $\vec U$ is zero on the routes that $\xx$ does not open. As with other restricted routes, these zero bounds require further feasibility conditions. In a stochastic extension of a model in Table~\ref{table:transport-applications}, each scenario has one subproblem of the corresponding formulation.

\section{Benchmark Formulations and Instance Data}\label{app:benchmark-formulations}

This appendix gives the benchmark MILP formulations and instance generators. The vector $\xx$ contains the binary facility-opening or hub-opening variables and $\vec\Pi$ the shipment variables. Fixing $\xx$ gives the OT subproblem. Every method uses the same data for a given dimension, parameter setting, and random seed.

\subsection{Capacitated \texorpdfstring{$p$}{p}-Median}\label{app:p-median-benchmark}

For CPMP, each of the $J$ customers has unit demand, exactly $p$ of $I$ facilities open, and every facility has capacity $s=J/p$. Costs are $C_{ij}$, and there are no fixed opening costs. The model is
\begin{subequations}\label{opt:capacitated-p-median}
\begin{align}
\min_{\xx,\vec\Pi}\quad
&\sum_{i\in\mathcal{I}}\sum_{j\in\mathcal{J}}C_{ij}\Pi_{ij}\\
\st\quad
&\sum_{j\in\mathcal{J}}\Pi_{ij}=s x_i
&&\forall i\in\mathcal{I}\\
&\sum_{i\in\mathcal{I}}\Pi_{ij}=1
&&\forall j\in\mathcal{J}\\
&\sum_{i\in\mathcal{I}}x_i=p\\
&x_i\in\{0,1\},\quad\Pi_{ij}\geq0
&&\forall i\in\mathcal{I},\ j\in\mathcal{J}.
\end{align}
\end{subequations}

We generate CPMP instances with $I\in\{1000,2000,3000,4000,8000\}$, $J=I/5$, and $p=I/100$. Facilities and customers are placed in ten clusters equally spaced on the unit circle, with independent Gaussian coordinate perturbations of standard deviation $0.002$. Customer counts follow fixed nonuniform proportions. Clusters 1, 4, and 7 jointly receive approximately $0.3p$ candidate facilities, and the remaining facilities follow fixed proportions across the other clusters. Integer counts are assigned by largest remainders. This spatial imbalance requires intercluster shipments. Every open facility has capacity $J/p=20$, and $C_{ij}$ is the Euclidean distance between facility $i$ and customer $j$. Facility and customer indices are shuffled independently in each instance.

\subsection{Capacitated Three-Index Hub Transport}\label{app:hub-transport-benchmark}

Let $\mathcal{O}$, $\mathcal{H}$, and $\mathcal{J}$ index origins, hubs, and destinations, with $\sum_pa_p=\sum_jb_j=D$. Here, $\mathcal{A}=\mathcal{O}\times\mathcal{H}\times\mathcal{J}$ and $\alpha=(p,h,j)$, so $\vec\Pi$ and $\vec C$ are three-index arrays. Hub $h$ has opening cost $f_h$ and capacity $s_h$, and $\Pi_{phj}$ routes mass at unit cost $C_{phj}$. The HUB model is
\begingroup
\interdisplaylinepenalty=10000
\begin{subequations}\label{opt:hub-transport}
\begin{align}
\min_{\xx,\vec\Pi}\quad
&\sum_{h\in\mathcal{H}}f_hx_h+\sum_{p\in\mathcal{O}}\sum_{h\in\mathcal{H}}\sum_{j\in\mathcal{J}}C_{phj}\Pi_{phj}\\
\st\quad
&\sum_{h\in\mathcal{H}}\sum_{j\in\mathcal{J}}\Pi_{phj}=a_p
&&\forall p\in\mathcal{O}\\
&\sum_{p\in\mathcal{O}}\sum_{h\in\mathcal{H}}\Pi_{phj}=b_j
&&\forall j\in\mathcal{J}\\
&\sum_{p\in\mathcal{O}}\sum_{j\in\mathcal{J}}\Pi_{phj}\leq s_hx_h
&&\forall h\in\mathcal{H}\\
&\sum_{h\in\mathcal{H}}s_hx_h\geq D\\
&x_h\in\{0,1\},\quad\Pi_{phj}\geq0
&&\forall p\in\mathcal{O},\ h\in\mathcal{H},\ j\in\mathcal{J}.
\end{align}
\end{subequations}
\endgroup

The HUB subproblem uses the construction of Section~\ref{sec:inequality-constrained-transport}. Its origin equalities, destination equalities, and hub-capacity inequalities form three blocks. The vector $\vec q^{\,m}$ sums the origin equalities, so $m(\xx)=D$.

For each HUB configuration $(O,H,J)$, we sample origin, hub, and destination locations independently and uniformly from the unit square and set total demand to $D=20\times O$. Independent $\operatorname{Gamma}(5,1)$ weights are normalized to obtain origin supplies and destination demands, each totaling $D$. Hub capacities use weights $\exp(0.25Z_h)$, with $Z_h\sim N(0,1)$, normalized to total capacity $2D$. Opening costs are $f_h=6.25(D/H)(1+\sqrt{Hs_h/(2D)})\xi_h$, where $\xi_h\sim\operatorname{Unif}[0.9,1.1]$. Routing costs are $C_{phj}=1+4.5(d_{phj}+R_{phj})$, where $d_{phj}$ is the sum of the origin--hub and hub--destination Euclidean distances divided by $2\sqrt{2}$, and $R_{phj}\sim\operatorname{Unif}[0,1]$ independently. Thus, costs lie in $[1,10]$, with a route-specific component that prevents additive separability across legs.

\subsection{Capacitated Facility Location}\label{app:facility-location-benchmark}

Let $\mathcal{I}$ and $\mathcal{J}$ index candidate facilities and customers. Facility $i$ has opening cost $f_i$, capacity $s_i$, and opening decision $x_i$. Customer $j$ has demand $d_j>0$. The variable $\Pi_{ij}$ is the amount shipped from facility $i$ to customer $j$, at unit cost $C_{ij}$. CFLP-2C is
\begin{subequations}\label{opt:cflp-2c}
\begin{align}
\min_{\xx,\vec\Pi}\quad
&\sum_{i\in\mathcal{I}}f_ix_i+\sum_{i\in\mathcal{I}}\sum_{j\in\mathcal{J}}C_{ij}\Pi_{ij}\label{eq:cflp-objective}\\
\st\quad
&\sum_{i\in\mathcal{I}}\Pi_{ij}=d_j
&&\forall j\in\mathcal{J}\label{const:cflp-demand}\\
&\sum_{j\in\mathcal{J}}\Pi_{ij}\leq s_ix_i
&&\forall i\in\mathcal{I}\label{const:cflp-capacity}\\
&\sum_{i\in\mathcal{I}}s_ix_i\geq\sum_{j\in\mathcal{J}}d_j\label{const:cflp-total-capacity}\\
&x_i\in\{0,1\},\quad\Pi_{ij}\geq0
&&\forall i\in\mathcal{I},\ j\in\mathcal{J}.\label{const:cflp-variable-domains}
\end{align}
\end{subequations}

To apply the balanced method of Section~\ref{sec:balanced-transport} to CFLP-2C, let $D=\sum_jd_j$ and add a dummy customer $0$ with demand $b_0(\xx)=\sum_i s_ix_i-D$ and costs $C_{i0}=0$. The capacity inequalities become row marginal equalities with $a_i(\xx)=s_ix_i$, and the column marginals are $b_j(\xx)=d_j$ for $j\in\mathcal{J}$, together with $b_0(\xx)$. Every feasible subproblem solution extends to this balanced formulation by setting $\Pi_{i0}=s_ix_i-\sum_{j\in\mathcal{J}}\Pi_{ij}$. Conversely, deleting the dummy column recovers a feasible solution of the original subproblem. Since dummy shipments have zero transport cost, the optimal subproblem value is unchanged.

The CFLP-3C formulation adds the following linking constraints to model~\eqref{opt:cflp-2c}:
\begin{align}\label{const:cflp-linking}
\Pi_{ij}\leq d_jx_i
\quad \forall i\in\mathcal{I},\ j\in\mathcal{J}.
\end{align}
CFLP-3C uses the construction of Section~\ref{sec:inequality-constrained-transport}. Its demand equalities~\eqref{const:cflp-demand}, capacity inequalities~\eqref{const:cflp-capacity}, and linking bounds~\eqref{const:cflp-linking} form three blocks, the last with single-variable groups. The vector $\vec q^{\,m}$ sums the demand equalities, so $m(\xx)=D$.

We also consider a different cut family for CFLP, called Knapsack cuts. Following~\citet{fischetti2016benders}, we fix the customer demand dual variables $\widehat\varphi_j$ obtained from exact LP evaluation or from Sinkhorn or Bregman--Dykstra iterates and recompute the facility coefficients using continuous knapsack problems. For the balanced formulation of CFLP-2C, with column dual variables $\psi_j$ for the customers and $\psi_0$ for the dummy customer, these are $\widehat\varphi_j=\psi_j-\psi_0$. For each facility $i$, we compute $\kappa_i(\widehat{\vec\varphi})=\max\{\sum_j d_j(\widehat\varphi_j-C_{ij})y_j\mid\sum_jd_jy_j\leq s_i,\;0\leq y_j\leq1\}$. These problems are solved greedily by sorting customers with positive $\widehat\varphi_j-C_{ij}$ in decreasing order of this difference and filling the available capacity. The resulting cut is $\eta\geq\sum_jd_j\widehat\varphi_j-\sum_i\kappa_i(\widehat{\vec\varphi})x_i$. Let $\lambda_i^{\rm cap}\geq0$ and $\lambda_{ij}^{\rm link}\geq0$ be dual variables of the capacity inequalities~\eqref{const:cflp-capacity} and the linking bounds~\eqref{const:cflp-linking}. A dual feasible solution of the CFLP-3C subproblem with demand dual variables $\widehat{\vec\varphi}$ satisfies $\widehat\varphi_j-\lambda_i^{\rm cap}-\lambda_{ij}^{\rm link}\leq C_{ij}$ for all $i$ and $j$, and its cut gives $x_i$ the coefficient $s_i\lambda_i^{\rm cap}+\sum_jd_j\lambda_{ij}^{\rm link}$. By LP duality for the continuous knapsack problem, $\kappa_i(\widehat{\vec\varphi})$ is the smallest such coefficient. For given demand dual variables, the Knapsack cut is therefore the strongest CFLP-3C cut, whichever formulation produced these dual variables. We use this continuous knapsack construction for both CFLP-2C and CFLP-3C, and the resulting cuts are valid for the original problem with binary facility-opening decisions.

We use the instance generator of \citet{cornuejols1991comparison}, as in \citet{gortz2012simple}, with the nine facility--customer sizes in Table~\ref{table:cflp-lower-bound-gaps}, capacity ratio $r=5$, and ten instances per size. Facility and customer locations are sampled independently and uniformly from the unit square, and $C_{ij}$ is ten times their Euclidean distance. Demands $d_j$ and preliminary capacities $\widetilde s_i$ are sampled uniformly from the integer sets $\{5,\ldots,35\}$ and $\{10,\ldots,160\}$, respectively. Opening costs are $f_i=\operatorname{round}(\alpha_i\sqrt{\widetilde s_i}+\beta_i)$, where $\alpha_i$ and $\beta_i$ are independent uniform integer samples from $\{100,\ldots,110\}$ and $\{0,\ldots,90\}$. Capacities are rescaled and rounded so that $\sum_i s_i\approx r\sum_jd_j$. Both formulations use the same generated data.

\section{Details of the Computational Experiments}\label{app:computational-experiments}

\subsection{Experimental Settings}\label{app:implementation-settings}
All implementations use Julia~\citep{Julia}, JuMP~\citep{JuMP}, and Gurobi~13.0.3~\citep{gurobi} with five solver threads. Experiments run on Intel Xeon Silver~4114 processors at 2.20\,GHz, with one NVIDIA Tesla V100-SXM2 GPU with 16\,GB of device memory for GPU computations. Decomposition runs receive 20\,GB of host memory. In addition to the common settings in Section~\ref{sec:computational-study}, we set the feasibility tolerance for the master problem to $10^{-8}$ to improve numerical stability.

All decomposition methods use a callback-based branch-and-cut implementation. For a fixed instance, formulation, and cut family, the methods use the same master problem formulation and settings for solving it. Gurobi invokes a lazy-constraint callback to evaluate the subproblem at each candidate solution $(\widehat\xx,\widehat\eta)$ with integer $\widehat\xx$. In \texttt{CBD} and \texttt{PDHG}, the callback solves the original LP subproblem to optimality. In the OTBD variants, it performs the OT computation of Algorithm~\ref{alg:otbd}. If the cut generated from the Sinkhorn or Bregman--Dykstra iterates is not violated, the callback solves the original LP subproblem to optimality. For CPMP, the $c$-transforms follow the recovery of dual variables for closed facilities and run over all facilities, starting with the facility transform. For HUB, the adjustments of Proposition~\ref{prop:hub-cut-strengthening} lower the dual variables of the open-hub capacity constraints first and then raise the origin and destination dual variables, and the dual variables of closed hubs are recovered afterward. For CFLP-2C, the $c$-transforms run over the open facilities, starting with the facility transform. For CFLP-3C, the adjustments of Proposition~\ref{prop:facility-cut-strengthening} are applied on the open facilities. With Classical cuts, the dual variables of closed facilities are then recovered by Proposition~\ref{prop:zero-marginal-dual-recovery} for CFLP-2C and by~\eqref{eq:omitted-dual-multiplier-recovery} for CFLP-3C. The raw variants omit the $c$-transforms or corresponding adjustments to the dual variables, but CFLP Knapsack variants still apply continuous knapsack pricing.

All exact LP subproblem optimizations, including OTBD fallbacks, fix $\xx$ at $\widehat\xx$ in the original subproblem formulation. Gurobi's presolve removes the variables associated with closed facilities or hubs. However, under the default setting for simplex and barrier, Gurobi uses available warm-start information on the original model without applying these presolve reductions. We set \texttt{LPWarmStart=2} so that Gurobi maps information from the previous LP solution to the presolved model. Therefore, repeated LP optimizations can use both warm starts and presolve reductions. For PDHG, this setting is equivalent to Gurobi's default. In preliminary tests, it gave shorter LP solution times than the default for the CPU methods on large-scale instances, so we use it consistently for all exact LP subproblem optimizations.

We include \texttt{PDHG} to compare OTBD with a general-purpose LP algorithm that also runs on the GPU. We select GPU PDHG by setting \texttt{Method=6} and \texttt{PDHGGPU=1}. In preliminary tests, PDHG failed to converge within the time budget when we used Gurobi's default PDHG tolerances of $10^{-6}$ and no iteration limit. Therefore, we relax the PDHG absolute feasibility, relative feasibility, and convergence tolerances to $10^{-4}$ and limit PDHG to 50000 iterations. We set \texttt{Crossover=1} so that crossover starts from the final PDHG iterate even when the iteration limit is reached. Crossover and simplex cleanup then solve the original LP subproblem to optimality, so the relaxed tolerances and iteration limit apply only to the PDHG stage.

For both CPU and GPU OTBD implementations, we set the regularization parameter to $\varepsilon=\rho q_{0.75}(\vec C)$, where $\rho$ is the regularization coefficient and $q_{0.75}(\vec C)$ is the 75th percentile of the positive entries of $\vec C$. We use $\rho=10^{-3}$ for CPMP and CFLP-2C, $\rho=2\times10^{-3}$ for HUB, and $\rho=10^{-2}$ for CFLP-3C. We set $\tau_{\mathrm{OT}}=10^{-6}$ for CPMP, $10^{-2}$ for HUB, $10^{-4}$ for CFLP-2C, and $10^{-3}$ for CFLP-3C. The constraint residual is the largest violation of a subproblem constraint by the current iterate, measured after scaling the right-hand sides to unit total mass for CPMP and CFLP and relative to each right-hand side for HUB. As an additional stopping condition in the implementation, we limit the OT iterations per subproblem evaluation to 10000 for CPMP and HUB, 5000 for CFLP-2C, and 2000 for CFLP-3C. For numerical stability at these small values of $\varepsilon$, all OTBD runs use double precision and stabilized iterations~\citep{chizat2018scaling,peyre2019computational,schmitzer2019stabilized}.

Subproblem evaluation time covers all steps used to determine whether a violated cut exists, including any exact fallback for OTBD and crossover and simplex cleanup for \texttt{PDHG}. The violin plots assign equal total weight to each instance within a configuration and method. FB calls and FB time are calculated separately for each instance and then averaged over the instances of a configuration.

\subsection{Additional Results for the \texorpdfstring{$p$}{p}-Median Problem}\label{app:cpmp-additional-results}

\paragraph{Computation time.}\label{app:cpmp-time-shares}
Table~\ref{table:cpmp-time-shares} reports the run-time shares in Figure~\ref{fig:cpmp-time-shares} together with the numbers of subproblem evaluations. Transport evaluation includes the Sinkhorn iterations, dual variable recovery, cut strengthening, and cut generation. Exact LP evaluation includes the LP optimization and cut generation in \texttt{CBD} and in OTBD fallbacks. The remaining column, master problem and other work, is the total elapsed time minus these two components. It includes solving the master problem and all other work outside the recorded evaluations. Each component is divided by the total elapsed time of its run before averaging over the ten instances at each size, so the three shares sum to 100\% before rounding. Evaluation counts are averaged over the same instances, and an OTBD evaluation that invokes exact fallback is counted once.

\begin{table}[htbp]
\centering
\caption{Shares of total run time and numbers of subproblem evaluations on CPMP (\texttt{CBD}\,/\,\texttt{OT-CPU}\,/\,\texttt{OT-GPU}, means over ten instances).}
\label{table:cpmp-time-shares}
\begingroup\small
\setlength{\tabcolsep}{4pt}
\renewcommand{\arraystretch}{1.05}
\begin{tabular*}{\textwidth}{@{\extracolsep{\fill}}lcccc@{}}
\toprule[1pt]\midrule
 & \multicolumn{3}{c}{\textbf{Share of total run time [\%]}} & \\
\cmidrule(lr){2-4}
$I$ & \shortstack{Master problem\\and other work} & \shortstack{Transport\\evaluation} & \shortstack{Exact LP\\evaluation} & \shortstack{Subproblem\\evaluations} \\
\midrule
$1000$ & $70.0\,/\,95.6\,/\,92.6$ & $\text{--}\,/\,4.0\,/\,7.0$ & $30.0\,/\,0.4\,/\,0.4$ & $5712\,/\,3283\,/\,3020$ \\
$2000$ & $39.9\,/\,68.7\,/\,81.7$ & $\text{--}\,/\,27.5\,/\,14.3$ & $60.1\,/\,3.8\,/\,4.0$ & $2345\,/\,1591\,/\,1785$ \\
$3000$ & $18.1\,/\,58.2\,/\,79.0$ & $\text{--}\,/\,27.9\,/\,6.3$ & $81.9\,/\,13.9\,/\,14.7$ & $1293\,/\,1344\,/\,1462$ \\
$4000$ & $10.6\,/\,66.9\,/\,73.3$ & $\text{--}\,/\,11.0\,/\,3.0$ & $89.4\,/\,22.1\,/\,23.6$ & $706\,/\,1030\,/\,1099$ \\
$8000$ & $2.1\,/\,17.8\,/\,35.9$ & $\text{--}\,/\,41.6\,/\,5.8$ & $97.9\,/\,40.6\,/\,58.3$ & $164\,/\,324\,/\,432$ \\
\midrule\bottomrule[1pt]
\end{tabular*}
\endgroup
\end{table}

\paragraph{Regularization sensitivity.}\label{app:cpmp-regularization}
We examine how the regularization parameter affects the subproblem evaluation times and optimality gaps of \texttt{OT-GPU}. We vary the regularization coefficient $\rho\in\{5\times10^{-4},10^{-3},10^{-2}\}$, with $\varepsilon=\rho q_{0.75}(\vec C)$ as in Appendix~\ref{app:implementation-settings}. Every value of $\rho$ uses the same ten instances at each of $I\in\{1000,3000,8000\}$, with $J=I/5$ and $p=I/100$. All other settings, including cut strengthening and the iteration limit, remain unchanged. We include \texttt{CBD} as a reference.

Figure~\ref{fig:cpmp-epsilon-evaluation-times} shows that $\rho=10^{-3}$ gives the lowest median evaluation time at all three sizes. Increasing $\rho$ to $10^{-2}$ raises FB calls to 68--91\%, and the median evaluation times become close to those of \texttt{CBD}. Reducing $\rho$ to $5\times10^{-4}$ does not consistently reduce fallback. At $I=8000$, FB calls increase from 25\% to 44\%, and the mean evaluation time increases from 5.77 to 10.17 seconds.

Figure~\ref{fig:cpmp-epsilon-final-gaps} shows that the effect on optimality gaps is less uniform. The coefficient $\rho=10^{-2}$ gives higher median gaps than either smaller coefficient at all three sizes. Reducing $\rho$ from $10^{-3}$ to $5\times10^{-4}$ slightly lowers the median gaps at $I=1000$ and $I=3000$, but increases the median from 2.80\% to 3.00\% at $I=8000$. However, at this largest size, one run with $\rho=10^{-3}$ ends with a gap of 28.78\%, raising the mean gap to 5.36\%, compared with 3.03\% for $\rho=5\times10^{-4}$. On that instance, $\rho=10^{-3}$ produces a slightly larger lower bound but a substantially higher incumbent objective value. Therefore, faster subproblem evaluation does not necessarily translate into a smaller optimality gap.

\begin{figure}[htbp]
\centering
\captionsetup{position=top}
\captionsetup[subfloat]{farskip=2pt,captionskip=2pt}
\caption{Effect of the regularization coefficient on CPMP evaluation times and optimality gaps.}
\label{fig:cpmp-regularization}
\includegraphics[width=\linewidth]{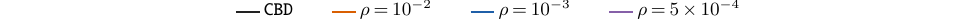}
\par\smallskip
\subfloat[Subproblem evaluation times\label{fig:cpmp-epsilon-evaluation-times}]{%
  \includegraphics[width=0.55\linewidth]{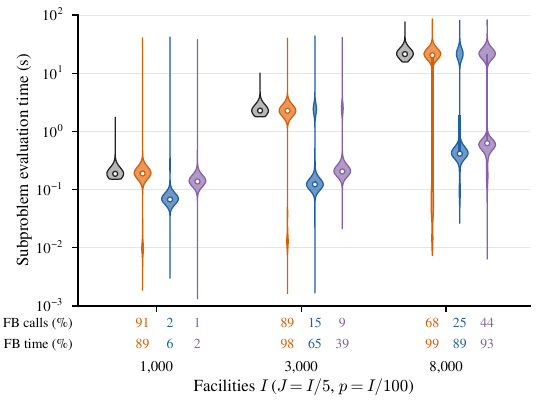}%
}\hfill
\subfloat[Optimality gaps\label{fig:cpmp-epsilon-final-gaps}]{%
  \includegraphics[width=0.43\linewidth]{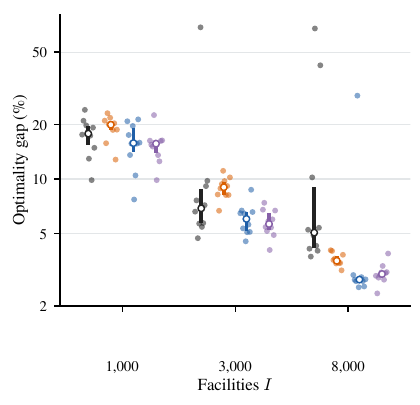}%
}
\FloatNote{In subfigure~(a), white symbols mark medians and vertical lines mark interquartile ranges, and the FB rows give means over the ten instances of a size. In subfigure~(b), each dot is one instance, and the white symbols and vertical lines have the same meaning.}
\end{figure}

\subsection{Additional Results for Hub Transport}\label{app:hub-additional-results}

Table~\ref{table:hub-solved-by-configuration} reports the number of instances solved within 3600 seconds for each configuration. Table~\ref{table:hub-time-shares} reports the shares of total run time spent on transport evaluation and exact LP evaluation. The components are defined and averaged as in Appendix~\ref{app:cpmp-additional-results}, with Bregman--Dykstra iterations in place of Sinkhorn iterations.

\begin{table}[htbp]
\centering
\caption{Instances solved within 3600 seconds by HUB configuration.}
\label{table:hub-solved-by-configuration}
\begingroup\small
\setlength{\tabcolsep}{3pt}
\renewcommand{\arraystretch}{1.05}
\begin{tabular*}{\textwidth}{@{\extracolsep{\fill}}lrrrrrrr@{}}
\toprule[1pt]\midrule
$O\times H\times J$ & {\texttt{CBD}} & {\texttt{PDHG}} & \shortstack{{\texttt{OT-CPU}}\\{\texttt{raw}}} & \shortstack{{\texttt{OT-GPU}}\\{\texttt{raw}}} & {\texttt{OT-CPU}} & {\texttt{OT-GPU}} & {\texttt{Gurobi}} \\
\midrule
$200\times50\times100$ & $10$ & $10$ & $10$ & $10$ & $10$ & $10$ & $10$ \\
$200\times50\times200$ & $10$ & $10$ & $10$ & $10$ & $10$ & $10$ & $10$ \\
$200\times50\times400$ & $8$ & $8$ & $5$ & $7$ & $9$ & $10$ & $9$ \\
$200\times50\times800$ & $3$ & $4$ & $2$ & $2$ & $5$ & $7$ & $2$ \\
$300\times75\times300$ & $1$ & $5$ & $1$ & $1$ & $7$ & $10$ & $7$ \\
\midrule\bottomrule[1pt]
\end{tabular*}
\endgroup
\end{table}

\begin{table}[htbp]
\centering
\caption{Shares of total run time on HUB (\texttt{CBD}\,/\,\texttt{OT-CPU}\,/\,\texttt{OT-GPU}, means over ten instances).}
\label{table:hub-time-shares}
\begingroup\small
\setlength{\tabcolsep}{4pt}
\renewcommand{\arraystretch}{1.05}
\begin{tabular*}{\textwidth}{@{\extracolsep{\fill}}lccc@{}}
\toprule[1pt]\midrule
 & \multicolumn{3}{c}{\textbf{Share of total run time [\%]}} \\
\cmidrule(lr){2-4}
$O\times H\times J$ & \shortstack{Master problem\\and other work} & Transport evaluation & Exact LP evaluation \\
\midrule
$200\times50\times100$ & $1.3\,/\,6.7\,/\,10.3$ & $\text{--}\,/\,54.7\,/\,43.4$ & $98.7\,/\,38.6\,/\,46.3$ \\
$200\times50\times200$ & $0.6\,/\,3.3\,/\,5.9$ & $\text{--}\,/\,50.5\,/\,27.8$ & $99.4\,/\,46.3\,/\,66.4$ \\
$200\times50\times400$ & $0.2\,/\,1.0\,/\,2.3$ & $\text{--}\,/\,50.6\,/\,16.9$ & $99.8\,/\,48.4\,/\,80.8$ \\
$200\times50\times800$ & $0.1\,/\,0.7\,/\,1.3$ & $\text{--}\,/\,48.1\,/\,16.3$ & $99.9\,/\,51.3\,/\,82.4$ \\
$300\times75\times300$ & $0.1\,/\,0.6\,/\,1.3$ & $\text{--}\,/\,48.8\,/\,13.3$ & $99.9\,/\,50.7\,/\,85.4$ \\
\midrule\bottomrule[1pt]
\end{tabular*}
\endgroup
\end{table}

\subsection{Additional Results for Facility Location}\label{app:cflp-evaluation-times}

\paragraph{Lower-bound gaps.}\label{app:cflp-final-gaps}
Tables~\ref{table:cflp-2c-full-results} and~\ref{table:cflp-3c-full-results} report mean lower-bound gaps over the ten instances of each size for all six methods and both cut families. With Knapsack cuts, \texttt{OT-GPU} has a smaller mean lower-bound gap than \texttt{CBD} and \texttt{PDHG} for both formulations at every size with 5000 or 10000 customers.

With Classical cuts on CFLP-3C, the methods also differ in the dual variables used for closed facilities. The capacity and linking constraints of a closed facility have zero right-hand sides, so their optimal dual variables need not be unique. \texttt{CBD} and \texttt{PDHG} use the values returned by the LP solver, whereas the cuts that the OTBD variants generate from the iterates use the values in~\eqref{eq:omitted-dual-multiplier-recovery}. The mean lower-bound gaps of \texttt{CBD} and \texttt{PDHG} with Classical cuts on CFLP-3C exceed those on CFLP-2C at every size, whereas those of \texttt{OT-GPU} differ by at most 0.35 percentage points. Therefore, the Classical results on CFLP-3C reflect this choice as well as the evaluation method. Knapsack cuts recompute the coefficients of all facilities from the customer dual variables and do not depend on this choice.

\begin{table}[htbp]
\centering
\caption{Mean lower-bound gaps [\%] for CFLP-2C.}
\label{table:cflp-2c-full-results}
\begingroup\small
\setlength{\tabcolsep}{4pt}\renewcommand{\arraystretch}{1.04}
\begin{tabular*}{\textwidth}{@{\extracolsep{\fill}}lrrrrrr@{}}
\toprule[1pt]\midrule
$I\times J$ & {\texttt{CBD}} & {\texttt{PDHG}} & \shortstack{{\texttt{OT-CPU}}\\{\texttt{raw}}} & \shortstack{{\texttt{OT-GPU}}\\{\texttt{raw}}} & {\texttt{OT-CPU}} & {\texttt{OT-GPU}} \\
\midrule
\multicolumn{7}{l}{\textbf{Classical cuts}} \\
$500\times 500$ & $1.18$ & $1.18$ & $1.45$ & $1.44$ & $1.17$ & $1.16$ \\
$500\times 1000$ & $4.07$ & $4.08$ & $4.68$ & $4.62$ & $4.06$ & $4.01$ \\
$500\times 2000$ & $10.42$ & $10.40$ & $11.26$ & $11.18$ & $10.34$ & $10.31$ \\
$500\times 5000$ & $24.30$ & $24.19$ & $24.79$ & $24.68$ & $24.02$ & $23.92$ \\
$500\times 10000$ & $34.71$ & $34.57$ & $35.12$ & $34.95$ & $34.61$ & $34.49$ \\
$1000\times 1000$ & $0.84$ & $0.85$ & $0.98$ & $0.98$ & $0.83$ & $0.80$ \\
$1000\times 2000$ & $2.86$ & $2.84$ & $3.36$ & $3.18$ & $2.72$ & $2.64$ \\
$1000\times 5000$ & $11.02$ & $10.67$ & $11.42$ & $10.99$ & $9.99$ & $9.77$ \\
$2000\times 2000$ & $0.64$ & $0.64$ & $0.98$ & $0.97$ & $0.58$ & $0.55$ \\
\midrule
\multicolumn{7}{l}{\textbf{Knapsack cuts}} \\
$500\times 500$ & $0.42$ & $0.42$ & $0.41$ & $0.40$ & $0.41$ & $0.40$ \\
$500\times 1000$ & $1.39$ & $1.39$ & $1.36$ & $1.32$ & $1.35$ & $1.32$ \\
$500\times 2000$ & $3.18$ & $3.19$ & $3.05$ & $2.96$ & $3.03$ & $2.96$ \\
$500\times 5000$ & $9.45$ & $8.90$ & $8.46$ & $7.80$ & $8.96$ & $7.74$ \\
$500\times 10000$ & $19.06$ & $15.50$ & $14.81$ & $13.46$ & $14.72$ & $13.04$ \\
$1000\times 1000$ & $0.40$ & $0.41$ & $0.39$ & $0.37$ & $0.38$ & $0.37$ \\
$1000\times 2000$ & $1.13$ & $1.11$ & $1.01$ & $0.98$ & $1.02$ & $0.98$ \\
$1000\times 5000$ & $4.68$ & $4.21$ & $4.03$ & $3.15$ & $3.60$ & $3.18$ \\
$2000\times 2000$ & $0.37$ & $0.37$ & $0.33$ & $0.31$ & $0.32$ & $0.31$ \\
\midrule\bottomrule[1pt]
\end{tabular*}\endgroup
\end{table}

\begin{table}[htbp]
\centering
\caption{Mean lower-bound gaps [\%] for CFLP-3C.}
\label{table:cflp-3c-full-results}
\begingroup\small
\setlength{\tabcolsep}{4pt}\renewcommand{\arraystretch}{1.04}
\begin{tabular*}{\textwidth}{@{\extracolsep{\fill}}lrrrrrr@{}}
\toprule[1pt]\midrule
$I\times J$ & {\texttt{CBD}} & {\texttt{PDHG}} & \shortstack{{\texttt{OT-CPU}}\\{\texttt{raw}}} & \shortstack{{\texttt{OT-GPU}}\\{\texttt{raw}}} & {\texttt{OT-CPU}} & {\texttt{OT-GPU}} \\
\midrule
\multicolumn{7}{l}{\textbf{Classical cuts}} \\
$500\times 500$ & $5.04$ & $4.67$ & $1.39$ & $1.28$ & $1.22$ & $1.17$ \\
$500\times 1000$ & $8.80$ & $8.70$ & $4.46$ & $4.09$ & $4.20$ & $4.01$ \\
$500\times 2000$ & $14.59$ & $14.91$ & $10.85$ & $10.15$ & $10.91$ & $10.28$ \\
$500\times 5000$ & $26.65$ & $26.98$ & $24.39$ & $23.19$ & $24.28$ & $24.03$ \\
$500\times 10000$ & $36.84$ & $36.68$ & $34.75$ & $33.71$ & $34.75$ & $34.17$ \\
$1000\times 1000$ & $4.34$ & $4.30$ & $1.55$ & $1.11$ & $0.94$ & $0.84$ \\
$1000\times 2000$ & $7.52$ & $7.49$ & $4.32$ & $3.19$ & $3.10$ & $2.64$ \\
$1000\times 5000$ & $15.18$ & $15.14$ & $11.66$ & $9.65$ & $11.01$ & $9.42$ \\
$2000\times 2000$ & $3.50$ & $3.49$ & $1.60$ & $1.25$ & $1.13$ & $0.70$ \\
\midrule
\multicolumn{7}{l}{\textbf{Knapsack cuts}} \\
$500\times 500$ & $0.36$ & $0.43$ & $0.45$ & $0.42$ & $0.45$ & $0.42$ \\
$500\times 1000$ & $1.24$ & $1.41$ & $1.47$ & $1.35$ & $1.50$ & $1.34$ \\
$500\times 2000$ & $2.84$ & $3.29$ & $3.56$ & $3.04$ & $3.44$ & $3.04$ \\
$500\times 5000$ & $8.68$ & $9.47$ & $9.93$ & $7.92$ & $9.84$ & $8.02$ \\
$500\times 10000$ & $17.06$ & $17.33$ & $17.29$ & $12.75$ & $17.28$ & $12.81$ \\
$1000\times 1000$ & $0.38$ & $0.43$ & $0.46$ & $0.39$ & $0.45$ & $0.39$ \\
$1000\times 2000$ & $1.13$ & $1.24$ & $1.27$ & $1.01$ & $1.26$ & $1.01$ \\
$1000\times 5000$ & $4.62$ & $4.81$ & $4.98$ & $3.57$ & $5.04$ & $3.38$ \\
$2000\times 2000$ & $0.36$ & $0.38$ & $0.78$ & $0.34$ & $0.74$ & $0.32$ \\
\midrule\bottomrule[1pt]
\end{tabular*}\endgroup
\end{table}

\paragraph{Evaluation times.}\label{app:cflp-cpu-results}
Figures~\ref{fig:cflp-evaluation-times} and~\ref{fig:cflp-evaluation-times-classical} show the distributions of subproblem evaluation times at each size with Knapsack and Classical cuts, respectively.

\begin{figure}[htbp]
\centering
\captionsetup{position=top,skip=4pt}
\captionsetup[subfloat]{farskip=2pt,captionskip=2pt}
\caption{Subproblem evaluation times on CFLP with Knapsack cuts.}
\label{fig:cflp-evaluation-times}
\includegraphics[width=\linewidth]{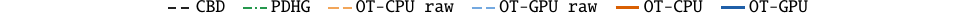}
\par\smallskip
\subfloat[CFLP-2C\label{fig:cflp-evaluation-times-2c-knapsack}]{%
  \includegraphics[width=\linewidth]{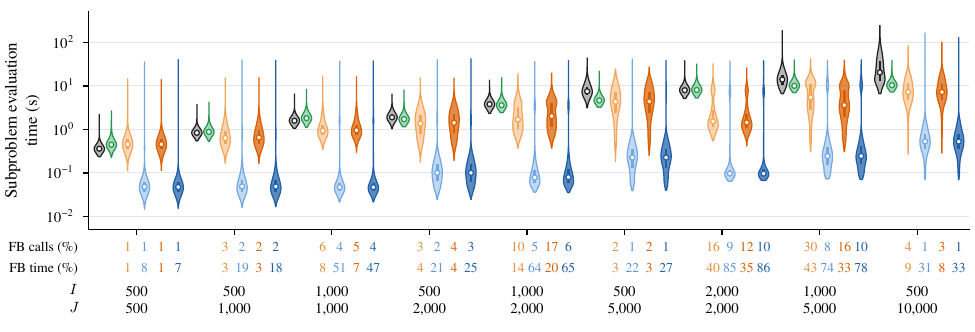}%
}
\par\smallskip
\subfloat[CFLP-3C\label{fig:cflp-evaluation-times-3c-knapsack}]{%
  \includegraphics[width=\linewidth]{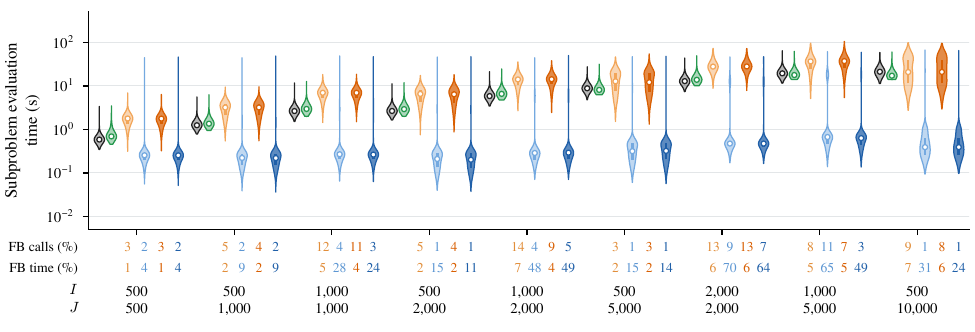}%
}
\FloatNote{White symbols mark medians and vertical lines mark interquartile ranges, and each instance has equal weight. The FB rows give means over the ten instances of a size, in the same order as the OTBD violins. Lighter fills and numbers denote raw variants.}
\end{figure}

\begin{figure}[htbp]
\centering
\captionsetup{position=top,skip=4pt}
\captionsetup[subfloat]{farskip=2pt,captionskip=2pt}
\caption{Subproblem evaluation times on CFLP with Classical cuts.}
\label{fig:cflp-evaluation-times-classical}
\includegraphics[width=\linewidth]{figures/cflp_evaluation_legend.pdf}
\par\smallskip
\subfloat[CFLP-2C\label{fig:cflp-evaluation-times-2c-classical}]{%
  \includegraphics[width=\linewidth]{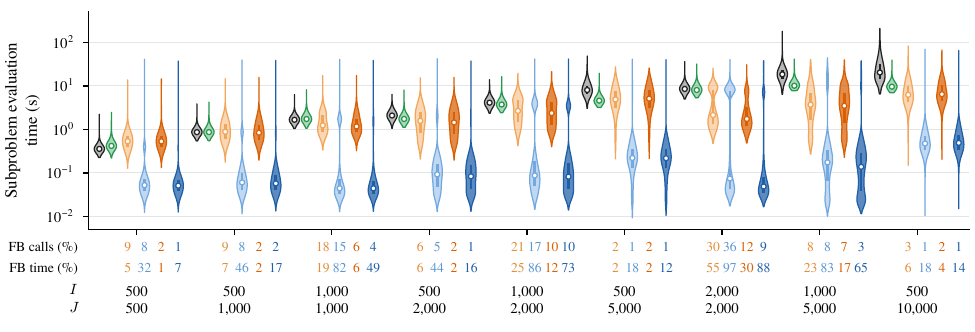}%
}
\par\smallskip
\subfloat[CFLP-3C\label{fig:cflp-evaluation-times-3c-classical}]{%
  \includegraphics[width=\linewidth]{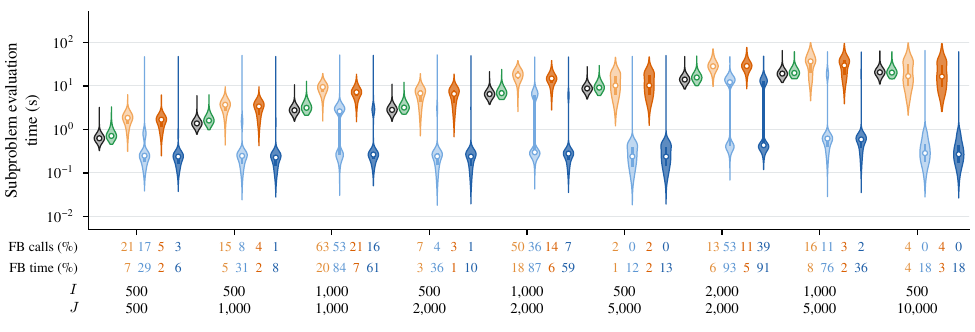}%
}
\FloatNote{The violins and fallback percentages use the same conventions as in Figure~\ref{fig:cflp-evaluation-times}.}
\end{figure}

\paragraph{Cut strengthening.}\label{app:cflp-strengthening}
Table~\ref{table:cflp-adjustment-ablation} compares each CPU and GPU variant with its raw counterpart to assess cut strengthening. The last three columns report the percentages of the 90 instances on which strengthening gives a higher final lower bound, a lower final incumbent objective, or a smaller final optimality gap.

\begin{table}[htbp]
\centering
\caption{Effect of cut strengthening on CFLP.}
\label{table:cflp-adjustment-ablation}
\begingroup\small
\setlength{\tabcolsep}{4pt}\renewcommand{\arraystretch}{1.05}
\begin{tabular*}{\textwidth}{@{\extracolsep{\fill}}llcccccc@{}}
\toprule[1pt]\midrule
 & & \multicolumn{3}{c}{\textbf{Raw\,/\,strengthened}} & \multicolumn{3}{c}{\textbf{Instances improved [\%]}} \\
\cmidrule(lr){3-5}\cmidrule(lr){6-8}
Formulation & Cut family & FB calls [\%] & FB time [\%] & \shortstack{Evaluation\\time [s]} & \shortstack{Final lower\\bound} & Incumbent & \shortstack{Optimality\\gap} \\
\midrule
\multicolumn{8}{@{}l}{\texttt{OT-CPU raw}\,/\,\texttt{OT-CPU}} \\
CFLP-2C & Classical & $11.5\,/\,5.0$ & $16.4\,/\,8.5$ & $3.47\,/\,3.26$ & $100.0$ & $71.1$ & $94.4$ \\
 & Knapsack & $8.2\,/\,7.0$ & $13.8\,/\,12.6$ & $3.36\,/\,3.17$ & $57.8$ & $57.8$ & $55.6$ \\
CFLP-3C & Classical & $21.2\,/\,7.3$ & $8.1\,/\,3.4$ & $14.91\,/\,13.66$ & $80.0$ & $73.3$ & $77.8$ \\
 & Knapsack & $8.1\,/\,6.9$ & $4.2\,/\,3.6$ & $14.69\,/\,14.78$ & $51.1$ & $46.7$ & $46.7$ \\
\midrule
\multicolumn{8}{@{}l}{\texttt{OT-GPU raw}\,/\,\texttt{OT-GPU}} \\
CFLP-2C & Classical & $10.9\,/\,3.4$ & $56.3\,/\,37.9$ & $0.78\,/\,0.36$ & $98.9$ & $60.0$ & $92.2$ \\
 & Knapsack & $3.9\,/\,4.2$ & $41.6\,/\,42.9$ & $0.46\,/\,0.49$ & $57.8$ & $53.3$ & $50.0$ \\
CFLP-3C & Classical & $20.2\,/\,7.6$ & $51.8\,/\,33.7$ & $1.81\,/\,1.02$ & $78.9$ & $90.0$ & $86.7$ \\
 & Knapsack & $3.9\,/\,2.7$ & $31.8\,/\,27.6$ & $0.79\,/\,0.59$ & $56.7$ & $46.7$ & $53.3$ \\
\midrule\bottomrule[1pt]
\end{tabular*}\endgroup
\end{table}

\FloatBarrier

\end{APPENDICES}

\end{document}